\documentclass[10pt,a4paper]{article}
\usepackage[T1]{fontenc}
\usepackage[english]{babel}
\usepackage{lmodern,amsmath,amssymb,amsthm,microtype,xcolor}
\usepackage[margin=21mm,top=21mm,bottom=22mm]{geometry}
\usepackage{tikz}
\usetikzlibrary{arrows.meta,calc}
\usepackage[colorlinks=true,allcolors=blue]{hyperref}

\numberwithin{figure}{section}
\numberwithin{equation}{section}
\theoremstyle{plain}
\newtheorem{thm}{Theorem}[section]
\newtheorem{proposition}[thm]{Proposition}
\newtheorem{lemma}[thm]{Lemma}
\newtheorem{corollary}[thm]{Corollary}
\theoremstyle{remark}
\newtheorem{rmq}[thm]{Remark}
\newtheorem{dfn}[thm]{Definition}
\AddToHook{env/thebibliography/begin}{\small\raggedright}

\colorlet{correctionverte}{black}

\newcommand{\Ai}{\operatorname{Ai}}
\newcommand{\Bi}{\operatorname{Bi}}
\newcommand{\dist}{\operatorname{dist}}
\newcommand{\R}{\mathbb R}

\begin{document}
\title{Dispersion for the wave equation outside a general strictly convex obstacle in $\mathbb{R}^3$ - with Dirichlet or Neumann boundary conditions}

\author{Oana Ivanovici\thanks{The author was supported by ERC grant ANADEL 757 996.\\
}}
\date{}

\maketitle

\begin{abstract}
We consider the wave equation outside a smooth strictly convex obstacle
in dimension three. The Strichartz estimates of Smith and Sogge
for the Dirichlet problem~\cite{smso95} left open the question of
pointwise decay in this setting. We prove the frequency-localized estimate uniformly in the source and
observation points and for all times. 
We also obtain the free-space dispersive
estimate for the Neumann problem. For Neumann waves this yields global Strichartz estimates without loss, including all finite pairs on the critical line~$1/p+1/q=1/2$.
\end{abstract}
\setlength{\abovedisplayskip}{8.5pt plus 2pt minus 4pt}
\setlength{\belowdisplayskip}{8.5pt plus 2pt minus 4pt}

\section{Introduction}
Let $\Theta\subset\R^3$ be a smooth compact strictly convex obstacle and let $\Omega=\R^3\setminus\Theta$. We assume that the second fundamental form of $\partial\Theta$ is positive definite, so that $\partial\Omega$ is strictly geodesically concave. We consider the linear wave equation
\begin{equation*}
\left\{
\begin{aligned}
  (\partial_t^2-\Delta)u &= 0
      &&\text{in } \R\times\Omega,\\
  u(0,\cdot) &= u_0,\qquad \partial_t u(0,\cdot)=u_1
      &&\text{in } \Omega,
\end{aligned}
\right.
\end{equation*}
with either the Dirichlet condition $u=0$ or the Neumann condition $\partial_\nu u=0$ on $\R\times\partial\Omega$, where $\nu$ is the unit normal pointing from $\Theta$ into $\Omega$. We denote the corresponding Laplacians by $\Delta_D$ and $\Delta_N$, respectively.

Dispersive estimates describe how fast a solution spreads out and decays. In free space the picture is simple. A wave emitted from a point at time zero lies, at time $t$, on a sphere of radius $|t|$. 
In $\R^3$, the half-wave propagator at frequencies of order $1/h$ satisfies an $L^1\to L^\infty$ estimate of order $h^{-3}\min\{1,h/|t|\}$. The factor $h^{-3}$ is the size of a frequency-localized kernel on the diagonal, and the factor $h/|t|$ records the decay like $1/|t|$ once $|t|$ exceeds the wavelength $h$. Bounds of this type, combined with the abstract argument of Keel and Tao~\cite{keta98}, give Strichartz estimates, which are the basic tool for nonlinear wave and Schr\"odinger equations. The main result of this paper is that the same estimate holds in $\Omega$ for both boundary conditions, uniformly in time and in the positions of the source $Q_0$ and the observation point $Q$.

An obstacle changes this picture. Waves are reflected by $\partial\Omega$, a geometric shadow forms behind the obstacle, and diffracted waves creep around it into the shadow. For the Dirichlet problem, Strichartz estimates outside a strictly convex obstacle were already known by the mid-1990s. In free space they go back to Strichartz~\cite{stri77}, and were developed further by Kapitanski\u{\i}~\cite{lev90} and by Ginibre and Velo~\cite{give95}. Building on their work on $L^p$ regularity~\cite{ss}, Smith and Sogge~\cite{smso95} obtained local Strichartz estimates in the Euclidean non-endpoint range for the exterior Dirichlet problem, in every dimension $d\geq2$. Their proof uses the Melrose-Taylor parametrix and the $L^2$ boundedness of the Fourier integral operators that arise in its construction. These estimates control the solution in space-time norms, but they do not give pointwise decay of the kernel. This is the question studied here: does the wave emitted by a point source satisfy the free-space dispersive bound, uniformly in the source and observation points?

Local energy decay for the exterior problem, due to Melrose~\cite{mel79}, makes it possible to extend these estimates to all times. Smith and Sogge did this in odd dimensions~\cite{smso00}, and Burq~\cite{Bur03} and Metcalfe~\cite{Met04} did it in even dimensions. When several obstacles are present, a ray can be trapped between them. Lafontaine~\cite{Laf22} proved global Strichartz estimates in the exterior of two strictly convex obstacles in this trapping situation. Under Ikawa's conditions he also proved global Strichartz estimates without loss of derivatives for the Dirichlet wave equation outside finitely many smooth strictly convex obstacles in $\R^3$, for the non-endpoint admissible exponents \cite{Laf18}. For the Dirichlet Schr\"odinger equation outside a single strictly convex obstacle, semi-classical Strichartz estimates near the boundary and local smoothing give global Strichartz estimates for non-endpoint admissible pairs~\cite{doi08}. 
For radial data outside the unit ball in $\R^3$, Li, Smith and Zhang~\cite{lismza12} proved the free-space dispersive estimate for the linear Dirichlet Schr\"odinger flow, and they also proved scattering for the defocusing quintic Schr\"odinger equation in this radial setting. Killip, Vi\c{s}an and Zhang~\cite{kivizh12} then proved scattering for arbitrary finite-energy data outside a smooth strictly convex obstacle in $\R^3$. These scattering results rest on estimates of this type, which is why pointwise dispersive bounds are worth proving.

For the Neumann problem fewer estimates were available. The boundary condition now involves the normal derivative of the wave, so the reflected wave is determined differently than in the Dirichlet case. Blair, Smith and Sogge~\cite{BSS09} obtained local Strichartz estimates for both boundary conditions on manifolds with smooth boundary. For a strictly geodesically concave boundary, Blair~\cite{blair17} proved a refined estimate for the energy near the boundary, and deduced local Strichartz estimates without loss for $2<p,q<\infty$ satisfying $1/p+1/q<1/2$ in dimension three. The present paper proves the corresponding dispersive bound for the Neumann problem, which yields global Strichartz estimates up to the critical line $1/p+1/q=1/2$ (Corollary~\ref{rmq:neumann-strichartz}).

The free-space dispersive estimate for Dirichlet waves outside a general strictly convex obstacle in $\R^3$ was announced in~\cite{ivanowr22}. For the exterior of a ball, the proof was first sketched in~\cite{ildispext}, and a complete proof is given in~\cite{ivan}, where Remark~1.3 of that paper discusses the extension to general strictly convex obstacles. The same estimate was proved for the exterior of an infinite circular cylinder in $\R^3$ in~\cite{IaIv23}. In the present paper we prove the free-space dispersive estimate outside any smooth compact strictly convex obstacle in $\R^3$, for both Dirichlet and Neumann boundary conditions.

The restriction to dimension three is essential for this form of the estimate. In every dimension $d\geq4$ the free-space dispersive bound already fails for the Dirichlet wave outside the unit ball. Place the source at a distance of order $h^{-1/3}$ from the centre and the observation point at its reflection through the centre. The diffracted waves arrive in phase at this point, the Poisson-Arago spot. At frequency $1/h$ and for suitable times $t\sim h^{-1/3}$, the wave kernel there exceeds the free-space bound by a factor of order $h^{-(d-3)/3}$~\cite{ivan}. Even so, the non-endpoint Strichartz estimates hold globally in time in this geometry~\cite{smso95,smso00,Bur03,Met04}.

The main difficulty is at high frequency. The amplitude of the wave must be estimated as the direction of incidence approaches tangency and the observation point crosses the boundary of the geometric shadow. Away from tangency, the incident and reflected waves can be described by Fourier integral operators in the sense of H\"ormander~\cite{hor71}. At the boundary, Melrose and Sj\"ostrand described the propagation of singularities along generalized bicharacteristics~\cite{MeSj78}. Keller's geometrical theory of diffraction describes the paths by which a wave reaches the shadow after meeting the obstacle tangentially~\cite{keller}. Near a point of tangency, the Melrose-Taylor parametrix~\cite[\S1.5 and Proposition~7.1.9]{meta87} gives an Airy representation of the Dirichlet wave. The amplitude is oscillatory on the illuminated side and decays exponentially in the shadow, and the Airy functions carry the transition between the two. For the high-frequency scattering amplitude, see also Zworski~\cite{zw90}. Lebeau studied Gevrey regularity for diffraction at an analytic boundary~\cite{le84}, and for a smooth strictly convex obstacle Harg\'e and Lebeau~\cite{hale94}  proved that the Dirichlet-to-Neumann kernel is Gevrey of order three in the time variable for $t>0$. 
Here the estimate must hold throughout the transition to the shadow, even when the source or the observation point approaches the point of tangency.

Let $u(t,Q,Q_0)$ be the kernel of $\cos(t\sqrt{-\Delta_D})$, and let $u_{\mathrm{free}}$ be the free cosine kernel in $\R^3$. For $\chi\in C_c^\infty((0,\infty))$ and $D_t=-i\partial_t$, the kernel of $\chi(h\sqrt{-\Delta_D})e^{it\sqrt{-\Delta_D}}$ is $2\chi(hD_t)u$. Our main results are the following.

\begin{thm}[Dirichlet boundary condition at high frequencies]
\label{thm:near-boundary}

For every fixed~$\chi\in C_c^\infty((0,\infty))$, there exist~$h_0,C>0$ such that
\begin{equation}\label{eq:goal}
 |\chi(hD_t)u(t,Q,Q_0)|\le Ch^{-3}\min\{1,h/|t|\}
\end{equation}
for every~$0<h\le h_0$, every~$t\in\R$ and all~$Q,Q_0\in\Omega$.
At~$t=0$ the minimum is interpreted as one. In particular,
\begin{equation}\label{eq:dispersion-operator}
 \|\chi(h\sqrt{-\Delta_D})e^{\pm it\sqrt{-\Delta_D}}\|_{L^1(\Omega)\to L^\infty(\Omega)}
 \le Ch^{-3}\min\{1,h/|t|\}\,.
\end{equation}
\end{thm}

Since the $L^1\to L^\infty$ norm of an operator is the supremum of the modulus of its kernel, \eqref{eq:dispersion-operator} is the operator form of \eqref{eq:goal}. The bound is uniform up to the boundary and for all times. 

The proof differs from the case of the ball in~\cite{ivan} in two major respects. For the ball, rotations about the axis through the centre and the source $Q_0$ leave the solution invariant. The solution then depends on only two spatial variables, the radius and the polar angle, and the Melrose-Taylor phases can be computed explicitly. Even when both $Q_0$ and $Q$ stay away from the boundary, these formulas give the normal derivative of the wave near the apparent contour of $Q_0$, and Kirchhoff's formula then gives the wave at $Q$. For a general strictly convex obstacle, the curvature of the boundary and the direction of the incident tangent ray both depend on the point of tangency. The Melrose-Taylor parametrix gives a local description of the normal derivative near each such point. To estimate the wave at $Q$, we must also determine how the phase in Kirchhoff's formula varies as the point of integration moves along and across the apparent contour of $Q_0$. We use the point of tangency as a coordinate along the contour. For the second coordinate we take signed arclength along the boundary geodesic starting from that point, in the direction of the incident ray.

A further difficulty arises when both $Q_0$ and $Q$ approach the boundary. For the ball, expansion in spherical harmonics reduces the problem to radial equations, whose solutions are Bessel and Hankel functions. No such symmetry is available for a general obstacle. Following the propagation argument of Smith and Sogge~\cite{ss}, we write the half-wave propagator at short time $t$ as the product of the propagator at time $T_0+t$ and the adjoint of the propagator at time $T_0$, where $T_0>0$ is fixed independently of $h$. Strict convexity allows us to take their common source at a fixed positive distance from the boundary. We can then use the Melrose-Taylor representation for each wave near tangency, and estimate the product of the two Airy factors uniformly as $Q$ and $Q_0$ approach the boundary.

For the Neumann problem the high-frequency analysis follows the same three cases, but the boundary condition changes the reflected wave. We determine it by cancelling the normal derivative of the incident wave on the boundary. This leads to an operator of order $-2/3$ on the boundary, which we invert by a Neumann series at high frequency. At low frequencies the Neumann problem needs a separate argument, since constant functions are harmonic and satisfy the Neumann condition. Section~\ref{sec:neumann} gives a resolvent proof valid for both boundary conditions and every fixed $\chi_0\in C_c^\infty([0,\infty))$, including $\chi_0(0)\ne0$. The low-frequency Dirichlet estimate is proved in~\cite[\S4]{ivan} for the more general case of the unbounded exterior of a compact obstacle with $C^2$ boundary in $\R^3$.

\begin{thm}[Neumann boundary condition]\label{thm:neumann}
At high frequencies, for every fixed~$\chi\in C_c^\infty((0,\infty))$ there exist~$h_0,C>0$ such that
\begin{equation*}
 \bigl\|\chi(h\sqrt{-\Delta_N})e^{\pm it\sqrt{-\Delta_N}}\bigr\|_{L^1(\Omega)\to L^\infty(\Omega)}
 \le Ch^{-3}\min\{1,h/|t|\}
\end{equation*}
for all~$0<h\le h_0$ and all~$t\in\R$, with the same convention at~$t=0$.

At low frequencies, for every fixed~$\chi_0\in C_c^\infty([0,\infty))$, there exists~$C>0$ such that, for all~$t\in\R$,
\begin{equation*}
 \bigl\|\chi_0(\sqrt{-\Delta_N})e^{\pm it\sqrt{-\Delta_N}}\bigr\|_{L^1(\Omega)\to L^\infty(\Omega)}
 \le \frac{C}{1+|t|}\,.
\end{equation*}
\end{thm}

Blair's local estimates for Neumann waves~\cite{blair17} hold for $1/p+1/q<1/2$. Corollary~\ref{rmq:neumann-strichartz} gives global estimates up to and including the critical line $1/p+1/q=1/2$. It follows from Theorem~\ref{thm:neumann} by a dyadic decomposition in frequency, the Keel-Tao argument and a Littlewood-Paley inequality in time, and we prove it at the end of Section~\ref{sec:neumann}. The power of $-\Delta_N$ in the corollary is forced by scaling.

\begin{corollary}[Global Neumann Strichartz estimates]\label{rmq:neumann-strichartz}
Let~$2<p,q<\infty$ and~$1/p+1/q\le1/2$. Then
\begin{equation*}
 \bigl\|e^{\pm it\sqrt{-\Delta_N}}f\bigr\|_{L^p(\R;L^q(\Omega))}
 \le C_{p,q,\Omega}\bigl\|(-\Delta_N)^{3/4-1/(2p)-3/(2q)}f\bigr\|_{L^2(\Omega)}
\end{equation*}
for all~$f$ in the completion of the domain of the indicated power of~$-\Delta_N$ in the norm on the right. On the critical line the power is~$1/p$. In particular, for~$p=q=4$,
\begin{equation*}
 \bigl\|e^{\pm it\sqrt{-\Delta_N}}f\bigr\|_{L^4(\R\times\Omega)}
 \le C\bigl\|(-\Delta_N)^{1/4}f\bigr\|_{L^2(\Omega)}\,.
\end{equation*}
\end{corollary}

The paper is organized as follows. For the source $Q_0$ and the observation point $Q$ we write
\begin{equation*}
 a=\dist(Q_0,\partial\Omega),\qquad r=\dist(Q,\partial\Omega)\,.
\end{equation*}
By symmetry of the kernel in $Q$ and $Q_0$ we may always assume that $r\le a$. We write $\Delta=\Delta_D$. Near the boundary we write $Q=y+x\vec\nu_y$, where $y$ is the nearest boundary point and $\vec\nu_y$ points into $\Omega$. Thus $x(Q)=r$ and, for $Q_0$ in the same neighbourhood, $x(Q_0)=a$. We extend $x$ as signed distance across the boundary and use the order $(x,y)$ for the local phase variables. We denote boundary points by $P$ and surface measure on $\partial\Omega$ by $dP$. We write $A\sim B$ for two-sided bounds with constants independent of $h,t,a,r$ in the stated range. The constants may depend on the obstacle, the fixed cutoffs and the fixed parameters chosen below.

The paper is organised as follows. The proof of Theorem~\ref{thm:near-boundary} is divided into three cases, according to the positions of $Q_0$ and $Q$. The boundary neighbourhoods used to distinguish them are fixed independently of $h$. Section~\ref{secfar} treats the case where $Q_0$ and $Q$ both stay outside a fixed neighbourhood of the boundary. We estimate the normal derivative of the forward Dirichlet wave and use the boundary integral representation~\eqref{ubardiez}. A detailed study of the boundary near the apparent contour of $Q_0$ then allows us to estimate the illuminated and diffracted contributions, including when the segment joining $Q_0$ to $Q$ is nearly tangent to the boundary. Section~\ref{secclose} treats the case where the source stays outside a fixed neighbourhood of the boundary and the observation point is close to it. Near a tangent ray, we determine the coefficient of the incident spherical wave in the Melrose-Taylor representation from its trace on a plane transverse to the ray, before the ray reaches the boundary. To satisfy the Dirichlet condition we add an outgoing wave whose boundary value is the negative of that of the incident spherical wave, and we write this outgoing wave as an Airy integral and estimate it at $Q$. Section~\ref{sec:near-boundary} treats the case where both points are close to the boundary. After the reduction to short times, we write the half-wave propagator at time $t$ as the product of the propagator at time $T_0+t$ and the adjoint of the propagator at time $T_0$, where $T_0>0$ is fixed and $|t|<T_0/2$. A ray joining two points sufficiently close to the boundary has length less than $T_0/2$. Since both propagation times are at least $T_0/2$, the contribution of intermediate points close to the boundary is $O(h^N)$ for every $N$. Each of the two waves can therefore be taken to start at the same intermediate point, at a fixed positive distance from the boundary. We then estimate the product of their Airy factors at $Q$ and $Q_0$.

Section~\ref{sec:neumann} adapts the high-frequency argument to the Neumann condition in each of these three cases, and gives a resolvent proof of the estimates at bounded frequencies, including zero, for both boundary conditions. Appendix~\ref{far:trace-review} proves Proposition~\ref{propformdnu} on the boundary normal derivative of the Dirichlet wave emitted by $Q_0$. It gives the estimates used in Section~\ref{secfar}, on the illuminated side, across the apparent contour of $Q_0$, and in the shadow. Appendix~\ref{app:estimates} gives the details of the argument used in Section~\ref{sec:near-boundary} when both points are close to the boundary. It proves the bound on the length of rays joining two such points, justifies the reduction to short times, and estimates the oscillatory integral obtained by composing the two propagators. The estimate is uniform as both points approach the boundary.

\paragraph{Acknowledgments :}
Part of the proof in Section~\ref{secfar}, where we consider the
Dirichlet problem with both the source and the observation point
away from the boundary, grew out of work the author did with
Gilles Lebeau between 2015 and 2018. The author is grateful to him for his
contribution to this argument, which she has since substantially
revised.

\section[Both points away from the boundary]{Both points stay away from the boundary}\label{secfar}

\begin{proposition}\label{thmdisp3D}
Fix $c_0>0$. There exist $h_0,C>0$ such that, if $a,r\ge c_0$, then
\begin{equation}\label{dispomega3}
 |\chi(hD_t)u(t,Q,Q_0)|\le Ch^{-3}\min\{1,h/|t|\}
\end{equation}
for $0<h\le h_0$ and all $t\in\R$, with the minimum interpreted as one at $t=0$.
\end{proposition}

By symmetry we may assume $c_0\le r\le a$. The constants may depend on $c_0$, the obstacle
and the frequency cutoff. We first reduce the problem to an integral over $\partial\Omega$.
The estimates for the normal derivative of the wave at the boundary are proved in
Appendix~\ref{far:trace-review}.

We use $\widehat f(\tau)=\int e^{-it\tau} f(t)\,dt$ and $\check f(t)=(2\pi)^{-1}\int e^{it\tau}f(\tau)\,d\tau$. Let $u(t,Q,Q_0)$ be the cosine kernel, that is, the solution of
\begin{equation}\label{WEOC3}
 (\partial_t^2-\Delta)u=0,\qquad u|_{t=0}=\delta_{Q_0},\qquad
 \partial_t u|_{t=0}=0,\qquad u|_{\partial\Omega}=0\,.
\end{equation}
Let $u_+=\mathbf 1_{t\ge0}u$. We extend it by zero to the obstacle.
\begin{equation}\label{defubar}
 \underline{u_+}(t,Q,Q_0)=
 \begin{cases}
 u_+(t,Q,Q_0),&Q\in\Omega,\\
 0,& Q\in\overline\Theta\,.
 \end{cases}
\end{equation}
Here $\nu$ points from $\Theta$ into $\Omega$. 
The normal derivative jumps across $\partial\Omega$, so extending
$u_+$ by zero adds the boundary term $\partial_\nu u_+\,dP$
to its Laplacian.
In dimension three, the forward fundamental solution of the free wave
equation with source at~$P$ is $\delta(t-|Q-P|)/(4\pi|Q-P|)$.
Convolution with this kernel gives
\begin{equation}\label{ubardiez}
 \underline{u_+}=u_{+,\mathrm{free}}-u^\#,\qquad
 u^\#(t,Q,Q_0)=\frac1{4\pi}\int_{\partial\Omega}
 \frac{\partial_\nu u_+(t-|Q-P|,P,Q_0)}{|Q-P|}\,dP\,.
\end{equation}
The normal derivative in~\eqref{ubardiez} is evaluated at
time~$t-|Q-P|$, since the wave takes time~$|Q-P|$ to travel
from~$P$ to~$Q$. By finite propagation speed, the wave emitted
by~$Q_0$ can reach~$P$ no earlier than time~$|P-Q_0|$.
The contribution from~$P$ vanishes
for $t<|P-Q_0|+|Q-P|$ by finite propagation speed. Since~$\chi(hD_t)$ commutes with time
translations, it can be applied directly to~$\partial_\nu u_+$
in~\eqref{ubardiez}.

To estimate the boundary integral at~$Q$, we need the variation of
$|Q_0-P|+|P-Q|$ with~$P\in\partial\Omega$. At frequency~$\tau$,
paths whose lengths differ by much less than $1/\tau$ contribute
with nearly the same phase. When the segment from $Q_0$ to $Q$ is
tangent to the boundary at $M$, even the second derivative of this
length vanishes at $M$ in the direction $\vec t_M$. We therefore
use the geometry of the boundary near the apparent contour to
estimate the integral uniformly as the segment approaches tangency.

For the half-wave one uses the whole even cosine kernel. Spectral calculus gives
\begin{equation}\label{far:cosine}
{\color{correctionverte}
 \chi(hD_t)u=\big[h^{-1}\check\chi(\cdot/h)*_t u\big](t),\qquad
 u-u_{\mathrm{free}}=-u^\#(t)-u^\#(-t)\,.
}
\end{equation}
We may take $\chi$ real by linearity. The negative half-wave then follows by conjugation. The support property of~$\partial_\nu u_+$ holds before applying
$\chi(hD_t)$. After frequency localization, the time integral is
taken over~$\mathbb R$.

\begin{lemma}\label{lemtimelocaliz}
There is a fixed $C_*>0$ such that the desired estimate holds for $|t|\le h$ and for $|t|\ge 2(a+r+C_*)$. On the remaining time interval a uniform estimate $C/(1+a)$ for the stationary integral $I$ in~\eqref{far:defI} implies the desired kernel bound.
\end{lemma}

\begin{proof}
We first prove the bound $Ch^{-3}$ needed for $|t|\le h$.
For $0<h\le1$ and $v\in H^2(\Omega)$ with $v|_{\partial\Omega}=0$,
we use the inequality
\begin{equation*}
 \|v\|_{L^\infty}
 \le Ch^{-3/2}\bigl(\|v\|_{L^2}+h^2\|\Delta v\|_{L^2}\bigr).
\end{equation*}
We extend $v$ to $\R^3$ by an extension bounded both in
$L^2$ and in $H^2$. In the Fourier inversion formula we apply
Cauchy-Schwarz with the weight $1+h^2|\xi|^2$. Since
$\int_{\R^3}(1+h^2|\xi|^2)^{-2}\,d\xi=Ch^{-3}$, the claimed
inequality follows from the Dirichlet estimate
$\|v\|_{H^2(\Omega)}\le C(\|\Delta v\|_{L^2}+\|v\|_{L^2})$.

Since $\chi$ has compact support, the frequencies of $\sqrt{-\Delta}$
which occur in $\chi(hD_t)u$ are at most $C_\chi/h$. For functions
$v$ with frequencies in this range, we have
$\|\Delta v\|_{L^2}\le Ch^{-2}\|v\|_{L^2}$. The preceding
inequality therefore gives an $L^2\to L^\infty$ bound of
$Ch^{-3/2}$ for the orthogonal projection onto these frequencies.
By duality, the same projection is bounded from $L^1$ to $L^2$
by $Ch^{-3/2}$. We can insert it on both sides of the operator
with kernel $\chi(hD_t)u(t,Q,Q_0)$, whose $L^2\to L^2$ norm
is bounded uniformly in $t$ by the spectral theorem. Multiplying
the two bounds gives
\begin{equation*}
 |\chi(hD_t)u(t,Q,Q_0)|\le Ch^{-3}.
\end{equation*}

We next consider large times. We separate the propagation from
$Q_0$ to a fixed neighbourhood of the obstacle and from this
neighbourhood to $Q$. We choose a smooth function $\psi$ which
vanishes near $\Theta$ and equals one at distance at least $c_0/2$
from $\Theta$. In particular, $\psi(Q)=\psi(Q_0)=1$. We write
$\square^{-1}$ for convolution in space and time with the free
kernel $\delta(t-|Y|)/(4\pi|Y|)$, where $Y\in\R^3$. Applying
$\partial_t^2-\Delta$ to $\psi u_+$ gives
\begin{equation*}
 \psi u_+=u_{+,\mathrm{free}}\psi
             +\square^{-1}[-\Delta,\psi]u_+ .
\end{equation*}
We multiply this identity on the right by $\psi$. In the last term
we use the formula for $u_+\psi$ obtained by interchanging the
two space variables in the same identity. Evaluating at $(Q,Q_0)$,
we obtain
\begin{align}\label{far:large-factor}
 (u_+-u_{+,\mathrm{free}})(s,Q,Q_0)
 ={}&\bigl(\square^{-1}[-\Delta,\psi]\psi u_{+,\mathrm{free}}\bigr)
       (s,Q,Q_0) \notag\\
 &+\bigl(\square^{-1}[-\Delta,\psi]u_+
              [-\Delta,\psi]^*\square^{-1}\bigr)(s,Q,Q_0).
\end{align}
Here $[-\Delta,\psi]v=-(\Delta\psi)v-2\nabla\psi\cdot\nabla v$,
so the spatial integrations take place on the fixed compact support
of the derivatives of $\psi$. For $Y,Z$ in this set,
\begin{equation*}
 |Q-Y|=r+O(1),\qquad |Z-Q_0|=a+O(1),
\end{equation*}
and both distances are at least $c_0/2$.

In the first term of~\eqref{far:large-factor}, the two free kernels
can contribute only at $s=|Q-Y|+|Y-Q_0|$. This term therefore
vanishes for $s>a+r+C$. In the second term we integrate by parts
in $Y$ and $Z$ so that the spatial derivatives act on the two free
kernels. The delta functions in those kernels leave $u_+( \cdot,Y,Z)$
evaluated at time
\begin{equation*}
 s-|Q-Y|-|Z-Q_0|=s-a-r+O(1).
\end{equation*}
Differentiating a delta function gives a time derivative of $u_+$,
so we need at most two such derivatives. The denominators of the
free kernels give $1/(|Q-Y||Z-Q_0|)$. Since both distances are
bounded below, the coefficients remain bounded by
$C/((1+r)(1+a))$ also when a derivative acts on a denominator.

We now estimate $u_+$ between the points $Y$ and $Z$ of this fixed
compact set. The exterior of a single strictly convex obstacle is
nontrapping. After reflection a ray stays in the exterior half-space
of the supporting plane, and a tangent ray also leaves every fixed
ball. We may therefore apply~\cite[Theorem~1.4]{mel79} in dimension
three to the wave with initial value zero and initial velocity
$g\in L^2$ supported in a fixed ball. For sufficiently large $s$,
the theorem bounds each fixed time derivative of this wave
pointwise in the ball by $Ce^{-cs}\|g\|_{L^2}$. Its first time
derivative is $\cos(s\sqrt{-\Delta})g$. Thus, for fixed $Y$, duality
gives the bound $Ce^{-cs}$ for the $L^2$ norm of $u(s,Y,\cdot)$
on the ball intersected with $\Omega$, and likewise for its time
derivatives. In the variable $Z$ we have
$\Delta_Z u=\partial_s^2u$ and the Dirichlet boundary condition.
The local $H^2$ estimate on a smaller ball, followed by
$H^2\subset L^\infty$, gives the same bound pointwise in $Z$.
We choose the balls so that the smaller one contains the support
of the derivatives of $\psi$.

It follows from~\eqref{far:large-factor} and the evenness of the
cosine that, for some fixed $C_*\ge1$ and $|s|\ge a+r+C_*$,
\begin{equation*}
 |(u-u_{\mathrm{free}})(s,Q,Q_0)|
 \le \frac{C}{(1+r)(1+a)}e^{-c(|s|-a-r)} .
\end{equation*}
We return to the convolution in~\eqref{far:cosine} for
$|t|\ge2(a+r+C_*)$. We take a smooth function $\eta$ equal to one
on $[-1/4,1/4]$ and zero outside $[-1/3,1/3]$. On the support of
$\eta((s-t)/|t|)$ we have $|s|\ge2|t|/3$, hence
$|s|-a-r\ge |t|/6+C_*$. The contribution of
$u-u_{\mathrm{free}}$ from this part of the integral is at most
$Ce^{-c|t|/6}\|\check\chi\|_{L^1}\le Ch^{-2}/|t|$.
In the remaining integral, the function of $s$ multiplying the
wave is
\begin{equation*}
 f(s)=\bigl(1-\eta((s-t)/|t|)\bigr)
       h^{-1}\check\chi((t-s)/h).
\end{equation*}
Here we use the decay of $\check\chi$, since $|s-t|\ge |t|/4$
on the support of $f$. To justify its use even at times when the
wave kernel is singular, we write
$T_f=\int_{\R}f(s)\cos(s\sqrt{-\Delta})\,ds$. The cosine has
$L^2\to L^2$ norm at most one. By the wave equation, each application
of $\Delta$ gives two time derivatives, which we transfer to $f$
by integration by parts in $s$. Thus the $L^2\to L^2$ norms of
$T_f$, $\Delta T_f$ and $\Delta^2T_f$ are bounded respectively by
the $L^1$ norms of $f$, $\partial_s^2 f$ and $\partial_s^4 f$.

We use the pointwise inequality at the beginning of the proof
at unit scale. Applied to $T_f$, it bounds its $L^1\to L^\infty$
norm by $C(\|T_f\|_{L^1\to L^2}+\|\Delta T_f\|_{L^1\to L^2})$.
By duality we estimate the two norms on the right by applying the
same inequality to the adjoints. Since $T_f$ commutes with $\Delta$,
we obtain, for any smooth rapidly decreasing $f$,
\begin{equation*}
 \left|\int_{\R}f(s)u(s,Q,Q_0)\,ds\right|
 \le C\bigl(\|f\|_{L^1}+\|\partial_s^2f\|_{L^1}
                         +\|\partial_s^4f\|_{L^1}\bigr).
\end{equation*}
The same proof applies to the free wave. For our choice of $f$,
each derivative of the cutoff gives a factor $1/|t|\le1/h$.
Since $\check\chi$ and its derivatives decrease faster than any
power, integration over $|s-t|\ge|t|/4$ gives
\begin{equation*}
 \|\partial_s^k f\|_{L^1}
 \le C_N h^{-k}(1+|t|/h)^{-N},\qquad 0\le k\le4 .
\end{equation*}
Taking $N=2$, we bound the contribution of each wave by
$Ch^{-4}(h/|t|)^2\le Ch^{-2}/|t|$, since $|t|\ge2$.
Adding the free-space estimate gives~\eqref{dispomega3} at large
times.

Finally, if $h<|t|<2(a+r+C_*)$, then $r\le a$ gives
$|t|\le C(1+a)$. Assuming $|I(Q,Q_0,\tau)|\le C/(1+a)$ on the
support of $\chi(h\tau)$, we obtain from~\eqref{far:fourier-I}
\begin{equation*}
 |\chi(hD_t)(u-u_{\mathrm{free}})(t,Q,Q_0)|
 \le \frac{C}{1+a}\int_0^\infty |\chi(h\tau)|\tau\,d\tau
 \le \frac{Ch^{-2}}{1+a}
 \le \frac{C}{h^2 |t|}.
\end{equation*}
Together with the free-space estimate, this proves the last assertion.
\end{proof}

\subsection{Coordinates on the boundary and the normal derivative}
\begin{dfn}\label{dfncontour}
For $P\in\partial\Omega$, let $\vec{n}_P=-\vec{\nu}_P$ be the inward unit normal to~$\Theta$ and let $\Sigma^+_P$ be the half space of $\mathbb{R}^3$ defined by $\Sigma^+_P:=\{Q\in\R^3:\vec n_P\cdot(Q-P)\leq 0\}$. For $Q\in\Omega$, let $\partial\Omega^+_Q$ be the part of $\partial\Omega$ that can be viewed from $Q$,
\[
\partial\Omega^+_Q:=\{P\in\partial\Omega| \quad Q\in \Sigma^+_P\}.
\]
The apparent contour $\mathcal{C}_Q$ is defined as the boundary of the set  $\partial\Omega^+_Q$.
\end{dfn}
Let $Q_0$ be the source point and let $\mathcal{C}_{Q_0}$ denote its apparent contour (see Definition \ref{dfncontour}). 
For $P\in\partial\Omega$, the unit direction from $Q_0$ to $P$ is
$\omega(P,Q_0)=(P-Q_0)/|P-Q_0|$. We now choose boundary
coordinates near $\mathcal C_{Q_0}$. For $M\in\mathcal C_{Q_0}$, we let $\vec{n}_M$ be the inward-pointing unit normal at $M$ and let
\[
\vec{t}_M:=\omega(M,Q_0).
\]
We denote by~$\gamma_M$ the boundary geodesic with initial point~$M$ and initial direction~$\vec{t}_M$, so that
\[
\gamma_M(0)=M, \quad \dot{\gamma}_M(0)=\vec{t}_M.
\]
For $s$ small, we have 
\[
\dot{\gamma}_M(s)=\vec{t}(s),\quad \vec{t}(0)=\vec{t}_M,\quad \frac{d}{ds}\vec{t}(s)=\rho(s)\vec{n}(s),
\]
where $\vec{n}(s)$ is the inward unit normal to~$\Theta$ at~$\gamma_M(s)$ with $\vec{n}(0)=\vec{n}_M$ and where $\rho(s)>0$ is the curvature in $\mathbb{R}^3$ of $\gamma_M(s)$. If we introduce the binormal unit vector $\vec{b}(s)$ as the cross product of $\vec{t}(s)$ and $\vec{n}(s)$, 
\[
\vec{b}(s):=\vec{t}(s)\times \vec{n}(s),\quad \vec{b}_M:=\vec{t}_M\times \vec{n}_M,
\] 
then the three orthogonal vectors $(\vec{t}(s),\vec{n}(s), \vec{b}(s))$ form the Frenet-Serret trihedron at $\gamma_M(s)$ (the frame $(\vec{t}(s),\vec{n}(s), \vec{b}(s))$ is an orthonormal basis spanning $\mathbb{R}^3$).
The dot denotes differentiation with respect to arclength $s$ along
$\gamma_M$. We define the torsion $\tau(s)$ by
$\dot{\vec b}(s)=\tau(s)\vec n(s)$. With this convention, the Frenet
formulas read
\begin{equation}\label{systtnb}
\left(
\begin{array}{c}
\dot{\vec{t}}(s)  \\
\dot{\vec{n}}(s)   \\
\dot{\vec{b}}(s)
\end{array}
\right)
=
\left(
\begin{array}{ccc}
0  & \rho(s)  & 0   \\
-\rho(s)  & 0  & -\tau(s)  \\
0  & \tau(s)  &   0
\end{array}
\right) 
\left(
\begin{array}{c}
{\vec{t}}(s)  \\
{\vec{n}}(s)   \\
{\vec{b}}(s)
\end{array}
\right).
\end{equation}
Differentiating $\dot{\vec t}=\rho\vec n$ at $M$ gives
\[
\vec{t}(s)=\vec{t}_M+s\rho(0)\vec{n}_M+\frac{s^2}{2}\Big(-\rho^2(0)\vec{t}_M+\dot{\rho}(0)\vec{n}_M-\rho(0)\tau(0)\vec{b}_M\Big)+O(s^3).
\]
Integration in $s$, with $\rho_M=\rho(0)$ and $\tau_M=\tau(0)$, gives the following local coordinates near $\mathcal C_{Q_0}$ for sufficiently small $s_0$,
\begin{equation}\label{sysofcoords}
\left\{ \begin{array}{l}
\partial\Omega \ni P=(M,s)\in \mathcal{C}_{Q_0}\times (-s_0,s_0) \rightarrow \gamma_M(s)\in\partial\Omega,\\
\gamma_M(s)=M+(s-\frac{s^3}{6}\rho^2_M)\vec{t}_M+ \Big(\rho_M\frac{s^2}{2}+\dot{\rho}_M\frac{s^3}{6}\Big)\vec{n}_M-\rho_M\tau_M\frac{s^3}{6}\vec{b}_M+O(s^4).
\end{array} \right.
\end{equation}
\begin{rmq}
From now on, for small $s$ we identify everywhere $P=(M,s)$ with $\gamma_M(s)$.
\end{rmq}
The apparent contour $\mathcal C_{Q_0}$ is the zero set on
$\partial\Omega$ of $P\longmapsto \vec n_P\cdot\omega(P,Q_0)$.
At $M\in\mathcal C_{Q_0}$, the derivative of this function along
$\gamma_M$ is $-\rho_M$, by~\eqref{systtnb}. Thus the contour is
smooth near $M$, and $\gamma_M(s)$ lies on the illuminated side
for small negative $s$. Notice that $\vec{t}_M$ is not necessarily perpendicular to $\mathcal{C}_{Q_0}$.

\begin{lemma}[Coordinates near the apparent contour]\label{lem:contour-coordinates}
Fix $c_0>0$ and assume that $a\ge c_0$. At each
$M\in\mathcal C_{Q_0}$, the geodesic $\gamma_M$ crosses the apparent
contour at an angle bounded away from zero, uniformly in $M$ and
$Q_0$. More precisely, if $M'$ denotes the unit tangent to
$\mathcal C_{Q_0}$ at $M$, then
\[
 |\vec b_M\cdot M'|
 =\frac{\rho_M}{\sqrt{\rho_M^2+\tau_M^2}}\ge c>0 .
\]

The coordinates $P=\gamma_M(s)$ in~\eqref{sysofcoords} may be
chosen for $|s|<s_0$, with $s_0>0$ independent of $Q_0$. A
uniformly bounded number of coordinate neighbourhoods of fixed size
covers $\mathcal C_{Q_0}$, and the coordinate maps have uniform
bounds on their derivatives of each fixed order. In these coordinates,
\[
 \dist_{\partial\Omega}\bigl(\gamma_M(s),\mathcal C_{Q_0}\bigr)
 \sim |s|,\qquad |s|<s_0 ,
\]
with constants independent of $M$ and $Q_0$.
\end{lemma}
\begin{proof}
We differentiate $\vec n_M\cdot(M-Q_0)=0$ along the apparent contour.
Since
$\vec n_M\cdot M'=0$ and $M-Q_0=|M-Q_0|\vec t_M$, we obtain
$(D_{M'}\vec n)\cdot\vec t_M=0$. Here $D_v\vec n$ denotes
the derivative of the inward unit normal in the tangent direction
$v$. With our choice of normal, the second fundamental form is
$\mathrm{II}_M(v,w)=-(D_v\vec n)\cdot w$.
By its symmetry, $(D_{\vec t_M}\vec n)\cdot M'=0$ as well.
Now the second equation in~\eqref{systtnb} gives
$D_{\vec t_M}\vec n=-\rho_M\vec t_M-\tau_M\vec b_M$. Hence
\[
 \rho_M(\vec t_M\cdot M')+\tau_M(\vec b_M\cdot M')=0,
 \qquad
 |\vec b_M\cdot M'|
 =\frac{\rho_M}{\sqrt{\rho_M^2+\tau_M^2}} .
\]
The last equality follows since $M'$ is a unit vector in the plane
spanned by $\vec t_M$ and $\vec b_M$. Strict convexity gives a
uniform positive lower bound for $\rho_M$, and smoothness of the
normal gives a uniform upper bound for $|D_{\vec t_M}\vec n|$.
Thus the angle between $\vec t_M$ and the contour stays bounded
away from zero.

We may choose the size of these coordinate neighbourhoods
independently of $Q_0$ for $a\ge c_0$. Indeed, $|P-Q_0|\ge c_0$
on $\partial\Omega$, so the function defining the contour has
uniformly bounded derivatives of every fixed order. Its derivative
along $\gamma_M$ is bounded away from zero at $s=0$. The implicit
function theorem therefore gives contour charts of a fixed radius,
with uniform derivative bounds. We need only a uniformly bounded
number of such charts, since their centres may be chosen a fixed
distance apart on the compact surface $\partial\Omega$. The
geodesics depend smoothly on their initial points and directions,
so the same bounds hold for the coordinates $(M,s)$ in
\eqref{sysofcoords}. In particular, for $P=\gamma_M(s)$ the distance along $\partial\Omega$
from $P$ to $\mathcal C_{Q_0}$ is at most $|s|$, the length of the
arc from $M$ to $P$. We now show that every point of the contour is at distance at least
$c|s|$ from $P=\gamma_M(s)$. Along $\gamma_M$, the function
\[
 P\longmapsto \vec n_P\cdot\omega(P,Q_0)
\]
vanishes at $s=0$ and has derivative $-\rho_M$ there. For small
$|s|$ its derivative remains bounded above by a negative constant,
so its absolute value at $P$ is at least $c|s|$. On the other hand,
this function vanishes at every $Y\in\mathcal C_{Q_0}$ and its
gradient along $\partial\Omega$ is uniformly bounded. Its absolute
value at $P$ is therefore at most $C\dist_{\partial\Omega}(P,Y)$.
Taking the infimum over $Y\in\mathcal C_{Q_0}$ gives
$\dist_{\partial\Omega}(P,\mathcal C_{Q_0})\ge(c/C)|s|$.
\end{proof}

\begin{proposition}[Boundary normal derivative]\label{propformdnu}
Let $u$ solve~\eqref{WEOC3} with $a\ge c_0$. In the stated Fourier convention, for all $t\in\mathbb R$,
\begin{equation}\label{formdnu}
\begin{aligned}
 (\chi(hD_t)\partial_\nu u_+)(t,P,Q_0)
 &=\frac{1}{2\pi}\int e^{it\tau}\chi(h\tau)\tau^2
 \frac{e^{-i\tau|P-Q_0|}}{|P-Q_0|}a_{Q_0}(\tau,P)\,d\tau\,, 
\end{aligned}
\end{equation}
where $a_{Q_0}(\tau,\cdot)\in C^\infty(\partial\Omega)$ for each $\tau>0$. There is $\tau_0>0$,
depending only on $c_0$ and $\Theta$, such that the following assertions hold for $\tau\ge\tau_0$.
\begin{enumerate}
\item for $P \in\partial\Omega$ in the illuminated region, (which corresponds, for $P=(M,s)$ close to $\mathcal C_{Q_0}$, to  $s< 0$), $a_{Q_0}(\tau,P)$ is a classical symbol of degree $0$ with respect to $\tau$, and this holds  uniformly with respect to $Q_0$ on every fixed region separated from $\mathcal C_{Q_0}$;
\item for $P\in\partial\Omega$ in the shadow region, (which corresponds, for $P=(M,s)$ close to $\mathcal C_{Q_0}$, to $s> 0$), $a_{Q_0}(\tau,P)$ is $O(\tau^{-\infty})$, and this holds for all its derivatives with respect to $P$, uniformly with respect to $Q_0$ on every fixed region separated from $\mathcal C_{Q_0}$;

\item for $P=(M,s)\in\partial\Omega$ near $\mathcal{C}_{Q_0}$, in the coordinate system defined in \eqref{sysofcoords}, the following estimates hold true for every $j,k,N\in \mathbb{N}$
\begin{equation}\label{boundsforaQ0}
\left\{ \begin{array}{l}
|\partial^j_M\partial^k_s a_{Q_0}(\tau,P)|\leq c_{k,j}(\tau^{-1/3}+|s|)^{1-k}, \quad \text{ if } s\leq 0 \text{ (the illuminated region)}, \\
|\partial^j_M\partial^k_s a_{Q_0}(\tau,P)|\leq c_{k,N,j}\frac{\tau^{(k-1)/3}}{|1+s\tau^{1/3}|^{N}}, \quad \text{ if } s\geq 0 \text{ (the shadow region)},
\end{array} \right.
\end{equation}
where $\forall j,k,N$, the constants $c_{k,j}$, $c_{k,N,j}$ are independent of $Q_0$ if $a\ge c_0$.
\end{enumerate}
\end{proposition}
For a fixed source, Zworski gives a stationary representation of the
Dirichlet resolvent near a tangent ray~\cite[\S4, Prop.~4.1]{zw90}.
In Appendix~\ref{far:trace-review} we derive the estimates for the normal
derivative in the coordinates~$(M,s)$ uniformly for~$a\ge c_0$.

\begin{rmq} 
Taking $l=\tau^{1/3}s$, $P=(M,\tau^{-1/3}l)$, the estimates \eqref{boundsforaQ0} become:
\begin{equation}\label{boundsforaQ0l}
\left\{ \begin{array}{l}
|\partial^j_M\partial^k_l a_{Q_0}(\tau,P)|\leq c_{k,j}\tau^{-1/3}(1+|l|)^{1-k}, \quad \text{ if } l\leq 0 \text{ (the illuminated region)}, \\
|\partial^j_M\partial^k_l a_{Q_0}(\tau,P)|\leq c_{k,N,j}\frac{\tau^{-1/3}}{|1+l |^{N}}, \quad \text{ if } l\geq 0 \text{ (the shadow region)}.
\end{array} \right.
\end{equation}
\end{rmq}

For $\tau>0$ define $a_{Q_0}$ by the exact Fourier transform identity
\begin{equation}\label{far:trace-exact}
 \widehat{\partial_\nu u_+}(\tau,P)
 =\tau^2 \frac{e^{-i\tau |P-Q_0|}}{|P-Q_0|}\,a_{Q_0}(\tau,P)\,.
\end{equation}
This fixes the normalization of the coefficient. In particular~\eqref{formdnu} has the inverse Fourier factor $1/(2\pi)$. Put
\begin{align}
 \Phi(P,Q,Q_0)&=|P-Q|+|P-Q_0|\,,\notag\\
 I(Q,Q_0,\tau)&=\int_{\partial\Omega}
 \frac{\tau\,a_{Q_0}(\tau,P)}{|P-Q||P-Q_0|}e^{-i\tau\Phi(P,Q,Q_0)}\,dP\,.
 \label{far:defI}
\end{align}
By~\eqref{ubardiez} we have $\widehat{u^\#}(\tau)=\tau I(Q,Q_0,\tau)/(4\pi)$ on $\tau>0$. Since $u^\#$ is real,~\eqref{far:cosine} gives
\begin{equation}\label{far:fourier-I}
 2\chi(hD_t)(u-u_{\mathrm{free}})
 =-\frac{1}{4\pi^2}\int_0^\infty e^{it\tau}\chi(h\tau)\tau
 \bigl(I(Q,Q_0,\tau)+\overline{I(Q,Q_0,\tau)}\bigr)\,d\tau\,.
\end{equation}
The estimate below is the stationary bound needed for the argument.
\begin{thm}[Stationary estimate]\label{thmbornes3D}
There exists $C$ such that, uniformly for $c_0\le r\le a$ and $\tau$ large,
\begin{equation}\label{estItau3D}
 |I(Q,Q_0,\tau)|\le C/(1+a)\,.
\end{equation}
\end{thm}
By Lemma~\ref{lemtimelocaliz}, Theorem~\ref{thmbornes3D} implies Proposition~\ref{thmdisp3D}
once $h_0$ is chosen so that the frequencies in $\operatorname{supp}\chi(h\cdot)$ lie in the
range of the stationary estimate. We now prove Theorem~\ref{thmbornes3D} by decomposing the boundary integral.
Fix $\epsilon_0=1/1000$. Let $\chi_0\in C^{\infty}_0((-2,2))$, equal to $1$ on $[-1,1]$ and such that $0\leq \chi_0\leq 1$. Let also
\[
\chi_{+}(s):=(1-\chi_0(s))1_{s<0},\quad \chi_{-}(s):=(1-\chi_0(s))1_{s>0},
\]
so that $\chi_0+\chi_+ +\chi_{-}=1$ everywhere. We split the integral defining $I(Q,Q_0,\tau)$ in three parts, according to this decomposition,
\[
I(Q,Q_0,\tau)=\sum_{*\in\{0,\pm\}}I_*(Q,Q_0,\tau).
\]
In the coordinates $P=(M,s)$ near the apparent contour, the multiplier of the integrand in $I_*$ is $\chi_*(\tau^{1/3-\epsilon_0}s)$. Outside these coordinates, the multipliers are extended by constants in the illuminated and shadow regions. In these notations, $I_+$ corresponds to the illuminated part, $I_-$ to the shadow part, while $I_0$ is the diffractive part. The surface measure in the coordinates $(M,s)$ is $dP=J(M,s)\,dM\,ds$, where $dM$ is arclength and $J$ is the positive surface Jacobian. At $s=0$, $J=|M'\times\vec t_M|$ with $M'$ the unit tangent of the contour.

\begin{lemma}\label{lemestimI_-}
Under the shadow estimates of Proposition~\ref{propformdnu}, $|I_-|\le C_N\tau^{-N}/(1+a)$ for every $N$.
\end{lemma}
\begin{proof}
The lemma follows from Proposition \ref{propformdnu} (using case $(2)$ and the second equation in \eqref{boundsforaQ0}, case $(3)$). Near the contour on this support, $s\tau^{1/3}\ge\tau^{\epsilon_0}$. The second bound in~\eqref{boundsforaQ0}, with as many powers of decay as needed, absorbs the leading factor $\tau$. Outside the contour coordinates the assumed rapid decay applies directly. The surface area is finite, $|P-Q_0|\ge a$ and $|P-Q|\ge c_0$.
\end{proof}

\subsection[The illuminated part]{The illuminated part \texorpdfstring{$I_+$}{I+}}

For any two distinct points $X,Y$, we write
$\omega(X,Y)=\frac{X-Y}{|X-Y|}$
for the unit vector pointing from $Y$ to $X$. Thus $\omega(P,Q_0)$
points from the source to $P$, and $\omega(Q,P)$ from $P$ to the
observation point. We write $d_0=|P-Q_0|$ and $d=|P-Q|$.
Differentiating the two distances with respect to $P$
gives
\[
 \nabla_P\Phi=\omega(P,Q_0)-\omega(Q,P).
\]
At a strictly illuminated critical point on the surface,
$\omega(P,Q_0)\cdot\vec n_P>0$. The two directions have the same
tangential component and, since they are unit vectors, their normal
components have equal absolute values. If the normal components agree,
then $\omega(Q,P)=\omega(P,Q_0)$ and $P$ is the illuminated entry point
of the chord $[Q_0,Q]$. If they have opposite signs, the ray reflects at $P$. In this case
$\nabla_P\Phi=2(\omega(P,Q_0)\cdot\vec n_P)\vec n_P$ points into
the obstacle. By strict convexity, every point $X\in\Theta\setminus\{P\}$ lies
strictly on the inward side of the tangent plane at $P$, so
$\vec n_P\cdot(X-P)>0$. Since $\nabla_P\Phi$ is a positive multiple
of $\vec n_P$, we obtain $\nabla_P\Phi\cdot(X-P)>0$.
By convexity of the sum of the two distances, $P$ is its unique minimizer on~$\Theta$.

{If~$[Q_0,Q]$ misses~$\Theta$, the gradient of~$\Phi$ never vanishes on~$\Theta$, since equality of the two unit directions would place~$P$ on the segment. The minimum over~$\Theta$ is therefore attained on the boundary, where the gradient is a nonzero inward normal. The two directions have equal tangential components and opposite normal components, with~$\omega(P,Q_0)\cdot\vec n_P>0$. This gives the unique reflection point~$P_-$, which is the only illuminated critical point in this case.

If~$[Q_0,Q]$ meets the interior of~$\Theta$, the triangle inequality gives~$\Phi\ge |Q-Q_0|$ with equality on the entire segment inside~$\Theta$. This rules out a reflection point, which would be the unique minimizer over~$\Theta$. Of the two intersections with~$\partial\Omega$, only the first one from~$Q_0$, denoted by~$P_+$, is illuminated. It is the unique illuminated critical point.

If the segment is tangent to~$\partial\Omega$, its point of contact minimizes~$\Phi$, ruling out reflection elsewhere. At a critical point on~$\mathcal C_{Q_0}$ the two unit directions have the same tangential component of length one, so they agree and the segment is tangent there. Thus in the tangent case the contact point is the unique critical point in~$\partial\Omega^+_{Q_0}$ and none is strictly illuminated.}

At a critical point $P$, we consider the geodesic on $\partial\Omega$
starting from $P$ with velocity $e\in T_P\partial\Omega$.
The quantity $\nabla^2_{\partial\Omega}\Phi[e,e]$ is the second
derivative of $\Phi$ along this geodesic at $P$. The acceleration
of the geodesic at $P$ is normal to the boundary, and
$\mathrm{II}_P(e,e)$ denotes its component along the inward unit
normal $\vec n_P$. Differentiating the two distances
$|P-Q_0|$ and $|P-Q|$ twice along the geodesic gives
\begin{equation}\label{casilumin}
{\color{correctionverte}
 \nabla^2_{\partial\Omega}\Phi[e,e]=
 \frac{|e|^2-(\omega(P,Q_0)\cdot e)^2}{d_0}
 +\frac{|e|^2-(\omega(Q,P)\cdot e)^2}{d}
 +\bigl(\omega(P,Q_0)-\omega(Q,P)\bigr)\cdot\vec n_P\,\mathrm{II}_P(e,e)\,.
}
\end{equation}
We write $\kappa=\omega(P,Q_0)\cdot\vec n_P$ and denote by $\phi$ the angle of incidence measured from
the tangent plane, so $\kappa=\sin\phi$.
At a critical point we take the first tangent coordinate $x_1$ along the tangential component of
$\omega(P,Q_0)$, and the second tangent coordinate $x_3$ perpendicular to it. At normal incidence, either
tangent direction can be chosen for $x_1$. We place the origin at $P$ and choose the positive $x_2$-axis
in the direction of the inward unit normal $\vec n_P$.
The tangent plane at $P$ is then given by $x_2=0$.
Near $P$, we write the boundary as the graph $x_2=S(x_1,x_3)$,
with $S(0,0)=0$ and $\nabla S(0,0)=0$. Thus~\eqref{casilumin} gives the Hessian at $P_-$ in the coordinates $(x_1,x_3)$,
\[
 2\sin\phi
 \begin{pmatrix}
  \partial_{x_1}^2S & \partial_{x_1}\partial_{x_3}S\\
  \partial_{x_3}\partial_{x_1}S & \partial_{x_3}^2S
 \end{pmatrix}_{(0,0)}
 +\left(\frac1d+\frac1{d_0}\right)
 \begin{pmatrix}\sin^2\phi&0\\0&1\end{pmatrix}.
\]
At the entry point $P_+$, the points $Q_0,P_+,Q$ lie in this order
on the same line. Hence $\omega(P_+,Q_0)=\omega(Q,P_+)$, and the
coefficient of the second fundamental form in~\eqref{casilumin}
vanishes. The first two terms of~\eqref{casilumin} give the Hessian
at $P_+$ in the coordinates $(x_1,x_3)$,
$\left(\frac1d+\frac1{d_0}\right)
 \begin{pmatrix}\sin^2\phi&0\\0&1\end{pmatrix}$.
In particular its smaller
eigenvalue is $(1/d+1/d_0)\sin^2\phi$. This is the degeneracy that has to be estimated
uniformly as the chord approaches a tangent line.

\begin{lemma}\label{lemestimI_+}
For every fixed $\kappa_*>0$, the illuminated contribution restricted by a smooth cutoff to $\kappa\ge\kappa_*$ is bounded by $C_{\kappa_*}/(1+a)$, given the transverse trace bounds of Proposition~\ref{propformdnu}.
\end{lemma}
\begin{proof}
Use finitely many fixed surface charts. The amplitude in~\eqref{far:defI}, divided by its factor $\tau$, has uniformly bounded $C^j$ norms times $[(1+a)(1+r)]^{-1}$. For bounded $r$, the phases after subtraction of their constants form a compact smooth family, including the limits $|Q_0|\to\infty$ in which the incident distance becomes affine. Every critical point in the fixed incidence cutoff has positive definite Hessian by~\eqref{casilumin}, uniformly there since $1/d\gtrsim 1$. The argument in the affine limit is identical, with the $d_0^{-1}$ term set to zero. A finite covering of the compact phase and spatial parameters gives fixed neighbourhoods with a uniform lower bound on the gradient or a uniform nondegenerate stationary phase estimate in dimension two. Integration by parts in the first neighbourhoods and stationary phase~\cite[\S7.7]{Hor3} in the second give $C\tau^{-1}$ times the amplitude bounds.

For $r$ large, fix the origin inside the obstacle and let $e_{Q,Q_0}=\omega(Q,0)+\omega(Q_0,0)$. We use
\begin{equation*}
 \Phi-(|Q|+|Q_0|)=-P\cdot e_{Q,Q_0}+O_{C^j(P)}((1+r)^{-1})\,,
\end{equation*}
for each fixed $j$. For an arbitrarily large fixed $A$, first consider $|e_{Q,Q_0}|\ge A/(1+r)$. The normalized direction $e_{Q,Q_0}/|e_{Q,Q_0}|$ has inner product with $\omega(Q_0,0)$ equal to $|e_{Q,Q_0}|/2$. When $|e_{Q,Q_0}|$ is sufficiently small depending on $\kappa_*$, this direction has tangential projection bounded below on the cutoff $\kappa\ge\kappa_*$. To see this, $-\omega(Q_0,0)$ differs from $\omega(P,Q_0)$ by $O((1+r)^{-1})$. A unit vector sufficiently close to either normal at $P$ would then have inner product of absolute value at least $\kappa_*/2$ with $\omega(Q_0,0)$. Choosing $A$ large absorbs the $O((1+r)^{-1})$ remainder in the gradient. We can integrate by parts for the phase divided by $|e_{Q,Q_0}|$. On the range where $|e_{Q,Q_0}|$ is bounded below by the fixed small constant just used, the same normalized family has only uniformly nondegenerate critical points in its affine limits, since the restriction to a strictly convex surface of a unit linear phase has nondegenerate critical points. For large $r$, compactness and the small $C^j$ perturbation give uniform stationary phase or nonstationary estimates. In either range the gain is bounded by $C/(\tau |e_{Q,Q_0}|)$, using absolute integration when $\tau |e_{Q,Q_0}|\le1$.

It remains to consider $|e_{Q,Q_0}|\le A/(1+r)$. Since $\omega(Q,0)$ and $-\omega(Q_0,0)$ differ by
$O((1+r)^{-1})$, expanding the two distances gives
\begin{align*}
 (1+r)(\Phi-|Q|-|Q_0|)
 ={}&-(1+r)P\cdot e_{Q,Q_0}\\
 &+\frac{1+r}{2}\left(\frac1{|Q|}+\frac1{|Q_0|}\right)
 \left|P-\left(P\cdot\omega(Q_0,0)\right)\omega(Q_0,0)\right|^2
 +O_{C^j(P)}((1+r)^{-1})
\end{align*}
for every fixed $j$. The quadratic term has zero derivative along $\omega(Q_0,0)$.
The derivative of the linear term in that direction is
$-(1+r)|e_{Q,Q_0}|^2/2=O((1+r)^{-1})$. At a critical point of $\Phi$ on $\partial\Omega$, all tangential derivatives
vanish, so $\nabla_P((1+r)\Phi)$ is parallel to $\vec n_P$. On the transverse support,
$|\vec n_P\cdot\omega(Q_0,0)|\ge\kappa_*/2$ for large $r$, so the gradient at such a critical point is
$O((1+r)^{-1})$. At other points its normal component is bounded by
$C((1+r)^{-1}+|\nabla_{\partial\Omega}((1+r)\Phi)|)$ by the same calculation.
The Hessian in $\R^3$ of the quadratic term is uniformly positive definite on
the tangent plane, since $\omega(Q_0,0)$ makes an angle bounded away from zero
with this plane. In the Hessian of $(1+r)\Phi$ on $\partial\Omega$, the coefficient
of the second fundamental form is $\nabla_P((1+r)\Phi)\cdot\vec n_P$.
Thus wherever the tangential gradient is small the surface Hessian is uniformly positive for
large $r$. The derivatives of the normalized phase are uniformly bounded. Stationary phase
and integration by parts on a finite partition give $C\min(1,(1+r)/\tau)$ with the factor
$\tau/[(1+a)(1+r)]$ removed. This completes the proof.
\end{proof}

\subsection{Uniform bound for the illuminated contribution}
\label{far:illuminated-complete}

We prove $|I_+|\le C/(1+a)$ for $c_0\le r\le a$. We take the factor $\tau/[(1+a)(1+r)]$ out of~\eqref{far:defI} and set $\lambda=\tau/(1+r)$. It suffices to bound the remaining integral by $C/\lambda$. For $\lambda\le1$ this follows from the boundedness of the amplitude and the finite area of $\partial\Omega$. We assume $\lambda\ge1$ below.

Lemma~\ref{lemestimI_+} treats $\kappa=\omega(P,Q_0)\cdot\vec n_P\ge\kappa_*$ for any fixed $\kappa_*>0$. Near the apparent contour we keep the cutoff $\chi_+(\tau^{1/3-\epsilon_0}s)$. Along $\gamma_M$, the derivative of the incident unit direction vanishes at $s=0$, since $\dot\gamma_M(0)=\vec t_M=\omega(M,Q_0)$. Thus~\eqref{systtnb} gives $\kappa=-\rho_Ms+O(s^2)$. On the support of the cutoff, $\kappa\sim |s|\gtrsim\tau^{-1/3+\epsilon_0}$. The remaining distance factor $(1+a)(1+r)/(|P-Q_0||P-Q|)$ has uniformly bounded surface derivatives since $c_0\le r\le a$. By~\eqref{boundsforaQ0}, the normalized amplitude is $O(\kappa)$ and its derivatives of order $j$ are $O(\kappa^{1-j})$ there, including derivatives of the cutoff. Extended by zero, it has bounded first derivatives and second derivatives bounded by $C/(\tau^{-1/3}+|\kappa|)$ near the contour.

\begin{lemma}[Estimate near a tangent chord]\label{far:near-chord}
Let $M\in\mathcal C_{Q_0}$. Suppose the oriented line from $Q_0$ to $Q$ passes sufficiently close to $M$ in a direction sufficiently close to $\vec t_M$. Suppose also that the projection of $M$ onto this line lies between $Q_0$ and $Q$, at distances comparable to $1+a$ and $1+r$, respectively. The contribution to $I_+$ from a small fixed neighbourhood of $M$, with a smooth cutoff, is bounded by $C/(1+a)$ uniformly up to and including tangency.
\end{lemma}

\begin{proof}
We take the line from $Q_0$ to $Q$ as the $x_1$-axis and the projection of $M$ as origin. The second unit vector is the normalized projection of $\vec n_M$ onto the plane perpendicular to the line, and the third is the cross product of the first two. At tangency this is the frame $(\vec t_M,\vec n_M,\vec b_M)$. In these coordinates the boundary is $P=(x_1,S(x_1,x_3),x_3)$ and both endpoints lie on the $x_1$-axis. Subtracting the distance along this axis from each of $|P-Q_0|$ and $|P-Q|$ gives
\begin{equation*}
 (1+r)(\Phi-|Q-Q_0|)=(S^2+x_3^2)
 \left(\frac{1+r}{|P-Q_0|+x_1-(Q_0)_1}
       +\frac{1+r}{|P-Q|+(Q)_1-x_1}\right).
\end{equation*}
Here $(Q_0)_1$ and $(Q)_1$ are the first coordinates of the endpoints. The denominators are comparable to $1+a$ and $1+r$, respectively. The factor in parentheses is therefore positive, bounded above and below, with uniformly bounded derivatives of each fixed order.

At tangency $S(0,0)=0$, $\nabla S(0,0)=0$ and $\partial_{x_1}^2S(0,0)=\rho_M>0$. Along $x_3=0$ the phase difference contains the square of $S(x_1,0)=\rho_M x_1^2/2+O(x_1^3)$, while its second derivative in $x_3$ at $M$ is positive. For all nearby chords this second derivative stays bounded below on a fixed neighbourhood. For each $x_1$, write $x_3(x_1)$ for the point where the phase is smallest in $x_3$. At $x_3=0$ its $x_3$ derivative is a smooth multiple of $S(x_1,0)$. Taylor's formula for this derivative about $x_3(x_1)$ shows that $x_3(x_1)$ is also a smooth multiple of $S(x_1,0)$. The minimum of the phase difference $(1+r)(\Phi-|Q-Q_0|)$ is consequently $S(x_1,0)^2$ times a smooth positive factor, bounded below since $|S(x_1,0)|\le |S(x_1,x_3)|+\|\partial_{x_3}S\|_\infty|x_3|$.

We take the square root of this minimum with the sign of $S(x_1,0)$. Its second derivative in $x_1$ is bounded below by a positive constant. The term containing $\partial_{x_1}^2S$ is bounded below, and all other terms contain $S$ or $\partial_{x_1}S$, both small. The minimum persists near the origin by the implicit function theorem. We denote its absolute value by $b_*$. Since the obstacle lies above the graph of $S$, the minimum is $+b_*$ if the line misses the obstacle, $-b_*$ if it crosses it, and zero at tangency. Taylor's formula about this minimum writes the signed root as $\pm b_*+\sigma^2$ in a smooth coordinate $\sigma$. The same formula in $x_3$ about $x_3(x_1)$ writes the increase of $(1+r)\Phi$ as $z^2$. In each case the increase is the square of the coordinate difference times a smooth factor bounded above and below by positive constants. These changes of variables and their inverses have uniformly bounded derivatives, and
\begin{equation*}
 (1+r)(\Phi-|Q-Q_0|)=(\pm b_*+\sigma^2)^2+z^2.
\end{equation*}

On $z=0$, the formula for the graph normal and $x_3(x_1)=O(S(x_1,0))$ give
\begin{equation}\label{far:chord-weight}
 |\kappa|
 \le C\bigl(|\partial_{x_1}S(x_1,0)|+|S(x_1,0)|\bigr)
 \le C(|\sigma|+b_*).
\end{equation}
For the second inequality, $S(x_1,0)$ is the signed root times a smooth positive factor, and $\partial_{x_1}(\pm b_*+\sigma^2)=O(|\sigma|)$. At tangency $x_3'(0)=0$, so the curve $z=0$ has tangent $\vec t_M$ there. Along this curve $ds/dx_1=1$ and $d\kappa/dx_1=-\rho_M$ at $M$. Both derivatives remain bounded away from zero for all nearby chords.

We first integrate in $z$. We subtract from the amplitude its value at $z=0$ times a fixed smooth even cutoff equal to one near zero. Only the even part $q(z)$ of the difference contributes. It satisfies $q(0)=q'(0)=0$. The Lipschitz bound gives $|(q(z)/z)'|\le C/|z|$. On $|z|\le c(\tau^{-1/3}+|\kappa(\sigma,0)|)$, the bounded first derivatives of $\kappa$ imply that $\tau^{-1/3}+|\kappa(\sigma,z)|$ is comparable to its value at $z=0$. Taylor's formula and the bound on the second derivatives of the amplitude then give $|(q(z)/z)'|\le C/(\tau^{-1/3}+|\kappa(\sigma,0)|)$. One integration by parts against $e^{-i\lambda z^2}$ gives
\begin{equation*}
 \left|\int e^{-i\lambda z^2}q(z)\,dz\right|
 \le\frac{1}{2\lambda}\int |(q(z)/z)'|\,dz
 \le\frac{C}{\lambda}\bigl(1+|\log(\tau^{-1/3}+|\kappa(\sigma,0)|)|\bigr).
\end{equation*}
The integral of this bound in $\sigma$ is $O(\lambda^{-1})$, since $|d\kappa/d\sigma|\ge c$ on $z=0$ and $|\log|\kappa||$ is integrable at zero.

The integral of the fixed cutoff in $z$ is $O(\lambda^{-1/2})$. It remains to obtain the same bound in $\sigma$ for the phase $(\pm b_*+\sigma^2)^2$. By~\eqref{far:chord-weight}, the amplitude at $z=0$, including the Jacobian, is $O(|\sigma|+b_*)$ with bounded first derivative. If $b_*\le\lambda^{-1/2}$, its absolute integral over $|\sigma|\le3\lambda^{-1/4}$ is $O(\lambda^{-1/2})$. If $b_*>\lambda^{-1/2}$, we write $\sigma=\sqrt{b_*}\,v$ on $|\sigma|\le3\sqrt{b_*}$. The critical points of $(\pm1+v^2)^2$ are nondegenerate. The supremum and total variation of the amplitude, including $d\sigma/dv$, are $O(b_*)$. The second derivative estimate near these points and integration by parts elsewhere give $Cb_*(\lambda b_*^2)^{-1/2}=C\lambda^{-1/2}$. In both cases, on each remaining interval $|\sigma|\sim L$ the phase derivative has size comparable to $L^3$. One integration by parts gives $C/(\lambda L^2)$. Summing over dyadic $L\gtrsim\max(\lambda^{-1/4},\sqrt{b_*})$ gives $C\lambda^{-1/2}$. The two integrations thus give $C/\lambda$ before we restore the factor $\lambda/(1+a)$.
\end{proof}

We record the derivatives along the contour for the remaining positions of $Q$. The expansion in $s$ will also be used for $I_0$. As in~\eqref{sysofcoords}, $P=\gamma_M(s)$, and we write
\begin{equation*}
 \Phi_0(M)=|Q-M|+|Q_0-M|,\qquad
 \omega(Q,M)=\alpha\vec t_M+\beta\vec n_M+\gamma\vec b_M,\qquad
 \delta_M^2=1-\alpha.
\end{equation*}

\begin{lemma}[Derivatives at the apparent contour]\label{far:illuminated-derivatives}
Let $M'$ and $M''$ be the first two derivatives of $M$ with respect to arclength along $\mathcal C_{Q_0}$. Then
\begin{align}
 \partial_M\Phi_0
 &=\delta_M^2\vec t_M\cdot M'-\gamma\vec b_M\cdot M',\label{far:contour1}\\
 \partial_M^2\Phi_0
 &=\frac{1-(\vec t_M\cdot M')^2}{|Q_0-M|}
   +\frac{1-(\omega(Q,M)\cdot M')^2}{|Q-M|}
   +(\vec t_M-\omega(Q,M))\cdot M''.\label{lemphiO}
\end{align}
Along $\gamma_M$ we have
\begin{equation}\label{derivbounds}
 \Phi(M,s)=\Phi_0(M)+s\delta_M^2+\tfrac12s^2F_2+\tfrac16s^3F_3+O(s^4),
\end{equation}
where
\begin{equation*}
 F_2=-\rho_M\beta+\frac{1-\alpha^2}{|Q-M|},\quad
 F_3=-(1-\alpha)\rho_M^2-\dot\rho_M\beta+\rho_M\tau_M\gamma
                  +\frac{3\alpha F_2}{|Q-M|}.
\end{equation*}
In particular $|F_2|+|F_3|\le C\delta_M$. The coefficient of $s^4$ in the remainder has uniformly bounded derivatives of each fixed order in $(M,s)$.
\end{lemma}
\begin{proof}
The gradient at $M$ of the sum of the distances is $\vec t_M-\omega(Q,M)$. Its scalar product with $M'$ gives~\eqref{far:contour1}, since $\vec n_M\cdot M'=0$. A second derivative of either distance gives the squared length of the component of $M'$ perpendicular to its direction, divided by the distance, and the gradient applied to $M''$. This gives~\eqref{lemphiO}. In particular $\vec n_M\cdot M''=\mathrm{II}_M(M',M')\ge c$. For small $\delta_M$ the second fraction in~\eqref{lemphiO} is at least $c/(1+r)$, since $|\vec b_M\cdot M'|\ge c$.

For $d(s)=|Q-\gamma_M(s)|$, differentiation of $d(s)^2$ gives $d'(0)=-\alpha$, $d''(0)=F_2$ and $d'''(0)=-\omega(Q,M)\cdot\gamma_M'''(0)+3\alpha F_2/|Q-M|$. By~\eqref{systtnb}, $\gamma_M'''(0)=-\rho_M^2\vec t_M+\dot\rho_M\vec n_M-\rho_M\tau_M\vec b_M$, where $\dot\rho_M$ is the curvature derivative along $\gamma_M$. For the source distance the three derivatives are $1,0,-\rho_M^2$. Adding gives~\eqref{derivbounds}. Both distances are at least $c_0$, so the differentiated Taylor remainders are uniform. Finally $|\omega(Q,M)-\vec t_M|^2=2\delta_M^2$, which gives the bounds on $F_2,F_3$.
\end{proof}

\begin{lemma}[The illuminated contribution]\label{far:illuminated-bound}
Uniformly for $c_0\le r\le a$ and $\tau\ge\tau_0$, we have
\begin{equation*}
 |I_+(Q,Q_0,\tau)|\le \frac{C}{1+a}.
\end{equation*}
\end{lemma}
\begin{proof}
We use the following elementary estimate in two variables. A uniformly nondegenerate critical point gives $O(\lambda^{-1})$ for a uniformly Lipschitz amplitude on a small fixed neighbourhood. We subtract its value at the critical point times a smooth cutoff equal to one nearby. Stationary phase gives $O(\lambda^{-1})$ for the cutoff. The disk of radius $\lambda^{-1/2}$ contributes at most its area times a constant. On each annulus of radius $L\ge\lambda^{-1/2}$ the difference is $O(L)$ with bounded first derivatives and the phase gradient has size comparable to $L$. One integration by parts gives $O(L/\lambda)$ there, summable over dyadic $L$. Where the gradient is bounded below, one integration by parts gives $O(\lambda^{-1})$ directly.

\emph{Bounded $r$.} The observation points lie in a compact set. The phases, after subtracting $|Q_0|$, form a compact smooth family when we include the affine limits of the source distance as $|Q_0|\to\infty$. At an illuminated critical point with $\kappa>0$ the Hessian is positive definite by~\eqref{casilumin}. At $\kappa=0$, stationarity forces the tangential component of $\omega(Q,P)$ to equal the unit tangent $\omega(P,Q_0)$. Thus the two directions agree and the chord is tangent at $P$. Lemma~\ref{far:near-chord} applies in a neighbourhood of this configuration, including a source at infinity by passage to the limit in the two fractions in its proof. The first fraction then vanishes and the second stays bounded below. A finite covering gives the estimate.

\emph{Large $r$.} With the origin inside $\Theta$ as above, put $e_{Q,Q_0}=\omega(Q,0)+\omega(Q_0,0)$. Expanding both distances about the origin gives
\begin{subequations}\label{far:ambient-direction}
\begin{align}
 \omega(Q,M)-\vec t_M
 &=e_{Q,Q_0}+O_{C^j(M)}((1+r)^{-1}),\label{far:directions-at-origin}\\
 \Phi(M,s)-|Q|-|Q_0|
 &=-\gamma_M(s)\cdot e_{Q,Q_0}+O_{C^j(M,s)}((1+r)^{-1}).
\end{align}
\end{subequations}
Indeed $|Q|\sim1+r$, $|Q_0|\sim1+a$, and differentiating $(Q-P)/|Q-P|$ on the compact boundary gives the same order of error for every fixed $j$. On bounded ranges the errors are uniform since both distances are at least $c_0$.

If $(1+r)|e_{Q,Q_0}|\ge A$ for a sufficiently large fixed $A$, the phase in the second line divided by $|e_{Q,Q_0}|$ is within $O(1/A)$ in $C^j$ of a unit linear function restricted to the surface. Strict convexity gives uniform nondegeneracy at the critical points of each such linear function. By compactness in the unit direction the perturbed phase has the same lower bounds on the Hessian near those points and on the gradient elsewhere, up to a fixed factor. The preceding two-dimensional estimate, with parameter $\tau|e_{Q,Q_0}|$, gives $C/(\tau|e_{Q,Q_0}|)\le C/\lambda$.

Suppose now that $(1+r)|e_{Q,Q_0}|\le A$. All positive-order derivatives of $(1+r)\Phi$ are uniformly bounded. By~\eqref{far:directions-at-origin}, $(1+r)|\omega(Q,M)-\vec t_M|=O_A(1)$ and $(1+r)\delta_M^2=O_A((1+r)^{-1})$. When the first quantity is sufficiently small, the chord passes within $|Q-M|\,|\omega(Q,M)-\vec t_M|$ of $M$. Its direction is close to $\vec t_M$ and the projection of $M$ lies between the endpoints at distances comparable to $1+a$ and $1+r$, as follows from $Q_0=M-|Q_0-M|\vec t_M$ and $Q=M+|Q-M|\omega(Q,M)$. Lemma~\ref{far:near-chord} applies.

On the remaining part, either $(1+r)|\gamma|$ is bounded below, or it is small and $(1+r)|\beta|$ is bounded below, since $(1+r)(1-\alpha)=o(1)$. Smooth cutoffs at fixed thresholds have bounded derivatives by~\eqref{far:directions-at-origin}. In the first case~\eqref{far:contour1} and $|\vec b_M\cdot M'|\ge c$ give $|(1+r)\partial_M\Phi_0|\ge c$. This persists for small $|s|$, so one integration by parts in $M$ suffices.

If $\beta<0$ and $(1+r)|\beta|\ge c$, the inward normal derivative of $(1+r)\Phi$ at $M$ is $-(1+r)\beta\ge c$. The Euclidean Hessian of the sum of the distances is positive semidefinite. Differentiating along a surface geodesic adds $-(1+r)\beta\,\mathrm{II}_M$ to its restriction to the tangent plane, as in~\eqref{casilumin}. Thus the Hessian in geodesic coordinates at $M$ is uniformly positive and stays so on a small fixed neighbourhood. If the gradient at $M$ is sufficiently small, the inverse function theorem applied to the gradient gives a critical point in a slightly larger neighbourhood. Otherwise the gradient stays bounded below on a smaller neighbourhood of $M$. The two-dimensional estimate applies in either case.

If $\beta>0$ and $(1+r)\beta\ge c$, then $(1+r)F_2\le-c'$ for large $r$, since $(1+r)(1-\alpha^2)/|Q-M|=O_A((1+r)^{-2})$. This upper bound for $(1+r)\partial_s^2\Phi$ persists for small $|s|$. As $\partial_s\Phi(M,0)=1-\alpha\ge0$, we obtain $(1+r)\partial_s\Phi(M,s)\ge c'|s|$ on the illuminated side $s<0$. On $|s|\sim L$, putting $s=Lv$ gives an amplitude, including $ds/dv$, of size $O(L^2)$ with the same bound for its first two $v$ derivatives. The $v$ derivative of $(1+r)\Phi(M,Lv)$ has size at least $c'L^2$, and the next two derivatives are $O(L^2)$. Integration in absolute value or two integrations by parts therefore give $C\min(L^2,\lambda^{-2}L^{-2})$. The sum over dyadic $L$, split at $L=\lambda^{-1/2}$, is $O(\lambda^{-1})$. The contour has uniformly bounded length, so integration in $M$ preserves this bound.

All neighbourhoods above are fixed independently of $\tau$. We choose the neighbourhood in $s$ after fixing the thresholds for $\beta$ and $\gamma$. Its illuminated complement is covered by Lemma~\ref{lemestimI_+} with fixed $\kappa_*>0$. Restoring the factor $\lambda/(1+a)$ gives the assertion.
\end{proof}

\subsection[The diffractive part]{The diffractive part \texorpdfstring{$I_0$}{I0}}

We prove $|I_0(Q,Q_0,\tau)|\le C/(1+a)$ for $c_0\le r\le a$ and $\tau\ge\tau_0$. We set $l=\tau^{1/3}s$ and $P=(M,\tau^{-1/3}l)$. We include the surface Jacobian $J$ and the source distance factor in the amplitude by setting
\begin{equation*}
 b_{Q_0}(\tau,M,l)=
 \frac{1+a}{|P-Q_0|}\,\tau^{1/3}a_{Q_0}(\tau,P)J(M,\tau^{-1/3}l)\,.
\end{equation*}
Since $ds=\tau^{-1/3}dl$, the definition of $I_0$ gives
\begin{equation}\label{borneamontrer}
 (1+a)I_0=\int_{\mathcal C_{Q_0}}\int
 \tau^{1/3} e^{-i\tau\Phi(M,s)}
 \frac{\chi_0(l\tau^{-\epsilon_0})b_{Q_0}(\tau,M,l)}{|P-Q|}
 \,dl\,dM\,.
\end{equation}
By~\eqref{boundsforaQ0l} and the uniform bounds for $J$ and $(1+a)/|P-Q_0|$, the symbol $b_{Q_0}$ satisfies
\begin{equation}\label{boundsforbQ0l}
 |\partial_M^j\partial_l^k b_{Q_0}|
 \le
 \begin{cases}
 C_{j,k}(1+|l|)^{1-k},&l\le0,\\
 C_{j,k,N}(1+l)^{-N},&l\ge0
 \end{cases}
\end{equation}
for every $j,k,N$. A finite partition with uniform derivatives is available by Lemma \ref{lem:contour-coordinates}. In particular the length of $\mathcal C_{Q_0}$ is bounded uniformly.

We have $|P-Q|\sim (1+r)$ and $|P-Q_0|\sim 1+a\ge (1+r)$. Derivatives of $|P-Q|^{-1}$ in the surface charts are bounded by $C_j/(1+r)$. On $-2\tau^{\epsilon_0}\le l\le0$, the integral of $1+|l|$ is $O(\tau^{2\epsilon_0})$. The corresponding integral on $l\ge0$ is bounded by the rapid decrease in~\eqref{boundsforbQ0l}. Absolute integration of~\eqref{borneamontrer} thus gives $C\tau^{1/3+2\epsilon_0}/(1+r)$, which proves the desired bound for $1+r\ge\tau^{1/3+2\epsilon_0}$.

We henceforth assume $1+r\le\tau^{1/3+2\epsilon_0}$. Recall that $2\delta_M^2=|\omega(Q,M)-\vec t_M|^2$. With $\epsilon=1/20$, we divide the integral according to the size of $(1+r)^{1-\epsilon/2}\delta_M$. We take two smooth cutoffs in its square, adding up to one. The first is supported where $(1+r)^{1-\epsilon/2}\delta_M\ge c_1/2$, the second where $(1+r)^{1-\epsilon/2}\delta_M\le c_1$, for a sufficiently small fixed $c_1>0$.

\begin{lemma}[Directions separated from the tangent ray]\label{far:I0-separated}
On the part where $(1+r)^{1-\epsilon/2}\delta_M\ge c_1/2$, integration in $l$ gives a contribution $O_N(\tau^{-N})$ to~\eqref{borneamontrer} for every $N$, uniformly in $Q$ and $Q_0$.
\end{lemma}
\begin{proof}
Since $|s|\le2\tau^{-1/3+\epsilon_0}$, the lower bound on $\delta_M$ gives
\begin{equation*}
 \frac{|s|}{\delta_M}
 \le C\tau^{-1/3+\epsilon_0}(1+r)^{1-\epsilon/2}
 \le C\tau^{3\epsilon_0-\epsilon/6-\epsilon\epsilon_0}=o(1).
\end{equation*}
Here $3\epsilon_0<\epsilon/6$. The same comparison gives $\tau^{1/3}\delta_M\gtrsim\tau^{\epsilon_0}$.
The $l$ derivative of the normalized phase $\tau(\Phi-\Phi_0)/(\tau^{2/3}\delta_M^2)$ is $1+O(|s|/\delta_M+s^2/\delta_M+|s|^3/\delta_M^2)$. It is at least $1/2$ for large $\tau$. Its higher $l$ derivatives are uniformly bounded by~\eqref{derivbounds}. For $j=2,3$ this follows from $\tau^{(1-j)/3}|F_j|/\delta_M^2$ and the differentiated remainder, with the additional term $\tau^{-1/3}sF_3/\delta_M^2$ for $j=2$. For $j\ge4$ the bound follows from $\tau^{(1-j)/3}/\delta_M^2$. Each integration by parts in $l$ thus gives a factor $(\tau^{2/3}\delta_M^2)^{-1}\lesssim\tau^{-2\epsilon_0}$. By~\eqref{boundsforbQ0l}, the $L^1(dl)$ norms of the amplitude and each of its fixed-order $l$ derivatives are $O(\tau^{1/3+2\epsilon_0}/(1+r))$. The cutoff has compact support, so repeated integration by parts gives the assertion.
\end{proof}

On the support of the second cutoff, $\delta_M\le c_1(1+r)^{-1+\epsilon/2}$. We now separate the points $M$ according to the first two arclength derivatives of $\Phi_0$. We use smooth cutoffs in $(1+r)\partial_M\Phi_0$ and $(1+r)\partial_M^2\Phi_0$. On the first two parts, respectively, one of these quantities has absolute value at least $c_2/4$. The last part is supported where the sum of their absolute values is at most $c_2$. Here $c_2>0$ is fixed and sufficiently small.

\begin{lemma}[Integration along the apparent contour]\label{far:I0-contour}
Suppose $\delta_M\le c_1(1+r)^{-1+\epsilon/2}$. With the smooth cutoffs specified above, the contributions to~\eqref{borneamontrer} from
\begin{equation*}
 |\partial_M\Phi_0|\ge\frac{c_2}{4(1+r)}
 \qquad\text{and from}\qquad
 |\partial_M^2\Phi_0|\ge\frac{c_2}{4(1+r)}
\end{equation*}
are each bounded by $C$, uniformly in $Q,Q_0$ and $\tau$.
\end{lemma}
\begin{proof}
By~\eqref{far:directions-at-origin}, the derivatives of positive order of $\Phi(M,s)$ in arclength are $O((1+r)^{-1+\epsilon/2})$ on the whole chart whenever this support is nonempty. For $j=1,2$ differentiated Taylor expansion also gives
\begin{equation}\label{far:shifted-contour}
 \partial_M^j(\Phi(M,s)-\Phi_0(M))
 =O\bigl(|s| (1+r)^{-2+\epsilon/2}+s^2 (1+r)^{-1+\epsilon/2}+s^4\bigr)
 =o((1+r)^{-1})\,,
\end{equation}
uniformly. For the first term we use $\delta_M^2=|\omega(Q,M)-\vec t_M|^2/2$ and~\eqref{far:directions-at-origin}. For the second we use the formulas for $F_2,F_3$, the bounded derivatives of the frame and the differentiated direction bound. The last equality uses $(1+r)\le\tau^{1/3+2\epsilon_0}$ and $|s|\le2\tau^{-1/3+\epsilon_0}$.

The first arclength derivatives of the cutoffs in $(1+r)\partial_M\Phi_0$ and $(1+r)\partial_M^2\Phi_0$ are $O((1+r)^{\epsilon/2})$. The cutoff in $\delta_M^2 (1+r)^{2-\epsilon}$ has uniformly bounded first derivative, by~\eqref{far:directions-at-origin}. At fixed $l$ the full amplitude without $\tau^{1/3}$ is bounded by $C(1+|l|)/(1+r)$, and its first arclength derivative by $C(1+|l|)(1+r)^{-1+\epsilon/2}$.

Where $|\partial_M^2\Phi_0|\ge c/(1+r)$, the same lower bound with a smaller constant holds at height $s$ by~\eqref{far:shifted-contour}. We localize to intervals of length comparable to a small fixed multiple of $(1+r)^{-\epsilon/2}$ which meet this support. The bound on $\partial_M^3\Phi$ ensures a fixed sign and $|\partial_M^2\Phi|\gtrsim (1+r)^{-1}$ throughout each interval. The second derivative estimate of van der Corput on an interval bounds the integral by $((1+r)/\tau)^{1/2}$ times the sum of the amplitude supremum and the $L^1$ norm of its first derivative. This follows by splitting where $|\partial_M\Phi|\le (\tau (1+r))^{-1/2}$, using monotonicity there to bound the interval length, and integrating by parts on the complement. The partition derivatives are $O((1+r)^{\epsilon/2})$ and the intervals number $O((1+r)^{\epsilon/2})$. Integrating also in $l$ gives
\begin{equation*}
 C\tau^{1/3+2\epsilon_0}(1+r)^{-1+\epsilon/2}((1+r)/\tau)^{1/2}\le C\,.
\end{equation*}
Where $|\partial_M\Phi_0|\ge c/(1+r)$ we use instead one integration by parts in arclength, using~\eqref{far:shifted-contour}. The bound is $C\tau^{1/3+2\epsilon_0}\tau^{-1}(1+r)^{\epsilon/2}\le C$. 
The same bound holds when the derivative falls on
$\frac{1}{\partial_M\Phi}$, since
$ \partial_M\left(\frac{1}{\partial_M\Phi}\right)
 =-\frac{\partial_M^2\Phi}{(\partial_M\Phi)^2}$.
\end{proof}

\begin{lemma}[Integration in~$l$ for small contour derivatives]\label{far:I0-small-derivatives}
Suppose $\delta_M\le c_1(1+r)^{-1+\epsilon/2}$ and
\begin{equation*}
 |\partial_M\Phi_0|+|\partial_M^2\Phi_0|\le c_2/(1+r).
\end{equation*}
Then $\beta=\omega(Q,M)\cdot\vec n_M\sim (1+r)^{-1}$ and the inner integral in~\eqref{borneamontrer} is bounded by $C$, uniformly in $M,Q,Q_0$ and $\tau$.
\end{lemma}
\begin{proof}
By~\eqref{far:contour1}, $|\gamma|\le C(c_2/(1+r)+\delta_M^2)$. Also $(1+r)\delta_M^2\le c_1^2(1+r)^{-1+\epsilon}\le c_1^2$. The positive sum of the first two terms of~\eqref{lemphiO} lies between $c/(1+r)$ and $C/(1+r)$. Its last term is $-\beta\,\mathrm{II}_M(M',M')+O(\delta_M^2+|\gamma|)$. Taking $c_1,c_2$ small gives
\begin{equation}\label{suppbetaM}
 c/(1+r)\le\beta\le C/(1+r)\,.
\end{equation}
In particular $F_2\le -c/(1+r)$, since $1-\alpha^2\le2\delta_M^2$. The bounds $(1+r)(|s|\delta_M+s^2)=o(1)$ show that $-\partial_s^2\Phi$ is comparable to $(1+r)^{-1}$ on the entire support. We use the following phase bounds on $|l|\le2\tau^{\epsilon_0}$. Differentiation in $l$ with $s=\tau^{-1/3}l$ and $M$ fixed gives
\begin{equation*}
 -\partial_l^2(\tau\Phi)\sim\frac{\tau^{1/3}}{1+r},
 \qquad
 \partial_l(\tau\Phi)\big|_{l=0}=\tau^{2/3}\delta_M^2\ge c\frac{\tau^{2/3}}{(1+r)^2}\,.
\end{equation*}
The last bound uses $|\beta|\le\sqrt2\delta_M$. Integrating the second derivative gives
\begin{equation*}
 \partial_l(\tau\Phi)\ge c\frac{\tau^{1/3}}{1+r}
 \left(\frac{\tau^{1/3}}{1+r}+|l|\right)\qquad(l\le0)\,.
\end{equation*}
The upper bound for $-\partial_l^2(\tau\Phi)$ also gives $\partial_l(\tau\Phi)\ge c'\tau^{2/3}/(1+r)^2$ on $0\le l\le\min\{2\tau^{\epsilon_0},c_3\tau^{1/3}/(1+r)\}$, with $c_3>0$ sufficiently small. We will use this interval on the shadow side when $\tau^{1/3}\ge 1+r$.

We fix $M$. The amplitude in~\eqref{borneamontrer} is at most $C\tau^{1/3}(1+|l|)/(1+r)$ on $l\le0$ and at most $C_N\tau^{1/3}(1+l)^{-N}/(1+r)$ on $l\ge0$. We use smooth dyadic cutoffs on $|l|\sim 2^j$ with $j\ge 1$ and a cutoff on $|l|\le2$ for $j=0$. On a piece where $l=2^j\widetilde l$, the amplitude, including the Jacobian $2^j$, has~$C^2$ norm bounded by $C\tau^{1/3}2^{2j}/(1+r)$. In fact, the factor $b_{Q_0}$ and its first two derivatives in $\widetilde l$ are $O(2^j)$ by~\eqref{boundsforbQ0l}. Differentiating $|P-Q|^{-1}$ gives factors $2^j\tau^{-1/3}$, which are bounded since $2^j\lesssim\tau^{\epsilon_0}$ on the support. The same support bound gives bounded rescaled derivatives of $\chi_0$.

For derivative orders $k=2,3$ we have, on each such piece,
\begin{equation*}
 \bigl|\partial_{\widetilde l}^{k}(\tau\Phi)\bigr|
 \le C_k\frac{\tau^{1/3}2^{2j}}{1+r}\,,
\end{equation*}
where in the rescaled phase $s=\tau^{-1/3}2^j\widetilde l$. For $k=2$ this follows from $-\partial_s^2\Phi\sim(1+r)^{-1}$. For $k=3$ we use $\partial_s^3\Phi=O(\delta_M+|s|)$ from~\eqref{derivbounds}. The ratio of the resulting bound $C2^{3j}(\delta_M+|s|)$ to $\tau^{1/3}2^{2j}/(1+r)$ is at most $C(1+r)\tau^{-1/3}2^j(\delta_M+|s|)$, which is bounded on $2^j\lesssim\tau^{\epsilon_0}$. This uses $\delta_M\le c_1(1+r)^{-1+\epsilon/2}$ and $1+r\le\tau^{1/3+2\epsilon_0}$. These bounds include the piece $j=0$.

\emph{The case $\tau^{1/3}\le1+r$.} The integral on $l\ge0$ is bounded by the rapid decrease there. On the illuminated side with $|l|\le 2\sqrt{(1+r)/\tau^{1/3}}$, integration of $C\tau^{1/3}(1+|l|)/(1+r)$ gives a constant independent of $r,\tau$. For the remaining negative values of $l$, we use a smooth partition with $2^j\gtrsim\sqrt{(1+r)/\tau^{1/3}}$. The cutoff at this lower scale has bounded rescaled derivatives. The lower bound for $\partial_l(\tau\Phi)$ on $l<0$ gives
\begin{equation*}
 \partial_{\widetilde l}(\tau\Phi)\ge c\frac{\tau^{1/3}2^{2j}}{1+r}\,.
\end{equation*}
The upper bounds on the second and third derivatives give a bound $C(1+r)/(\tau^{1/3}2^{2j})$ for the reciprocal of the first derivative and its first two derivatives. In each integration by parts we divide the amplitude by the first derivative of the phase and differentiate the result. There are no boundary terms because the cutoffs are smooth and compactly supported. After two integrations by parts the integral on this piece is therefore bounded by
\begin{equation*}
 C\frac{\tau^{1/3}2^{2j}}{1+r}
 \left(\frac{1+r}{\tau^{1/3}2^{2j}}\right)^2
 =C\frac{1+r}{\tau^{1/3}2^{2j}}\,.
\end{equation*}
At the smallest retained scale this bound is $O(1)$. It decreases by a factor $1/4$ at each subsequent scale.

\emph{The case $\tau^{1/3}\ge1+r$.} On $l\ge c_3\tau^{1/3}/(2(1+r))$, integration of the shadow bound gives at most
\begin{equation*}
 C_N\frac{\tau^{1/3}}{1+r}
 \left(1+\frac{\tau^{1/3}}{1+r}\right)^{1-N}\le C
 \qquad(N\ge2)\,.
\end{equation*}
We multiply the original cutoff~$\chi_0(l\tau^{-\epsilon_0})$ by a smooth function of~$l(1+r)/\tau^{1/3}$ equal to one up to~$c_3/2$ and zero from~$c_3$ onwards. The transition lies in the range just estimated. This cutoff is constant near $l=0$. Its rescaled derivatives are bounded because its derivatives are supported on pieces where $2^j\sim \tau^{1/3}/(1+r)$, or on the piece $j=0$ when $\tau^{1/3}/(1+r)$ is bounded. On a retained rescaled piece the derivative of the phase satisfies
\begin{equation*}
 \partial_{\widetilde l}(\tau\Phi)\ge
 c\frac{\tau^{1/3}2^j}{1+r}
 \left(\frac{\tau^{1/3}}{1+r}+2^j\right)\,.
\end{equation*}
On negative dyadic pieces this is the bound in $l$ multiplied by $2^j$. On the retained positive interval it follows from $\partial_l(\tau\Phi)\ge c'\tau^{2/3}/(1+r)^2$ and $2^j\lesssim\tau^{1/3}/(1+r)$. On the piece $j=0$ the lower bound $c'\tau^{2/3}/(1+r)^2$ suffices, since $\tau^{1/3}/(1+r)\ge1$. The second and third phase derivatives are bounded by a constant times the displayed lower bound. Thus the reciprocal of the first derivative and its first two derivatives are bounded by a constant times the reciprocal of the displayed right-hand side. With the same amplitude bound as before, two integrations by parts give
\begin{equation*}
 C\frac{\tau^{1/3}2^{2j}}{1+r}
 \left[
   \frac{\tau^{1/3}2^j}{1+r}
   \left(\frac{\tau^{1/3}}{1+r}+2^j\right)
 \right]^{-2}
 = C\frac{1+r}{\tau^{1/3}}
 \left(\frac{\tau^{1/3}}{1+r}+2^j\right)^{-2}\,.
\end{equation*}
This is bounded by $C2^{-2j}$, so the sum over $j\ge0$ is bounded, yielding a uniform bound for the integral in $l$.
\end{proof}

The apparent contour has uniformly bounded length. Integrating the estimate of Lemma~\ref{far:I0-small-derivatives} in $M$ and adding the contributions of Lemmas~\ref{far:I0-separated} and~\ref{far:I0-contour} gives $|(1+a)I_0|\le C$. Combining the estimates for $I_+$, $I_0$ and $I_-$ proves~\eqref{estItau3D}. Lemma~\ref{lemtimelocaliz} now gives~\eqref{dispomega3}.

\section[One point close to the boundary]{The source stays away from the boundary and the observation point is close to it}\label{secclose}

Let $a=\dist(Q_0,\partial\Omega)\ge c_0>0$ and $r=\dist(Q,\partial\Omega)$. We denote by $G_D(Q,Q_0;\tau)$ the outgoing Dirichlet Green function of $-\Delta-\tau^2$. For $\tau>0$ our outgoing free Green function is $e^{i\tau|Q-Q_0|}/(4\pi|Q-Q_0|)$.

In the statement below $c_{\mathrm{obs}}$ specifies how close the observation point must be to the boundary. We choose it smaller than $c_0/4$, independently of $h$ and of the source position.

\begin{proposition}\label{prop-est2}
For each fixed $c_0>0$, there exist $0<c_{\mathrm{obs}}<c_0/4$ and $\tau_0>0$ such that, if $a\ge c_0$, $0\le r\le c_{\mathrm{obs}}$ and $\tau\ge\tau_0$, then
\begin{equation}\label{est2}
 |G_D(Q,Q_0;\tau)|\le C/a\,.
\end{equation}
There also exists $h_0>0$ such that~\eqref{eq:goal} holds for all such $Q,Q_0$, all $0<h\le h_0$ and all $t\in\R$.
\end{proposition}

The free wave already has size $O(1/a)$, since $|Q-Q_0|\ge a-r\ge a/2$. We first estimate the wave which must be added to it to impose the Dirichlet condition. Near a tangent ray we determine its coefficient from the incident spherical wave before the ray meets the boundary. We then use the Airy formula at $Q$, where the incident and reflected directions can be arbitrarily close.

\subsection{The incident spherical wave}

For $M$ on the apparent contour $\mathcal C_{Q_0}$ we use the frame of Section~\ref{secfar}. Thus $L=|M-Q_0|$, $\vec t_M=\omega(M,Q_0)$, $\vec n_M$ points into $\Theta$, and $\vec b_M=\vec t_M\times\vec n_M$. We have $a\le L\le a+\operatorname{diam}\Theta$. We write $\rho_M$ for the normal curvature of the boundary geodesic $\gamma_M$ at $M$. With $P=\gamma_M(s)$ as in~\eqref{sysofcoords}, the distance from the source to the point of exterior normal coordinate $x$ is $\phi(x,s,M,Q_0)=|P-x\vec n_P-Q_0|$.

\begin{lemma}[The incident wave at a point of tangency]\label{secclose:incident-lemma}
For $|Y|\le c_0/2$, the phase difference $|M+Y-Q_0|-L$ and the amplitude $L/|M+Y-Q_0|$ have uniformly bounded derivatives of each fixed order in $Y$, for all $L\ge c_0$. On the boundary,
\begin{equation*}
 (\phi,\partial_s\phi,\partial_s^2\phi,\partial_s^3\phi)\big|_{x=s=0}
       =(L,1,0,-\rho_M^2)\,.
\end{equation*}
\end{lemma}
\begin{proof}
For $|Y|\le c_0/2$ we have
\begin{equation}\label{secclose:inc}
 |M+Y-Q_0|-L=\frac{2\vec t_M\cdot Y+|Y|^2/L}{|\vec t_M+Y/L|+1},
 \qquad \frac{L}{|M+Y-Q_0|}=\frac{1}{|\vec t_M+Y/L|}\,.
\end{equation}
Since $|\vec t_M+Y/L|\ge1/2$, the two expressions have the asserted bounds. As the source recedes along $Q_0=M-L\vec t_M$, they tend respectively to $\vec t_M\cdot Y$ and $1$, with all derivatives in $Y$. By~\eqref{sysofcoords}, the component of $\gamma_M(s)-M$ along $\vec t_M$ is $s-\rho_M^2s^3/6+O(s^4)$ and its perpendicular component is $O(s^2)$. The latter contributes $O(s^4/L)$ to the distance, which proves the formula for $\phi$.
\end{proof}
For the Fourier transform in $s$ at fixed $M$, the critical points are those of $s\xi_s-\phi(0,s,M,Q_0)=-L+s(\xi_s-1)+\rho_M^2s^3/6+O(s^4)$. For $\xi_s<1$ sufficiently close to one, there are two nearby real critical points. They meet at $s=0$ when $\xi_s=1$. The next subsection recalls the representation used at such a tangency.

\subsection{The Melrose-Taylor representation near a tangent ray}
We recall the two functions used in the Melrose-Taylor description
of the wave near a tangent ray. For the stationary wave, we refer
to Zworski~\cite[\S4]{zw90}. At unit frequency the construction gives
two smooth functions $\theta$ and $\zeta$. On the side where
$\zeta<0$, the two phases are
$ \theta\pm\frac23(-\zeta)^{3/2}$.
Thus the two phases coincide at
$\zeta=0$. The Airy representation remains valid there.

We write $(x,y)$ for the boundary normal coordinates, with
$y\in\partial\Omega$ and $x$ the distance to the boundary,
increasing into $\Omega$. Besides $(x,y)$, the functions $\theta$
and $\zeta$ depend on two parameters. We take as the first parameter
the boundary value $\zeta_0$ of $\zeta$. At $\zeta_0=0$ the ray
is tangent to the boundary, and the second parameter $\eta$ specifies
its direction in the tangent plane. We write $\xi=(\zeta_0,\eta)$.
With our choice of sign, $\theta$ and $\zeta$ satisfy
\begin{equation}\label{secclose:eik}
 \zeta|_{x=0}=\zeta_0,\qquad \partial_x\zeta<0,\qquad
 |\nabla\theta|^2-\zeta|\nabla\zeta|^2=1,\qquad
 \nabla\theta\cdot\nabla\zeta=0\,.
\end{equation}
The last two equations hold for $\zeta\le0$. For $\zeta>0$ their errors vanish to every order at $\zeta=0$. We use the boundary normalization~$\partial_\nu\theta|_{x=0}=0$ of~\cite[(8.1.8)]{meta87} on the whole chart, including~$\zeta_0>0$. We write $\zeta=\zeta_0-xm$, where $m=-\int_0^1\partial_x\zeta(ux,y,\xi)\,du$ is smooth and bounded above and below by positive constants. At $\zeta_0=0$ the boundary field $V(P,\eta)=\nabla_{\partial\Omega}\theta(P,0,\eta)$ equals $\nabla\theta(P,0,\eta)$ and has unit length. We centre the angular coordinate at the value for which $V(M,\eta)=\vec t_M$. Its derivative $\partial_\eta V(M,\eta)$ is nonzero by the boundary rank condition for $\theta$~\cite[p.~XXIII.5]{ralston}. At frequency $\tau$ the phase is $\tau\theta$ and the Airy argument is $\tau^{2/3}\zeta$. We denote by $\widehat F(\xi)$ the coefficient of the incident spherical wave in this representation. Locally the free wave has the form
\begin{equation}\label{opT}
 T_\tau F(Q)=\tau^{7/6}\int e^{i\tau\theta(Q,\xi)}
 \big[a_0\Ai(\tau^{2/3}\zeta)+\tau^{-1/3}a_1\Ai'(\tau^{2/3}\zeta)\big]
 \widehat F(\xi)\,d\xi\,.
\end{equation}
The transport amplitudes $a_0,a_1$ are symbols of order zero. The first is elliptic at tangency and $a_1|_{x=0}=0$ in the boundary normalization of~\cite[(7.1.8)-(7.1.8B)]{meta87}. The powers in~\eqref{opT} are those of the fixed-frequency formula in dimension three~\cite[pp.~XXIII.3-4]{ralston}. We include constant factors from the measure in the amplitudes.

\begin{lemma}[The Dirichlet condition in the Airy formula]\label{secclose:dirichlet-airy}
With $A_\pm(s)=\Ai(e^{\mp2\pi i/3}s)$, we write
\begin{equation}\label{Gtau}
 G_\tau(Q,\xi)=e^{i\tau\theta(Q,\xi)}
 \frac{\Big(a_0 A_-(\tau^{2/3}\zeta)+\tau^{-1/3}a_1 A_-'(\tau^{2/3}\zeta)\Big)}
      {A_-(\tau^{2/3}\zeta_0)}\,.
\end{equation}
On the chosen neighbourhood of the tangent ray, the wave to be added to~\eqref{opT} to enforce the Dirichlet condition is, to arbitrary order,
\begin{equation}\label{outgowave}
 -\tau^{7/6}\int G_\tau(Q,\xi)\Ai(\tau^{2/3}\zeta_0)\widehat F(\xi)\,d\xi\,.
\end{equation}
\end{lemma}
\begin{proof}
The same transport amplitudes apply to the free Airy function and its outgoing solution~\cite[Appendix, pp.~143-146]{ss}. For real $s$, $A_+(s)=\overline{A_-(s)}$ and $2e^{-i\pi/3}A_-(s)=\Ai(s)-i\Bi(s)$. The Wronskian of $\Ai$ and $\Bi$ excludes a real zero of $A_-$. For large negative $s$ its oscillatory phase is $+2(-s)^{3/2}/3$, the outgoing choice for $e^{i\tau|Q-Q_0|}$~\cite[\S\S9.2, 9.7]{dlmf}. At $x=0$ we have $\zeta=\zeta_0$ and $a_1=0$. Consequently $G_\tau|_{x=0}=e^{i\tau\theta}a_0$, and the boundary value in~\eqref{outgowave} cancels that of~\eqref{opT}, including the higher transport terms. For the corresponding formula outside a ball, see~\cite[Proposition~2.6, (2.18)]{ivan}.
\end{proof}

\subsection{Determination of the incident coefficient}

We determine $\widehat F$ from the known spherical wave on a plane crossed by the incoming rays before they reach the boundary. We fix $0<d<c_0/2$, independently of the frequency and sufficiently small that the segment of length $d$ from $M$ towards $Q_0$ lies in the neighbourhood where the phases are defined. Its endpoint is
\begin{equation}\label{geom:section-centre}
 Z_*=M-d\vec t_M\,.
\end{equation}
We take the plane through $Z_*$ perpendicular to $\vec t_M$.

\begin{lemma}[Separation of the two branches before tangency]\label{secclose:section-lemma}
For $d$ sufficiently small and fixed, the disk $|Z-Z_*|<x(Z_*)/2$ in this plane lies at distance comparable to $d^2$ from the boundary. If $|\zeta_0|$ is sufficiently small compared with $d^2$, the two branches of~\eqref{opT} have different momenta on the disk. Near the central ray, the absolute value of the incoming amplitude
lies between $c\tau$ and $C\tau$, where $c,C>0$ are independent
of $\tau$ for fixed $d$ and sufficiently large $\tau$.
\end{lemma}
\begin{proof}
To find the distance of $Z_*$ to the boundary, we differentiate $x(\gamma_M(s))=0$ twice at $s=0$. Since $\nabla x(M)=-\vec n_M$ and $\gamma_M''(0)=\rho_M\vec n_M$, we obtain
\begin{equation}\label{geom:tangent-height}
 x(Z_*)=\rho_Md^2/2+O(d^3)\,.
\end{equation}
The remainder is uniform in $M$ and the tangent direction. 
For a sphere of radius $R_{\mathrm{sph}}$ the distance is exactly $\sqrt{R_{\mathrm{sph}}^2+d^2}-R_{\mathrm{sph}}$, as shown in Figure~\ref{fig:incoming-section}. In this case $d=|M-Z_*|$ is measured along the tangent line and $x(Z_*)=|Y_*-Z_*|$ along the radius through $Z_*$.

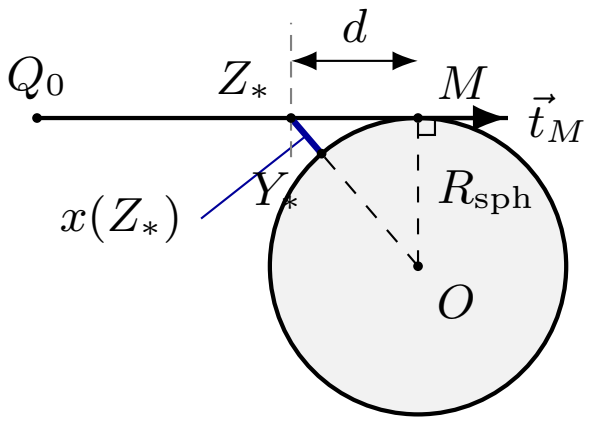
\begin{figure}[htbp]
\centering
\begin{tikzpicture}[scale=0.7,>=Latex,font=\small]
 \coordinate (O) at (0,0);
 \coordinate (M) at (0,1.4);
 \coordinate (Z) at (-1.2,1.4);
 \coordinate (Q) at (-3.6,1.4);
 \coordinate (Y) at (-.9111,1.0630);
 \fill[gray!10] (O) circle (1.4);
 \draw[thick] (O) circle (1.4);
 \draw[thick] (Q)--(.85,1.4);
 \draw[->,thick] (M)--(.85,1.4) node[right] {$\vec t_M$};
 \draw[dashed] (O)--(M) node[midway,right] {$R_{\mathrm{sph}}$};
 \draw[dashed] (O)--(Z);
 \draw[blue!60!black,very thick] (Y)--(Z);
 \draw[blue!60!black] (-2.05,.45) node[left,text=black] {$x(Z_*)$} --(-1.06,1.23);
 \draw[gray,densely dashed] (-1.2,1.03)--(-1.2,2.3);
 \draw[<->] (-1.2,1.94)--(0,1.94) node[midway,above] {$d$};
 \draw (0,1.24)--(.16,1.24)--(.16,1.4);
 \fill (O) circle (1.3pt) node[below right] {$O$};
 \fill (M) circle (1.3pt) node[above right] {$M$};
 \fill (Z) circle (1.3pt) node[above left] {$Z_*$};
 \fill (Q) circle (1.3pt) node[above] {$Q_0$};
 \fill (Y) circle (1.3pt) node[below left] {$Y_*$};
\end{tikzpicture}
\label{fig:incoming-section}
\end{figure}
We recall that $V(P,\eta)=\nabla_{\partial\Omega}\theta(P,0,\eta)$ is the unit direction of the ray tangent to the boundary at $P$. At $M$ we take the value of $\eta$ for which $V(M,\eta)=\vec t_M$. Keeping this angle fixed, we write $\theta_{bb}$ for the second derivative of $\theta(\cdot,0,\eta)$ along the unit-speed boundary geodesic starting from $M$ in the direction $\vec b_M$, evaluated at $M$. We shall also need the variation of the ray direction when $M$ is fixed and $\eta$ varies. We have
\begin{equation}\label{geom:k-definition}
 \theta_{bb}=(D_{\vec b_M}V)\cdot\vec b_M,\qquad
 g=\partial_\eta V(M,\eta)\cdot\vec b_M\,.
\end{equation}
The first identity follows by differentiating $\theta$ twice along the geodesic. Its acceleration is normal to the surface, whereas $V$ is tangent. Varying $\eta$ rotates the unit vector $V(M,\eta)$ in the tangent plane. Thus $\partial_\eta V(M,\eta)=g\vec b_M$, and the angular rank condition gives $g\ne0$. We choose the angular charts small enough that $|g|$ has a uniform positive lower bound. We take $d$ sufficiently small for~\eqref{geom:tangent-height} and the local phase formulas to hold, with
\begin{equation}\label{geom:choice-d}
 0<d<c_0/2,\qquad d\sup |\theta_{bb}|\le1/2\,.
\end{equation}
The supremum is taken over finitely many charts of unit tangent directions. In particular $Z_*$ is between $Q_0$ and $M$, $|Z_*-Q_0|=L-d\ge L/2$, and $1-d\theta_{bb}\ge1/2$. We can decrease $d$ to satisfy the ellipticity conditions below before fixing $\tau_0$.

On the plane we write $Z=Z_*+\beta\vec n_M+\gamma\vec b_M$ and use the disk $|Z-Z_*|<x(Z_*)/2$. The distance to the boundary is $1$-Lipschitz, so throughout this disk $x(Z)\sim d^2$. For $|\zeta_0|$ less than a sufficiently small fixed multiple of $d^2$, $\zeta=\zeta_0-xm$ gives
\begin{equation}\label{geom:section-oscillation}
 -\zeta(Z,\xi)\sim d^2\,.
\end{equation}
We choose $\tau_0$ with $\tau_0d^3$ sufficiently large. The large-argument expansion of $\Ai(\tau^{2/3}\zeta)$ holds uniformly on the disk, since $\tau(-\zeta)^{3/2}\sim\tau d^3$. For~$\zeta<0$ we call the phase terms~$\pm\tfrac23(-\zeta)^{3/2}$ the \emph{Airy actions}. The incoming phase near the disk is
\begin{equation}\label{secclose:inbranch}
 \varphi(Q,\xi)=\theta(Q,\xi)-\tfrac23(-\zeta(Q,\xi))^{3/2}\,.
\end{equation}
On the plane we evaluate it at $Q=Z$. The two gradients differ in their $\vec n_M$ component by $2\sqrt{-\zeta}\,\partial_{\vec n_M}\zeta\gtrsim d$. A cutoff in the frequency dual to $\beta$ selects the incoming branch on a smaller disk. The factor $\tau^{7/6}$ in~\eqref{opT} and the factor $\tau^{-1/6}$ from the Airy expansion give $\tau$. The differentiated Airy term in~\eqref{opT} is $O(\sqrt{-\zeta})=O(d)$ relative to the elliptic $a_0$ term, so the incoming amplitude is elliptic.
\end{proof}

\begin{lemma}[Derivatives of the incoming phase]\label{secclose:geometry-lemma}
At $Z=Z_*$, $\zeta_0=0$ and the central angle, the Hessian of $\varphi$ in $Z=(\beta,\gamma)$ is
\begin{equation}\label{geom:spatial-Hessian}
 \varphi_{ZZ}=\begin{pmatrix}-1/d&0\\0&\theta_{bb}/(1-d\theta_{bb})\end{pmatrix}.
\end{equation}
The angular derivatives at these points satisfy
\begin{equation}\label{secclose:traceH}
 \varphi_{Z\eta}(Z_*)=\left(0,\frac{g}{1-d\theta_{bb}}\right),\qquad
 \theta_{\eta\eta}(M)-\varphi_{\eta\eta}(Z_*)=-\frac{dg^2}{1-d\theta_{bb}}\,.
\end{equation}
\end{lemma}
\begin{proof}
At $\zeta_0=0$ the field $V$ is a unit surface gradient. Thus $(D_XV)\cdot V=0$ for every tangent vector $X$, and symmetry of the surface Hessian gives $(D_VV)\cdot X=0$. Its integral curve through $M$ is the unit-speed boundary geodesic $\gamma_M$. Differentiating $V\cdot\vec n=0$ in the direction $\vec b_M$ and using symmetry of the second fundamental form gives $(D_{\vec b_M}V)\cdot\vec n_M=-(D_{\vec t_M}\vec n)\cdot\vec b_M=\tau_M$ by~\eqref{systtnb}. Hence
\begin{equation}\label{geom:V-derivatives}
 D_{\vec t_M}V=\rho_M\vec n_M,\qquad
 D_{\vec b_M}V=\tau_M\vec n_M+\theta_{bb}\vec b_M\,.
\end{equation}

On the incoming branch $|\nabla\varphi|=1$ by~\eqref{secclose:eik}. Its rays are straight since $D^2\varphi\,\nabla\varphi=0$. Along each ray, oriented in the direction $\nabla\varphi$, the derivative of $\sqrt{-\zeta}$ with respect to arclength is $-|\nabla\zeta|^2/2$. Thus the ray from the disk reaches $\zeta=0$ after a distance $O(d)$ within the larger chart. Since $\zeta=-xm$ at $\zeta_0=0$, it reaches the boundary at a point $P$ with direction $V(P,\eta)$. The phase increases at unit rate, so, writing $l<0$ for signed arclength from $P$, we have
\begin{equation}\label{geom:ray-action}
 Z=P+lV(P,\eta),\qquad \nabla\varphi(Z,0,\eta)=V(P,\eta),\qquad
 \varphi(Z,0,\eta)=\theta(P,0,\eta)+l\,.
\end{equation}

We first vary the point of tangency at fixed angle. Let $\delta P=\alpha_P\vec t_M+\gamma_P\vec b_M$ be the derivative at $M$ of a curve on the boundary, and $\delta V$ the derivative of $V$ along this curve. By~\eqref{geom:V-derivatives},
\begin{equation}\label{geom:delta-V}
 \delta V=(\rho_M\alpha_P+\tau_M\gamma_P)\vec n_M+\theta_{bb}\gamma_P\vec b_M\,.
\end{equation}
We vary $l$ so the ray meets the same plane. At $l=-d$, differentiation of $Z=P+lV$ gives $\delta l=-\alpha_P$ and
\begin{equation}\label{geom:boundary-to-section}
 \delta\beta=-d(\rho_M\alpha_P+\tau_M\gamma_P),\qquad
 \delta\gamma=(1-d\theta_{bb})\gamma_P\,.
\end{equation}
This map has determinant $-d\rho_M(1-d\theta_{bb})\ne0$. Since $\nabla\varphi=V$, the changes in the normal and binormal components of its gradient are $-\delta\beta/d$ and $\theta_{bb}\delta\gamma/(1-d\theta_{bb})$. This proves~\eqref{geom:spatial-Hessian}.

We next vary $\eta$ holding $Z=Z_*$ fixed. The point $P$ and the length $l$ in~\eqref{geom:ray-action} now depend on $\eta$. The binormal component of $0=P_\eta+l_\eta V-d\,dV/d\eta$ gives $P_\eta\cdot\vec b_M=d(\theta_{bb} P_\eta\cdot\vec b_M+g)=dg/(1-d\theta_{bb})$. Its normal component gives $(dV/d\eta)\cdot\vec n_M=0$. This proves the first formula in~\eqref{secclose:traceH}. Taking the scalar product with $V$ gives $V\cdot P_\eta+l_\eta=0$. Differentiating~\eqref{geom:ray-action} thus gives $\varphi_\eta(Z,0,\eta)=\theta_\eta(P,0,\eta)$. A second derivative adds $(\partial_\eta V)\cdot P_\eta=dg^2/(1-d\theta_{bb})$ to $\theta_{\eta\eta}(M,0,\eta)$, as asserted.
\end{proof}

\begin{lemma}[Recovery of the incident coefficient]\label{secclose:inverse-lemma}
On the chosen incoming branch the trace determines $\widehat F$. Up to $O_N(L^{-1}\tau^{-N})$ for every $N$, it is given by
\begin{equation}\label{geom:recovered-F}
 \widehat F(\xi)=\frac{\tau}{L}\iint e^{i\tau(|Z-Q_0|-\varphi(Z,\xi))}
 c(Z,\xi,\tau)\,d\beta\,d\gamma,
\end{equation}
where $c$ is a symbol of order zero with bounds uniform in $a\ge c_0$.
\end{lemma}
\begin{proof}
In the normal direction of the boundary, differentiation of~\eqref{secclose:inbranch} gives at $Z_*$
\begin{equation}\label{geom:normal-mixed}
 \partial_{\beta}\partial_{\zeta_0}\varphi
 =-\frac{\partial_{\vec n_M}\zeta\,\partial_{\zeta_0}\zeta}{2\sqrt{-\zeta}}+O(1)\,.
\end{equation}
Here $\partial_{\zeta_0}\zeta=1+O(d^2)$ and $\partial_{\vec n_M}\zeta$ is bounded below. The leading term has size $d^{-1}$. By~\eqref{secclose:traceH}, $\varphi_{\beta\eta}=0$ and $\varphi_{\gamma\eta}=g/(1-d\theta_{bb})\ne0$. Thus the mixed matrix $\varphi_{Z\xi}$ is invertible at the centre and throughout a smaller neighbourhood.

The incoming trace in~\eqref{opT} has kernel $\tau e^{i\tau\varphi(Z,\xi)}a_{\rm in}(Z,\xi,\tau)$, where $a_{\rm in}$ is elliptic. In its composition with its adjoint the phase difference is
\begin{equation*}
 \varphi(Z,\xi)-\varphi(W,\xi)
 =(Z-W)\cdot\int_0^1\nabla_Z\varphi(W+s(Z-W),\xi)\,ds.
\end{equation*}
The mixed determinant allows us to use the averaged gradient as variable in place of $\xi$. In the coordinates $(\beta,\gamma)$ the composition is an elliptic pseudodifferential operator with principal symbol $(2\pi)^2|a_{\rm in}|^2/|\det\varphi_{Z\xi}|$. In the reversed composition we use the averaged $\xi$ gradient in place of $Z$ and obtain ellipticity on the parameter side as well. Inverting the two symbols to successive orders gives a two-sided inverse on the smaller support, modulo $O(\tau^{-N})$ for every $N$.

Its phase is $-\varphi$. Applying it to the incident trace $e^{i\tau|Z-Q_0|}/(4\pi|Z-Q_0|)$ gives~\eqref{geom:recovered-F}. Where the cutoffs equal one the principal term of $c$ is
\begin{equation*}
 \frac{L}{4\pi|Z-Q_0|}\,
 \frac{|\det\varphi_{Z\xi}|}{(2\pi)^2 a_{{\rm in},0}}\,,
\end{equation*}
where $a_{{\rm in},0}$ is the leading coefficient of $a_{\rm in}$. Formula~\eqref{secclose:inc} gives uniform bounds on the normalized incident wave after its oscillation is removed. The other Airy branch does not contribute on the smaller disk. In fact, for~$\varphi_+=\theta+\tfrac23(-\zeta)^{3/2}$, at~$Z=W=Z_*$ we have
$\partial_{\zeta_0}(\varphi_+(Z,\xi)-\varphi(W,\xi))=-2\sqrt{-\zeta}\,\partial_{\zeta_0}\zeta$.
Its modulus remains bounded below by a fixed multiple of~$d$ on smaller supports. Repeated integration by parts in~$\zeta_0$ gives~$O_N(L^{-1}\tau^{-N})$.
Write $Q=Z+\sigma\vec t_M$, where
$Z=Z_*+\beta\vec n_M+\gamma\vec b_M$.
The normal momentum relative to this plane equals $+1$ at the central ray
and remains bounded away from zero on the chosen branch.
With $D=-i\partial$ and
$B_\tau=(\tau^2+\partial_\beta^2+\partial_\gamma^2)^{1/2}$
microlocally near zero tangential momentum, we have
\begin{equation*}
 -\Delta-\tau^2=(D_\sigma+B_\tau)(D_\sigma-B_\tau)\,.
\end{equation*}
The first factor is elliptic on the chosen branch, since its symbol
equals $2\tau$ at the central ray. Hence the difference $w$ between
the reconstructed free wave and the incident spherical wave satisfies
microlocally
\begin{equation*}
 (D_\sigma-B_\tau)w=O_N(L^{-1}\tau^{-N})\,,
 \qquad w|_{\sigma=0}=O_N(L^{-1}\tau^{-N})
\end{equation*}
for every $N$. Transporting a cutoff supported inside the disk
by $e^{i\sigma B_\tau}$ and applying Duhamel's formula gives
$w=O_N(L^{-1}\tau^{-N})$ along the corresponding rays,
uniformly in $L\geq c_0$.
The free construction continues across the boundary~\cite[Lemma~A.2, pp.~144-145]{ss}, so the same coefficient supplies the incident trace on both sides of the apparent contour.
\end{proof}

\subsection{The Airy integral at the observation point}

Substitution of~\eqref{geom:recovered-F} in~\eqref{outgowave} gives, after removal of the factor $1/L$, an integral of the form
\begin{multline}\label{eq:correction}
 \tau^{13/6}\int e^{i\tau\Phi}
 \frac{\Ai(\tau^{2/3}\zeta_0)}{A_-(\tau^{2/3}\zeta_0)}
 \left(b_0 A_-(\tau^{2/3}\zeta)+\tau^{-1/3}b_1 A_-'(\tau^{2/3}\zeta)\right)
 \,d\beta\,d\gamma\,d\eta\,d\zeta_0,\\
 \Phi=\theta(Q,\xi)-\varphi(Z,\xi)+|Z-Q_0|.
\end{multline}
Here $b_0=-ca_0$ and $b_1=-ca_1$, with the local cutoffs included. The power $13/6$ comes from the two factors $\tau$ and $\tau^{7/6}$. We first keep $\zeta_0$ fixed and integrate in $(Z,\eta)$. We then use the oscillation in $\zeta_0$ to bound the remaining integral.

\begin{lemma}[Stationary phase in the trace variables]\label{secclose:three-variables}
At $Q=M$, $\zeta_0=0$, the phase $\Phi$ has a nondegenerate critical point at $Z=Z_*$ and the central angle. On a sufficiently small fixed neighbourhood its Hessian in $(\beta,\gamma,\eta)$ stays invertible uniformly for $a\ge c_0$. The same holds for $\widetilde\Phi=\Phi+2(-\zeta)^{3/2}/3$ where $\zeta<0$ and $r\lesssim-\zeta$. Integration in these three variables gives a factor $\tau^{-3/2}$ for amplitudes with bounded derivatives in these variables.
\end{lemma}
\begin{proof}
At the centre the incident and incoming directions coincide and $\varphi_\eta(Z_*)=\theta_\eta(M)$. Thus all three first derivatives vanish. Since $|Z-Q_0|=((L-d)^2+\beta^2+\gamma^2)^{1/2}$, its Hessian in $Z$ is $(L-d)^{-1}I$ at $Z_*$. Adding the derivatives in~\eqref{geom:spatial-Hessian} and~\eqref{secclose:traceH} gives
\begin{equation*}
 D^2_{(\beta,\gamma,\eta)}\Phi=
 \begin{pmatrix}
 (L-d)^{-1}+d^{-1}&0&0\\
 0&(L-d)^{-1}-\theta_{bb}/(1-d\theta_{bb})&-g/(1-d\theta_{bb})\\
 0&-g/(1-d\theta_{bb})&-dg^2/(1-d\theta_{bb})
 \end{pmatrix}.
\end{equation*}
The determinant of the lower block is
\begin{equation}\label{secclose:det}
 -\left(\frac1{L-d}-\frac{\theta_{bb}}{1-d\theta_{bb}}\right)\frac{dg^2}{1-d\theta_{bb}}
 -\frac{g^2}{(1-d\theta_{bb})^2}=-\frac{g^2L}{(1-d\theta_{bb})(L-d)}.
\end{equation}
The determinant of the full Hessian is therefore $-g^2 L^2/[d(1-d\theta_{bb})(L-d)^2]$. Its absolute value is bounded below independently of $L$, since $|g|$ is bounded below, $1/2\le1-d\theta_{bb}\le3/2$, and $L/(L-d)\ge1$. The phase difference in~\eqref{secclose:inc} has uniformly bounded derivatives, so this lower bound persists near the central ray.

The additional term in $\widetilde\Phi$ is independent of $Z$. Since $\zeta=\zeta_0-rm$, each of its positive-order angular derivatives is $O((-\zeta)^{3/2})$ when $r\lesssim-\zeta$. Decreasing the neighbourhood preserves the determinant bound for $\widetilde\Phi$. We work on a chart slightly larger than the support so that the critical point can be followed as the parameters vary. Stationary phase gives the factor $\tau^{-3/2}$, and integration by parts gives rapid decrease where the gradient stays away from zero.
\end{proof}

\begin{lemma}[Uniform estimate at tangency]\label{secclose:airy-bound}
The integral~\eqref{eq:correction} is bounded independently of $\tau\ge\tau_0$, $a\ge c_0$ and $0\le r\le c_{\mathrm{obs}}$, for sufficiently small $c_{\mathrm{obs}}$. Thus the wave in~\eqref{outgowave} is $O(1/L)$ up to the boundary, on both sides of the apparent contour.
\end{lemma}
\begin{proof}
We write $z_0=-\tau^{2/3}\zeta_0$, $z=-\tau^{2/3}\zeta=z_0+\tau^{2/3}rm$. After integration in $(Z,\eta)$, the remaining power of $\tau$ is $\tau^{13/6-3/2}=\tau^{2/3}$. It cancels with the Jacobian $|d\zeta_0|=\tau^{-2/3}|dz_0|$. For $z\ge1$, removing $e^{2iz^{3/2}/3}$ from $A_-(-z)$, $A_-'(-z)$ leaves symbols of orders $-1/4$ and $1/4$. The second is multiplied by $\tau^{-1/3}$, with $\tau^{-1/3}z^{1/2}=\sqrt{-\zeta}$ bounded on the chart. We use the differentiated Airy expansions of~\cite[\S9.7]{dlmf}.

\emph{The range $z_0\le1$.} If $\tau^{2/3}r\ge C(1+|z_0|)$ with $C$ sufficiently large, $z\sim\tau^{2/3}r$ and the outgoing exponential is included in $e^{i\tau\widetilde\Phi}$. Otherwise we keep the Airy factors in the amplitude. In this case $z\ge z_0$ and $|z|$ and its angular derivatives of each fixed order are $O(1+|z_0|)$. For $z_0<-1$ the quotient at the boundary is $O(e^{-4|z_0|^{3/2}/3})$. The observation factors and their angular derivatives grow at most as a polynomial in $1+|z_0|$ times $e^{2|z_0|^{3/2}/3}$ in the second case, and the symbols after extraction in the first case are bounded with their angular derivatives. Lemma~\ref{secclose:three-variables} thus gives an integrable bound $C_N(1+|z_0|)^{-N}$ in $z_0$, also on the bounded interval $[-1,1]$.

\emph{The range $z_0\ge1$.} The connection formula
$\Ai(-z_0)=e^{-i\pi/3}A_-(-z_0)+e^{i\pi/3}A_+(-z_0)$ and the leading term
$(2\sqrt\pi)^{-1}z_0^{-1/4} e^{i\pi/12}e^{2iz_0^{3/2}/3}$ of $A_-(-z_0)$ give
\begin{equation}\label{secclose:ratio}
 \frac{\Ai(-z_0)}{A_-(-z_0)}
 =e^{-i\pi/3}+e^{-4iz_0^{3/2}/3}q(z_0),\qquad
 q(z_0)=e^{i\pi/6}+O(z_0^{-3/2}),\quad q'(z_0)=O(z_0^{-5/2}).
\end{equation}
For fixed $Q,\zeta_0$, let $\Phi_{\rm crit}(\zeta_0)$ be the value of $\widetilde\Phi$ at its critical point in $(\beta,\gamma,\eta)$. After stationary phase the two phases left in the integral are
\begin{equation}\label{phipm}
 f(z_0)=\tau\Phi_{\rm crit}(-\tau^{-2/3}z_0),\qquad
 f(z_0)-\tfrac43z_0^{3/2}\,.
\end{equation}
Here $-\zeta\sim r+|\zeta_0|$. The angular derivatives of the amplitude after removal of the outgoing exponential are bounded by $C(z_0+\tau^{2/3}r)^{-1/4}$. The first stationary phase remainder, integrated in the fixed $\zeta_0$ interval with the factor $\tau^{13/6}$ from~\eqref{eq:correction}, is $O(\tau^{13/6-5/2})=O(\tau^{-1/3})$.
To estimate the second derivatives of these two phases with respect
to $z_0$, we differentiate the critical point equations with respect
to $\zeta_0$. In the following formula $(Z,\eta)$ means the three real variables $(\beta,\gamma,\eta)$, and all derivatives are evaluated at their critical point.
\begin{equation*}
 \Phi_{\rm crit}''=\partial_{\zeta_0}^2\widetilde\Phi
 -\big(\nabla_{(Z,\eta)}\partial_{\zeta_0}\widetilde\Phi\big)^T
 (D^2_{(Z,\eta)}\widetilde\Phi)^{-1}
 \big(\nabla_{(Z,\eta)}\partial_{\zeta_0}\widetilde\Phi\big)
 =\frac{(\partial_{\zeta_0}\zeta)^2}{2\sqrt{-\zeta}}+O(1).
\end{equation*}
Here the remainder is bounded uniformly in $\tau$, $a$, $r$ and
$\zeta_0$ for the fixed choice of $d$ in Section~3.3.
The mixed derivatives are bounded, since $\partial_\eta\zeta/\sqrt{-\zeta}=O(\sqrt{-\zeta})$. The inverse Hessian is bounded by the preceding lemma, which also bounds the derivative of the critical point in $\zeta_0$. The displayed leading term comes from differentiating $2(-\zeta)^{3/2}/3$ twice. As $\partial_{\zeta_0}\zeta=1+O(r)$ and $-\zeta\ge|\zeta_0|$, we can shrink the $\zeta_0$ interval and $c_{\mathrm{obs}}$ after fixing $d$. The leading term then dominates the remainder and, since $f''=\tau^{-1/3}\Phi_{\rm crit}''$, also gives $f''\le3/(4\sqrt{z_0})$. In particular
\begin{equation}\label{secclose:curv}
 f''(z_0)\sim(z_0+\tau^{2/3}r)^{-1/2},\qquad
 z_0^{-1/2}-f''(z_0)\sim z_0^{-1/2}\,.
\end{equation}

The leading amplitude $b(z_0)$ satisfies $|b|\le C(z_0+\tau^{2/3}r)^{-1/4}$ and $|b'|\le C(z_0+\tau^{2/3}r)^{-5/4}$. Indeed a $\zeta_0$ derivative of the Airy symbol is bounded by its symbol bound times $(r+|\zeta_0|)^{-1}$. The same factor bounds the derivative of the stationary phase determinant relative to its size, by its lower bound and $\partial_\eta^j\zeta=O(r)$ for $j\ge1$. The derivative of the critical point is bounded, and $d\zeta_0/dz_0=-\tau^{-2/3}$. For the second phase the amplitude is multiplied by $q$, whose derivative satisfies~\eqref{secclose:ratio}.

For the first phase we set $v=z_0+\tau^{2/3}r$, and for the second we take $v=z_0$. By~\eqref{secclose:curv} the second derivative has fixed sign and size comparable to $v^{-1/2}$. On $2^j\le v\le2^{j+1}$, the supremum and total variation of the amplitude are $O(2^{-j/4})$. We write $v_*$ for the zero of the first derivative, or the endpoint where its absolute value is smallest if it has no zero. For $v_*/4\le 2^j\le4v_*$ the second derivative estimate gives $C2^{j/4}2^{-j/4}=C$ on each of a bounded number of intervals. On each other interval, integrating the curvature from $v_*$ gives a monotone first derivative of magnitude at least $c\max(2^{j/2},\sqrt{v_*})$. The first derivative estimate then gives $C2^{-3j/4}$. Summing proves the lemma.
\end{proof}

\subsection{The Green function near the boundary}

\begin{lemma}[Transverse reflection]\label{secclose:transverse-lemma}
If the incidence angle stays a fixed distance from tangency, every reflected ray reaching $r\le c_{\mathrm{obs}}$ has length $O(c_{\mathrm{obs}})$ after reflection. Its geometric optics amplitudes are $O(1/a)$, uniformly in the source.
\end{lemma}
\begin{proof}
For $l>0$, the law of reflection at $P$ gives
\begin{equation*}
 \omega(Q,P)=\omega(P,Q_0)-2(\omega(P,Q_0)\cdot\vec n_P)\vec n_P,
 \qquad Q=P+l\,\omega(Q,P).
\end{equation*}
The right-hand side of the reflection law gives the direction also at $l=0$. The supporting plane gives $r\ge-(Q-P)\cdot\vec n_P=l\,\omega(P,Q_0)\cdot\vec n_P$. At $l=0$ the two tangential columns of the derivative of the ray map $(P,l)\mapsto Q$ are the identity in surface coordinates and its last column is the reflected unit direction. Its absolute Jacobian for $dP\,dl$ is therefore $\omega(P,Q_0)\cdot\vec n_P$. This has a positive lower bound on the transverse support. It remains bounded below on the indicated segments for small $c_{\mathrm{obs}}$, since $|P-Q_0|\ge c_0$ bounds all the required derivatives of the incident direction. The initial amplitudes, after removal of the incident phase, are $O(1/a)$ with each fixed number of derivatives. Solving the transport equations along these bounded ray segments gives the same bounds to every fixed order~\cite[p.~XXIII.3]{ralston}.
\end{proof}

\begin{proof}[Proof of the Green function estimate~\eqref{est2}]
We first determine which boundary interactions can reach the observation point. We fix $l_0>0$ so small that the local construction along every tangent ray is valid up to distance $l_0$ from contact, using compactness of the unit tangent directions. For any outward or tangent unit vector $V$ at $Y\in\partial\Omega$, strict convexity gives $\dist(Y+l_0V,\Theta)>0$, uniformly by compactness. The distance to the convex obstacle $\Theta$ is nondecreasing along this half-line since it is convex in $l\ge0$ and vanishes at $l=0$. Choosing $c_{\mathrm{obs}}$ below the minimum at $l_0$ ensures that all such segments reaching $Q$ have length less than $l_0$. Near tangency they lie in the neighbourhoods of the apparent contour described above. The other reflected rays are covered by Lemma~\ref{secclose:transverse-lemma}.

We use the partition of the incident spherical wave on the sphere of radius $a-c_0/2$ about $Q_0$ constructed in Section~\ref{far:incident-transport} of the appendix. Its pieces have the same phase $|Y-Q_0|$, with amplitudes bounded by $C/a$ with each fixed number of derivatives. They sum to the incident wave to arbitrary order. Their traces in~\eqref{geom:recovered-F} differ only by a smooth symbol. Lemma~\ref{secclose:airy-bound} therefore bounds each wave from a glancing neighbourhood by $C/L\le C/a$. At transverse entry points we use the reflected wave of the preceding lemma. At transverse exit points in the shadow, the added wave cancels the continuation of the incident wave. The construction and the cutoffs of Section~\ref{far:incident-transport} give, for the sum $v$ of the added waves, outgoing rays near the boundary and equation and Dirichlet trace errors $O_N(a^{-1}\tau^{-N})$ in each fixed Sobolev norm. The trace error here is that of the sum of $v$ and the free wave.

We explain why these errors give the same order of error in the exact Green function. We take a fixed smooth cutoff $\kappa$ equal to one near the boundary and the observation points, supported within the region of construction and away from $Q_0$. We choose its derivatives supported at heights greater than $c_{\mathrm{obs}}$ by a fixed positive amount. With $R_0^+(\tau)$ the free outgoing resolvent, an outgoing extension of $v$ is
\begin{equation*}
 \kappa v-R_0^+(\tau)\big([-\Delta,\kappa]v\big),
\end{equation*}
where the commutator is extended by zero to $\R^3$. Applying $-\Delta-\tau^2$ in $\Omega$ leaves precisely $\kappa(-\Delta-\tau^2)v$. The free resolvent term is rapidly decreasing at the observation points and on the boundary. For $Y$ on the commutator support, convexity gives $\nabla x(Y)\cdot(Q-Y)\le x(Q)-x(Y)<0$. Thus the derivative of $|Q-Y|$ in the $\nabla x(Y)$ direction has a fixed positive lower bound. The outgoing transverse phases have nonnegative derivative in that direction, by convexity along their rays.

On a glancing neighbourhood we fix $(\zeta_0,\eta)$ in the integral. If $\zeta_0$ is at most a sufficiently small fixed multiple of the minimum height of the commutator support, then $-\zeta(Y)\gtrsim x(Y)$. The outgoing Airy action has normal derivative $-\partial_x\zeta\sqrt{-\zeta}\gtrsim\sqrt{x(Y)}$. The derivative $\partial_x\theta$ is $O(x(Y))$, up to an error vanishing to every order in $\zeta_0$ on $\zeta_0>0$, by the boundary normalization and~\eqref{secclose:eik}. At the small fixed heights in question the outgoing phase thus has positive normal derivative. On the complementary part $\zeta_0$ has a fixed positive lower bound. The exponential decrease of the boundary quotient then absorbs the growth of the outgoing factor since $\zeta(Y)\le\zeta_0$, also after fixed derivatives. On the oscillatory part we integrate by parts in $Y$ along $\nabla x(Y)$ against the sum of the free and outgoing phases. This proves the claimed $O_N(a^{-1}\tau^{-N})$ bound, also after fixed derivatives at $Q$.

We lift the trace error in a fixed neighbourhood of the boundary. The remaining error solves the outgoing Dirichlet problem with zero trace and compactly supported forcing of the same rapid order. The nontrapping estimate~\cite[Theorem~3.1(a)]{bsw} gives the local $L^2$ bound. The local Dirichlet $H^2$ estimate introduces at most a polynomial in $\tau$, absorbed by taking more terms in the construction. Since $H^2\subset L^\infty$ in dimension three, the pointwise error is $O_N(a^{-1}\tau^{-N})$. This proves~\eqref{est2}.
\end{proof}

\subsection{Passage to the wave kernel}

\begin{lemma}[The cosine kernel at large times]\label{secclose:late-wave}
For the points $Q,Q_0$ of Proposition~\ref{prop-est2}, there exist $C_*>1$ and $c>0$, independent of $a$ and $r$, such that the cosine kernel satisfies
\begin{equation*}
 |u(t,Q,Q_0)|\le C a^{-1}e^{-c(|t|-a)}
 \qquad (|t|\ge a+C_*).
\end{equation*}
\end{lemma}
\begin{proof}
By symmetry we may place the initial point at $Q$ for this calculation. We take a fixed smooth function $\psi$, zero at distance at most $c_0/4$ from $\Theta$ and one at distance at least $c_0/2$. For~$|Y-Q|<c_0/4-c_{\mathrm{obs}}$ we have~$\dist(Y,\Theta)\le |Y-Q|+r<c_0/4$. Thus~$\psi$ vanishes in a fixed neighbourhood of~$Q$, even when~$r=c_{\mathrm{obs}}$. Also~$\psi(Q_0)=1$ since~$a\ge c_0$. For $t>0$ the extension by zero of $\psi u_+(t,\cdot,Q)$ satisfies the free wave equation with forcing $[-\Delta,\psi]u_+$ and zero initial data. We apply the free sine kernel as in the proof of Lemma~\ref{lemtimelocaliz}, now with the single cutoff~$\psi$.

Integration by parts in $Y$ transfers the spatial derivative in $[-\Delta,\psi]$ to the free kernel. The factor $\delta(t-|Q_0-Y|)/(4\pi|Q_0-Y|)$ in the free sine kernel, and its derivative when the spatial derivative acts on the delta function, leave $u_+$ and its time derivative at $(t-|Q_0-Y|,Y,Q)$, with $Y$ on the fixed compact support of $\nabla\psi$ and $\Delta\psi$. Their coefficients are bounded by $C(|Q_0-Y|^{-1}+|Q_0-Y|^{-2})\le C/a$, since $a/2\le |Q_0-Y|\le a+C$. Both $Y$ and $Q$ lie in a fixed ball. For $t\ge a+C_*$, the compact-set estimates for the cosine and its time derivative in the proof of Lemma~\ref{lemtimelocaliz} give $Ce^{-c(t-a)}$ there, on taking $C_*$ sufficiently large. Integration in $Y$ gives the result for positive times. The cosine is even.
\end{proof}

\begin{proof}[Completion of the proof of Proposition~\ref{prop-est2}]
We choose $h_0\le c_0$ sufficiently small that $h^{-1}\operatorname{supp}\chi\subset[\tau_0,\infty)$ for $h\le h_0$. Stone's formula gives the spectral density $(2\tau/\pi)\operatorname{Im}G_D$ for $\sqrt{-\Delta}$. By~\eqref{est2} the frequency integral is bounded by $Ca^{-1}\int_0^\infty|\chi(h\tau)|\tau\,d\tau\le Ch^{-2}/a$. This is at most $Ch^{-3}$ for $|t|\le h$, and at most $Ch^{-2}/|t|$ for $h\le |t|\le2(a+C_*)$, since $a\ge c_0$.

For $|t|\ge2(a+C_*)$ we write $t'$ for the integration variable in the time convolution with $h^{-1}\check\chi((t-t')/h)$. As in Lemma~\ref{lemtimelocaliz}, we use a smooth cutoff equal to one for $|t'-t|\le|t|/4$ and zero for $|t'-t|\ge|t|/3$. On its support $|t'|\ge2|t|/3$ and $|t'|-a\ge |t|/6+C_*$. Lemma~\ref{secclose:late-wave} bounds this part by $Ca^{-1}e^{-c|t|/6}\|\check\chi\|_1$. We denote by $f(t')$ the complementary cutoff times $h^{-1}\check\chi((t-t')/h)$. The bound for $\int f(t')u(t',Q,Q_0)\,dt'$ in Lemma~\ref{lemtimelocaliz} uses $\|\partial_{t'}^j f\|_1$ for $j=0,2,4$. Since $|t'-t|\ge|t|/4$, these norms are bounded by $C_N h^{-j}(1+|t|/h)^{-N}$. Taking $N=2$ gives $Ch^{-2}/|t|^2\le Ch^{-2}/|t|$. This proves~\eqref{eq:goal} for all times. The two half-wave estimates follow from $2\chi(\pm hD_t)\cos(t\sqrt{-\Delta})=\chi(h\sqrt{-\Delta})e^{\pm it\sqrt{-\Delta}}$.
\end{proof}

\section[Both points close to the boundary]{Both points are close to the boundary}\label{sec:near-boundary}

Following Smith and Sogge~\cite[Appendix, pp.~146-148]{ss}, we fix
$T_0>0$ and, for $|t|<T_0/2$, write the wave kernel as an integral
in $Z$. The two kernels in the integrand propagate from $Z$ to $Q$
in time $T_0+t$ and from $Z$ to $Q_0$ in time $T_0$, the latter
kernel being conjugated.

Both propagation times are at least $T_0/2$. By strict convexity,
we can choose a fixed neighbourhood of the boundary so small that
every ray with both endpoints in it has length less than $T_0/2$.
Since $Q$ and $Q_0$ lie in this neighbourhood, the integral over
$Z$ in the same neighbourhood is $O(h^N)$ for every $N$ after
frequency localization. It remains to integrate over $Z$ outside
this neighbourhood. When the ray from $Z$ to either endpoint is
close to tangency, we use the Airy representation for the
corresponding kernel.
\begin{proposition}\label{near:prop-two-points}
There exist $\rho,h_0,C>0$, all independent of $h$, such that for $0<h\le h_0$ and $\max(a,r)\le\rho$,
\begin{equation}\label{near:goal}
 |\chi(hD_t)u(t,Q,Q_0)|\le Ch^{-3}\min\{1,h/|t|\}
\end{equation}
for every real $t$. At $t=0$ the right-hand side is $Ch^{-3}$.
\end{proposition}

\begin{proof}
By symmetry we may assume that $0\le r\le a\le\rho$.
With $T_0$ fixed, we choose $0<t_*<T_0/2$ small enough that the
same local representation of the wave kernel applies for all
propagation times between $T_0-t_*$ and $T_0+t_*$.
We then choose $\rho>0$ sufficiently small as in
Appendix~\ref{common:geometry}.
By Lemma~\ref{lem:common-times}, it remains to prove
\eqref{near:goal} for
\[
  \max(h,a/2)\le |t|\le t_*.
\]
Let $y$ be the point of $\partial\Omega$ closest to $Q$, and let
$y_0$ be the point of $\partial\Omega$ closest to $Q_0$.
By the same lemma, it suffices to consider the case where $y$ and
$y_0$ lie in the same coordinate chart on $\partial\Omega$. We now derive the integral
representation used in this time range. Near tangency, the estimate
for the resulting product of two Airy factors is proved in
Appendix~\ref{app:estimates}, Lemma~\ref{lem:common}.

\subsection{Composition of the two kernels}
We estimate the negative half-wave
$\chi(h\sqrt{-\Delta})e^{-it\sqrt{-\Delta}}$. Conjugation with cutoff $\overline\chi$ gives
the desired positive half-wave bound. 
We write $U(t)=e^{-it\sqrt{-\Delta}}$. We fix $T_0>0$ and use the identity $U(t)=U(T_0+t)U(T_0)^*$,
as in~\cite[p.~147]{ss}, where the authors take $T_0=1$.
The factor $U(T_0)$ corresponds to propagation from $Z$ to $Q_0$
in time $T_0$. To exclude intermediate points $Z$ close to the boundary, we choose $x_*>0$ so small that
\[
  \frac{8}{c_\Theta}(x_*+x_*^2/2)<(T_0/2)^2.
\]
As in Appendix~\ref{common:geometry}, we take~$0<\rho<x_*/8$. Suppose that~$x(Z)\le x_*$. Since~$x(Q)=r\le a=x(Q_0)\le\rho<x_*/8$, Lemma~\ref{lem:ray-length} bounds the square of the length of every ray from~$Z$ to either endpoint by the left-hand side of the preceding inequality. Each such ray has length strictly less than~$T_0/2$, whereas both~$T_0$ and~$T_0+t$ are at least~$T_0/2$ for~$|t|\le t_*<T_0/2$. This excludes all intermediate points with~$x(Z)\le x_*$ uniformly in the two endpoints.

On the smaller endpoint chart we take a fixed real cutoff $\psi$ equal to one for $x\le\rho$. Its support lies in the larger spatial chart at heights $x<2\rho<x_*/4$. The smaller charts on which $\psi=1$ cover the boundary.
We choose a real $\widetilde\chi\in C_c^\infty((0,\infty))$
equal to one on a neighbourhood of $\operatorname{supp}\chi$. The exact identity after frequency localization is
\begin{equation}\label{near:composition-at-T0}
 \psi\chi(h\sqrt{-\Delta})U(t)\psi
 =\bigl(\psi\chi(h\sqrt{-\Delta})U(t+T_0)\bigr)
  \bigl(\psi\widetilde\chi(h\sqrt{-\Delta})U(T_0)\bigr)^* .
\end{equation}
The bound on the lengths of the rays remains strictly below $T_0/2$
if we enlarge the set $\{x(Z)\leq x_*\}$ slightly. Thus no ray
from this enlarged set reaches $\operatorname{supp}\psi$ at any
time in the fixed interval $(T_0/2,3T_0/2)$, which contains both
propagation times $T_0$ and $T_0+t$ for all $|t|\leq t_*$. The last part of the proof of Lemma~\ref{lem:common-times}
therefore gives $O(h^N)$ for every $N$ for both localized kernels on $x(Z)\le x_*$. The constants
are uniform in the heights of $Q$ and $Q_0$. The same lemma gives an $L^2(dZ)$ bound of
$Ch^{-3/2}$ for each kernel as a function of $Z$, uniformly in the other point. The integral over $x(Z)\le x_*$ is thus
$O(h^N)$ for every $N$, by Cauchy-Schwarz.

It remains to consider $x(Z)>x_*$. Unit speed confines all relevant $Z$ to a fixed compact set.
As in~\cite[p.~147]{ss}, we take real smooth cutoffs $\psi_j$ with
$\sum_j\psi_j^2=1$ on a neighbourhood of the intermediate points reached from
$\operatorname{supp}\psi$ at time $T_0$. Their supports are compact subsets of $x>x_*$.
The part outside this partition is smoothing by propagation applied to $U(T_0)^*\psi$.
After frequency localization, the contribution from intermediate
points $Z$ outside a sufficiently large ball is $O(h^N)$ for every
$N$. 
Choose a ball $B$ large enough that
$\operatorname{dist}(B^c,\operatorname{supp}\psi)>2T_0+1$.
By finite speed of propagation, the cosine kernel in~\eqref{common:cosine-representation}
vanishes for $Z\notin B$, $Q_0\in\operatorname{supp}\psi$
and $|s|\leq 2T_0+1$. We may therefore insert in~\eqref{common:cosine-representation}
a smooth cutoff in $s$ which vanishes for $|s|\leq 2T_0+1/2$
and equals one for $|s|\geq 2T_0+1$.
Integration by parts against the rapidly decreasing time kernel bounds the resulting spectral multiplier by
$C_Nh^N(1+h\lambda)^{-4}$ for every $N$. The diagonal spectral bound proved in Lemma~\ref{lem:common-times} then gives
an $O(h^\infty)$ bound in $L^2(dZ)$, uniformly in the other point, and Cauchy-Schwarz controls the integral at infinity. On the remaining compact set,
frequency localization of a smooth remainder gives $O(h^N)$ for every $N$. In kernel form
\eqref{near:composition-at-T0} now reads
\begin{multline*}
 (\chi(h\sqrt{-\Delta})U(t))(Q,Q_0)
 =\sum_j\int_\Omega (\chi(h\sqrt{-\Delta})U(t+T_0))(Q,Z)\\
 {}\times\overline{(\widetilde\chi(h\sqrt{-\Delta})U(T_0))(Q_0,Z)}\,
          \psi_j(Z)^2\,dZ+O_N(h^N).
\end{multline*}

There are two types of chart in this sum~\cite[pp.~147-148]{ss}. For a chart containing a tangent ray of length $T_0$, we centre the construction at its starting point and initial direction. We consider a ray of length $T$ from $Z$ to $Q$, with $x(Z)>x_*$.
Here $Z$ is close to the starting point of the tangent ray and $Q$
is close to its endpoint. Its first direction is constant for a length at least $\min(x_*,T)$, because the ray must travel at least $x_*$ before meeting the boundary. For any point $Y\ne Z$ on the first straight segment, its direction from $Z$ is $\omega(Y,Z)$. Projecting the entire trajectory onto $\omega(Q,Z)$ shows that the first segment contributes at least
\begin{equation*}
 \min(x_*,T)\bigl(1-\omega(Y,Z)\cdot\omega(Q,Z)\bigr)
\end{equation*}
to the difference $T-|Q-Z|$. For the central tangent ray $T=|Q-Z|=T_0$. Thus for nearby points and $T$ close to $T_0$, the difference is small and the initial direction stays close to the central one. The argument applies both with $T=T_0+t$ at $Q$ and with $T=T_0$ at $Q_0$. This gives a common enlarged chart by decreasing the fixed spatial supports, $t_*$ and $\rho$. Outside these enlarged charts the directions of rays meeting the boundary have incidence bounded away from tangency. A sequence of rays with incidence tending to tangency has a tangent limit in one of the charts, by compactness. On these charts, geometric optics gives a representation of each kernel as the sum of a direct wave and a transversely reflected wave. We consider all four terms obtained by multiplying the first kernel by the complex conjugate of the second.

On a common chart near tangency, both factors use the Dirichlet Airy
amplitude in~\eqref{eq:profile}, evaluated at $Q$ and $Q_0$,
respectively. This amplitude is obtained from the free Airy amplitude
by the replacement in~\cite[p.~146]{ss}. It applies throughout the
glancing chart, including to transverse rays whose directions remain
in that chart. A conic cutoff equal to one on the smaller support may thus
be inserted in the larger one. When the two intermediate directions are separated, their
momenta at $Z$ differ by a fixed angle. The phase of the product then has a nonzero $Z$ gradient.
Since $x(Z)>x_*$ on the support of the intermediate cutoffs, integration by parts in $Z$ in the
interior phase gives $O(h^N)$ for every $N$. The enlarged charts cover the overlap with the
transverse rays.
In each glancing term both waves start at~$Z$, where~$x(Z)>x_*$.
The factor at $Q_0$ is the complex conjugate of the kernel propagated from $Z$ to $Q_0$.

\subsection{The glancing terms}\label{secglancing}

Smith and Sogge used the composition at a fixed time to study the
Dirichlet wave kernel when both endpoints are close to the boundary
and to prove their fixed-time $L^p$ estimates~\cite[pp.~147-148]{ss}.
Here we use their representation to compare the Dirichlet and free
waves on each glancing chart. We estimate the free contribution and
write the difference as an integral involving the Airy amplitudes at
$Q$ and $Q_0$. It then remains to bound this integral by $Ch^{-2}/|t|$
uniformly as both points approach the boundary.

We use $(\tau,-\tau\zeta_0,\tau\eta)$ for the three homogeneous
variables, up to permutation of the last two coordinates. Thus $\tau>0$ is the temporal frequency,
$\eta$ parametrizes the glancing direction and $\zeta_0$ is the boundary value of the Airy phase at
unit frequency. We write $\xi=(\zeta_0,\eta)$. We use the complex conjugate of the representation
in~\cite[pp.~143-148]{ss} and denote the negative of their unit-frequency spatial phase by
$\theta$. In this convention the outgoing factor is $A_-(s)=\Ai(e^{2\pi i/3}s)$, and
$A_+(s)=\overline{A_-(s)}$ for real $s$. This agrees with the negative half-wave chosen above: the
temporal factor is $e^{-it\tau}$. The spatial phase is $\tau\theta$ and the Airy argument is
$\tau^{2/3}\zeta$. In exterior normal coordinates $(x,y)$ the normalization
of~\cite[pp.~141-144]{ss} gives
\begin{equation}\label{near:eik}
 \zeta=\zeta_0-xm,\qquad
 |\nabla\theta|^2-\zeta|\nabla\zeta|^2=1,\qquad
 \nabla\theta\cdot\nabla\zeta=0\,.
\end{equation}
Here $m$ is smooth and strictly positive. The two eikonal identities
hold for $\zeta\le0$. At the boundary, for $\zeta_0>0$, the error
in each identity is $O(\zeta_0^N)$ for every $N$ as $\zeta_0\to0$.
To describe the role of $\eta$, we fix a point $P\in\partial\Omega$
and set $\zeta_0=0$. The unit direction of the tangent ray at $P$ is
$\nabla_{\partial\Omega}\theta(P,0,\eta)$. By the rank condition
in~\cite[Lemma~A.1]{ss}, its derivative with respect to $\eta$ is
nonzero. Thus $\eta$ is a local coordinate on the circle of unit
tangent directions at $P$.

For $\lambda=(\tau,-\tau\zeta_0,\tau\eta)$, we write $b(X,\lambda)$ for the Dirichlet amplitude at $X$, where
$X$ stands for either $Q$ or $Q_0$. With $\zeta=\zeta(X,\xi)$, the replacement of the free amplitude in~\cite[p.~146]{ss} gives
\begin{equation}\label{eq:profile}
\begin{aligned}
 b(X,\lambda)={}&a_0\left[\Ai(\tau^{2/3}\zeta)
       -\frac{\Ai(\tau^{2/3}\zeta_0)}{A_-(\tau^{2/3}\zeta_0)}
                  A_-(\tau^{2/3}\zeta)\right]\\
 &+\tau^{-1/3}a_1\left[\Ai'(\tau^{2/3}\zeta)
       -\frac{\Ai(\tau^{2/3}\zeta_0)}{A_-(\tau^{2/3}\zeta_0)}
                  A_-'(\tau^{2/3}\zeta)\right]\,.
\end{aligned}
\end{equation}
The primes denote derivatives with respect to the Airy argument. The two transport symbols $a_0,a_1$ have order zero and $a_1=0$ at $x=0$. The first bracket vanishes there since $\zeta=\zeta_0$, so the full amplitude has zero Dirichlet trace. The free amplitude consists of the $\Ai$ and $\Ai'$ terms outside the quotients.
Let $K$ denote the Fourier integral operator of order $1/6$
in the conjugated representation of Smith and Sogge
[32, pp.~146--148], before the time translation by $T_0$.
For initial data $f$ supported in the intermediate chart,
$\widehat{Kf}(\lambda)$ is the incident coefficient in the
Airy representation with integration measure $d\lambda$.
The same operator $K$ is used for the free and Dirichlet waves,
since the boundary condition modifies only the amplitude
at the endpoint.

We use $\lambda=(\tau,-\tau\zeta_0,\tau\eta)$ as the integration
variable in the kernel from $Z$ to $Q$, and
$\lambda'=(\tau',-\tau'\zeta_0',\tau'\eta')$ in the conjugate
kernel from $Z$ to $Q_0$.
In~\eqref{near:product} only, we write $\theta(X,\lambda)$ for the
homogeneous extension $\tau\theta(X,\xi)$. 
In~\eqref{near:composition-at-T0} the second kernel is conjugated, so the two time factors give
\begin{equation*}
 e^{-i(T_0+t)\tau}e^{iT_0\tau'}=e^{-it\tau}e^{iT_0(\tau'-\tau)}\,.
\end{equation*}
The endpoint phases and amplitudes are independent of~$Z$. We integrate the product of the first incident factor and the conjugate of the second against~$\psi_j(Z)^2\,dZ$. Multiplying this integral by~$e^{iT_0(\tau'-\tau)}$ gives the coefficient~$\tau^{1/3}q(\lambda,\lambda')$ in~\eqref{near:product}.

\begin{lemma}\label{near:glancing-reduction}
On each glancing chart, the kernel of the composition before frequency
localization is given, modulo a smooth kernel, by
\begin{equation}\label{near:product}
 \iint e^{-it\tau+i\theta(Q,\lambda)-i\theta(Q_0,\lambda')}
 b(Q,\lambda)\,\tau^{1/3}q(\lambda,\lambda')\,
 \overline{b(Q_0,\lambda')}\,d\lambda\,d\lambda'\,.
\end{equation}
The same formula holds for the free wave with both amplitudes replaced
by their free parts. After frequency localization as
in~\eqref{near:composition-at-T0}, the free contribution is bounded by
$Ch^{-2}/|t|$ for $\max(h,a/2)\le |t|\le t_*$, uniformly for
$0\le r\le a\le\rho$.
\end{lemma}

\begin{proof}
Both the free and the Dirichlet waves use the same incident
operator $K$. Denoting by $k(\lambda,Z)$ the kernel of the map
$f\mapsto\widehat{Kf}(\lambda)$, we have
\begin{equation*}
 \tau^{1/3}q(\lambda,\lambda')
 =e^{iT_0(\tau'-\tau)}
 \int k(\lambda,Z)\overline{k(\lambda',Z)}
 \psi_j(Z)^2\,dZ\,.
\end{equation*}
The factor~$e^{iT_0(\tau'-\tau)}$ in~$q$ depends only on~$\lambda'-\lambda$. Thus~$\partial_\lambda+\partial_{\lambda'}$ annihilates it, and its~$\partial_{\lambda'}$ derivatives are bounded for fixed~$T_0$. The estimate of~\cite[p.~148]{ss} therefore gives
\begin{equation*}
 \left|(\partial_\lambda+\partial_{\lambda'})^\alpha
       \partial_{\lambda'}^\beta q(\lambda,\lambda')\right|
 \le C_{\alpha\beta N}\,\tau^{-|\alpha|}
       (1+|\lambda'-\lambda|)^{-N},
 \qquad \tau\ge1\,.
\end{equation*}
The derivative $\partial_\lambda+\partial_{\lambda'}$ leaves
$\lambda'-\lambda$ fixed.

Frequency localization in the two propagation times
in~\eqref{near:composition-at-T0} inserts the factors
$\chi(h\tau)$ and $\widetilde\chi(h\tau')$
in~\eqref{near:product} for the chosen half-wave sign. The
local representation holds on a slightly larger fixed time interval.
On the smaller interval, convolution in time gives these multipliers
up to an $O(h^\infty)$ error. Away from the evaluation time, the
rapid decrease of the convolution kernel and integration by parts
give this error both for the exact operator, as
in~\eqref{common:cosine-representation}, and for the oscillatory
representation, whose symbols have polynomial bounds. The smooth
remainders of the local construction have bounded time derivatives
of every fixed order up to the boundary~\cite[pp.~146-148]{ss}.
Their contribution is $O(h^\infty)$ since all moments of the
convolution kernel vanish. For the conjugate half-wave we use the
conjugate cutoff.

We now write $\delta=\lambda'-\lambda$. For fixed $\lambda$ this is
a translation, so $d\lambda'=d\delta$, while
\[
 d\lambda=\tau^2\,d\tau\,d\zeta_0\,d\eta\,.
\]
At fixed $\delta$, each derivative in $\zeta_0$ or $\eta$ is a linear
combination of the components of
$\partial_\lambda+\partial_{\lambda'}$ with coefficients of size
$O(\tau)$. The same holds for $\tau\partial_\tau$ at fixed
$(\zeta_0,\eta,\delta)$. Thus, at fixed $\delta$, the derivatives $\partial_{\zeta_0}$,
$\partial_\eta$ and $\tau\partial_\tau$ preserve the bound
$C_N(1+|\delta|)^{-N}$ for every $N$. The radial measure is
$\chi(h\tau)\tau^2\,d\tau$.
At $Q_0$ we write $\xi'=(\zeta'_0,\eta')$. Since
$\delta=\lambda'-\lambda$, we have
\begin{equation}\label{common:shifts}
 (\tau',-\tau'\zeta'_0,\tau'\eta')
 =(\tau,-\tau\zeta_0,\tau\eta)+\delta.
\end{equation}
We work at positive frequencies on the conic supports.
On $|\delta|>\tau^{1/8}$, the rapid decrease of $q$ in $\delta$
gives $O(h^\infty)$ after integration. The endpoint Airy
factors have at most polynomial growth there, since $\zeta\le\zeta_0$
and each outgoing Airy factor is multiplied by the boundary quotient
at its own parameter. On $|\delta|\le\tau^{1/8}$ we have
\[
 |\xi'-\xi|\le C|\delta|/\tau,\qquad
 h|\tau'-\tau|=O(h^{7/8})
\]
on the support of $\chi(h\tau)$. Since $\widetilde\chi$ equals one
on a neighbourhood of $\operatorname{supp}\chi$, we have
$\widetilde\chi(h\tau')=1$ there for $h$ sufficiently small.
We use a smooth cutoff in $\delta/\tau^{1/8}$. Derivatives falling
on this cutoff are supported where $|\delta|\sim\tau^{1/8}$ and give
$O(h^\infty)$ after integration by the same estimate for $q$.

On each glancing chart we subtract the free contribution formed with the
same intermediate cutoff. The intermediate operator is the same
because the incoming segment is free up to its entry into the chart,
and the replacement in~\cite[p.~146]{ss} changes only the endpoint
amplitude. Before the Airy change of variables, the intermediate
cutoff is an order-zero pseudodifferential operator in the initial
point and direction. In the free contribution this operator is composed
with its adjoint. Conjugation by free propagation for time $T_0$
preserves its order. Thus the free contribution has the usual free
half-wave phase and a smooth angular symbol. When
$|Q-Q_0|\gtrsim|t|$ and $\tau|Q-Q_0|\ge1$, stationary phase in the
angular variables gives $C/(\tau|Q-Q_0|)$. When $|Q-Q_0|\ll|t|$,
we integrate by parts in $\tau$. For $\tau|t|=O(1)$ the absolute
bound suffices. This estimates the free contribution on each chart.
\end{proof}

\subsection{Estimate near the Airy transition}
We now estimate the amplitudes in the difference between the Dirichlet
and free contributions near the transition of the boundary Airy factor.
We localize smoothly to $\zeta_0\ge-2h^{2/3}$ and set
$v=-\zeta_0/h^{2/3}$ and $\langle v\rangle=(1+v^2)^{1/2}$.
At an endpoint of height $x\gg h^{2/3}\langle v\rangle$, we put the
Airy oscillations in the phase. Elsewhere we keep the Airy functions
in the amplitude. We write both phases at $\lambda$, keeping the
exponential of the phase difference at $Q_0$ in the amplitude.

\begin{lemma}\label{near:airy-transition}
After integration in~$\delta=\lambda'-\lambda$, we factor out~$\chi(h\tau)\tau^2\,d\tau\,dv\,d\eta$. Since~$|d\zeta_0|=h^{2/3}|dv|$, each amplitude includes the factor~$\tau^{1/3}h^{2/3}$. For every~$N$ its absolute value is bounded by
\begin{equation*}
 C_N\langle v\rangle^{-N}
 \frac{h^{2/3}}{\bigl((h^{2/3}+a)(h^{2/3}+r)\bigr)^{1/4}}\,.
\end{equation*}
The bound is uniform for~$0\le r\le a\le\rho$ and holds after any fixed number of~$\partial_v$, $\partial_\eta$ and~$\tau\partial_\tau$ derivatives, with~$h,v,\eta$ fixed in the radial derivative.
\end{lemma}

\begin{proof}
In the difference between the Dirichlet and free contributions, every term contains the boundary quotient at one or both endpoints.
For $v<-1$, the boundary quotient at $Q$ is bounded by
$C\exp(-\tfrac43\tau\zeta_0^{3/2})$. At $Q_0$ the same bound holds
with $\tau'$ and $\zeta'_0$. On $|\delta|\le\tau^{1/8}$,
the two boundary Airy arguments differ by $O(\tau^{-5/24})$.
At either endpoint the local Airy argument is at most its boundary
value. The quotient therefore absorbs the exponential growth of the
outgoing factor at that endpoint and leaves a factor
$Ce^{-c|v|^{3/2}}$. Fixed derivatives introduce only polynomial
factors in the Airy arguments.

At height $x$ we split smoothly according to $x/(h^{2/3}\langle v\rangle)$. When this ratio is
sufficiently large, $-\zeta(X)\sim x$ and we extract either Airy oscillation present in the factor.
Its weight is at most~$C(1+x/h^{2/3})^{-1/4}$, also for the terms containing~$\Ai'$ or~$A_-'$ in~\eqref{eq:profile}, since
$\tau^{-1/3}(\tau^{2/3}x)^{1/2}=\sqrt{x}$. Otherwise~$1+x/h^{2/3}\lesssim\langle v\rangle$.
We keep the factors in Airy form, without asymptotic expansion. The Airy argument and its required derivatives grow at most polynomially in~$\langle v\rangle$. Any growing
outgoing Airy factor is kept together with the quotient at that same endpoint, as above. Both estimates hold uniformly for $0\le x\le\rho$. In the first case $h^{2/3}/x$ is bounded and $\sqrt{x}\le\sqrt{\rho}$. 
{In the second case the same weight introduces a factor~$(1+x/h^{2/3})^{1/4}\lesssim\langle v\rangle^{1/4}$, absorbed by the rapid decay in~$v$. Combining the two weights with~$\tau^{1/3}|d\zeta_0|=\tau^{1/3}h^{2/3}|dv|$ gives
\begin{equation*}
 \tau^{1/3}h^{2/3}
 \left(1+\frac{a}{h^{2/3}}\right)^{-1/4}
 \left(1+\frac{r}{h^{2/3}}\right)^{-1/4}
 =(h\tau)^{1/3}\frac{h^{2/3}}{\bigl((h^{2/3}+a)(h^{2/3}+r)\bigr)^{1/4}}\,.
\end{equation*}
On the support of~$\chi(h\tau)$, the factor~$(h\tau)^{1/3}$ and all its~$\tau\partial_\tau$ derivatives are bounded.}
It remains to estimate derivatives of the amplitude.
Indeed $\partial_v$ on an extracted
Airy symbol introduces a factor $O(h^{2/3}/x)$, $\partial_\eta^j\zeta=O_j(x)$ for $j\ge1$, and $h\tau$ ranges in a compact subset of $(0,\infty)$. To put the extracted source phase at the unshifted parameter, we
keep in the amplitude the exponential of the source phase difference with the negative
sign from conjugation. For a homogeneous source phase, denoted by $\phi$ in this calculation, \[
 \phi(\lambda')-\phi(\lambda)=\int_0^1(\lambda'-\lambda)\cdot
                 \nabla_\lambda\phi\bigl(\lambda+s(\lambda'-\lambda)\bigr)\,ds.
\]
The angular derivatives of the Airy
action have size $O_j(x^{3/2})$ and one normalized $\zeta_0$ derivative introduces at most a factor $C/x$ there.
Thus the first $\lambda$ derivatives in this integral are bounded. Each further
differentiation in $v$ gives at most a factor $Ch^{2/3}/x$, which is bounded since
$x\gtrsim h^{2/3}$. Angular derivatives preserve these estimates. At fixed $\lambda'-\lambda$,
radial differentiation also acts on the change in the normalized parameters, introducing a factor
$O((1+|\lambda'-\lambda|)/(\tau x))$ on an extracted factor. All resulting powers of $1+|\lambda'-\lambda|$ are integrable against
the rapidly decreasing symbol. These bounds include the radial shift $\tau'-\tau$. We use the
differentiated Airy expansions in~\cite[\S9.7]{dlmf}.
\end{proof}

This is precisely~\eqref{common:transition-weight}, including all derivatives required by
Lemma~\ref{lem:common}. On $\zeta_0\le-h^{2/3}$, both endpoint Airy arguments are oscillatory;
the appendix controls their Airy actions, the angular critical phase, and the remaining
normal integral in Sections~\ref{common:normal-actions}-\ref{common:normal-curvature}.
On the transverse charts, Section~\ref{common:transverse} treats all
combinations of direct and transversely reflected waves.

Lemma~\ref{lem:common} now gives $Ch^{-2}/|t|$ in the remaining time range. Its smallness conditions are fixed bounds on the charts and on $\rho$. The time reduction gives $a\le 2|t|$, and in the angular calculation with $\ell\gtrsim |t|$ this implies $a\lesssim\ell$, where $\ell$ is the tangential separation defined in Appendix~\ref{common:tangential}. Lemma~\ref{lem:common-times} completes~\eqref{near:goal} for all real $t$.\qedhere
\end{proof}

\section*{Proof of Theorem~\ref{thm:near-boundary}}
Choose $\rho$ from Proposition~\ref{near:prop-two-points}. Apply
Proposition~\ref{prop-est2} with $c_0=\rho$ and take $0<c_{\mathrm{obs}}<\rho/4$,
as allowed there. Apply Proposition~\ref{thmdisp3D}
with $c_0=c_{\mathrm{obs}}$. We take the smallest of the three frequency
thresholds for $h_0$ and the largest of the three constants for $C$.

By symmetry we may assume $r\le a$. If $r\ge c_{\mathrm{obs}}$, both distances
are at least $c_{\mathrm{obs}}$ and Proposition~\ref{thmdisp3D} applies.
If $r<c_{\mathrm{obs}}$ and $a\ge\rho$, we use Proposition~\ref{prop-est2}.
If $r<c_{\mathrm{obs}}$ and $a<\rho$, both distances are at most $\rho$ and
we use Proposition~\ref{near:prop-two-points}. This proves~\eqref{eq:goal}.
The other sign of the half-wave is obtained by replacing $t$ by $-t$.
Since the positive half-wave kernel is $2\chi(hD_t)u$, this gives~\eqref{eq:dispersion-operator} after enlarging $C$.

\section{The Neumann boundary condition}\label{sec:neumann}
We denote by $G_N$ and $G_0$ the outgoing Neumann and free Green functions, respectively, and take $\nu$ pointing from $\Theta$ into $\Omega$. At high frequencies we use the same phases as for Dirichlet in each of the three configurations. We first determine the reflected wave by cancelling the normal derivative of the incident wave on the boundary.

We take the normalization of Melrose and Taylor, for which $\partial_\nu\theta=0$ at the boundary~\cite[(8.1.8)]{meta87}. We use~\eqref{opT} for the incident field. For the outgoing field we replace $(\Ai,\Ai')$ by $(A_-,A_-')$ and the incident coefficient $\widehat F$ by $\widehat F_{\rm out}$. At the boundary, since $a_1=0$, the coefficients of $\Ai$ and $\Ai'$ in the normal derivative of the incident wave are, respectively,
\begin{equation*}
 \partial_\nu a_0,\qquad
 \tau^{2/3}(\partial_\nu\zeta)a_0+\tau^{-1/3}\partial_\nu a_1\,.
\end{equation*}

Let $J$ be the Fourier integral operator with phase $\tau\theta|_{\partial\Omega}$ and amplitude $a_0|_{\partial\Omega}$ in the formula for the boundary trace~\cite[(7.1.8A)]{meta87}. In the normalization of~\eqref{opT} we include the common prefactor $\tau^{7/6}$ in $J$. The operator $J$ is elliptic on the chart, and we denote its microlocal inverse by $J^{-1}$. The two terms in the normal derivative have the same phase as $J$, with the two amplitudes displayed above. To write the Neumann condition in the model variables, we compose each of the corresponding operators on the left with $J^{-1}$. We denote the resulting operator by $B$ for the term containing the Airy function and by $A$ for the term containing its derivative. At fixed $\tau$, we write $A$ and $B$ in Fourier variables, where they act on functions of $(\zeta_0,\eta)$. Since $\partial_\nu\zeta$ is bounded away from zero, $A$ is elliptic of order $2/3$, while $B$ has order zero. We set $\mathcal P=A^{-1}B$, which has order $-2/3$~\cite[(8.1.5)-(8.1.11)]{meta87}. In the boundary formulas each Airy function is evaluated at $\tau^{2/3}\zeta_0$ and acts by multiplication in Fourier variables. We write $c=\Ai A_-'-\Ai' A_-$ for the constant Wronskian.

\begin{lemma}[The outgoing coefficient and the boundary trace]\label{neumann:airy-lemma}
On a glancing chart, for sufficiently large $\tau$, the Neumann condition determines the outgoing coefficient by
\begin{equation}\label{neumann:coefficient}
 \widehat F_{\rm out}=
 -\frac{\Ai'}{A_-'}\widehat F
 -\frac{c}{A_-'}\bigl(I+\mathcal P(A_-/A_-')\bigr)^{-1}
                  \mathcal P\,\frac{\widehat F}{A_-'}\,.
\end{equation}
The boundary value of the total field is $J$ applied to
\begin{equation}\label{neumann:boundary-trace}
 c\bigl(I+(A_-/A_-')\mathcal P\bigr)^{-1}\frac{\widehat F}{A_-'}\,.
\end{equation}
Both identities hold on the smaller chart modulo smoothing operators.
\end{lemma}

\begin{proof}
Applying $A^{-1}J^{-1}$ to the Neumann condition gives
\begin{equation*}
 (A_-'+\mathcal P A_-)\widehat F_{\rm out}
 =-(\Ai'+\mathcal P\Ai)\widehat F\,.
\end{equation*}
The coefficient $-(\Ai'/A_-')\widehat F$ cancels the differentiated Airy terms and leaves $\mathcal P(c\widehat F/A_-')$ as normal datum. Factoring $A_-'+\mathcal P A_-=(I+\mathcal P(A_-/A_-'))A_-'$ gives~\eqref{neumann:coefficient}. Before applying $J$, the boundary value is $\Ai\widehat F+A_-\widehat F_{\rm out}$. Multiplication on the left by $I+(A_-/A_-')\mathcal P$ and the normal boundary equation give $c\widehat F/A_-'$, which yields~\eqref{neumann:boundary-trace}.

For real $z$, $A_+'(z)=\overline{A_-'(z)}$. If $A_-'(z)$ vanished, both derivatives would vanish at $z$, contradicting the nonzero Wronskian of $A_+$ and $A_-$. Thus $A_-'$ has no real zeros. The quotient $A_-/A_-'$ is bounded on the real axis and is a multiplier of order zero in the Airy calculus~\cite[(8.1.13)-(8.1.16)]{meta87}. To estimate the inverses in~\eqref{neumann:coefficient} and~\eqref{neumann:boundary-trace}, we fix the temporal frequency $\tau$. We keep the parameters $\xi=(\zeta_0,\eta)$ of Section~\ref{sec:near-boundary} and take the spatial cutoffs and symbols independent of time. Thus $\mathcal P$ preserves $\tau$. We denote its kernel in the Fourier variables at this fixed frequency, with respect to $d\xi'$, by $p_\tau(\xi,\xi')$. It satisfies
\begin{equation*}
 |p_\tau(\xi,\xi')|\le C_N\tau^{-2/3}\,\tau^2
 (1+\tau|\xi-\xi'|)^{-N}\qquad(\tau\ge1)\,.
\end{equation*}
The localized symbol has order $-2/3$, and integration by parts in its two spatial variables gives rapid decrease in the difference of the spatial Fourier variables $(-\tau\zeta_0,\tau\eta)$. Changing these variables to $\xi$ gives the Jacobian $\tau^2$. When differentiating we keep $\tau(\xi'-\xi)$ fixed. Derivatives in $\xi$ at fixed $\tau$, and $\tau\partial_\tau$ at fixed $\xi$, preserve the displayed bound. We take $N>2$. The integral of $\tau^2(1+\tau|\xi-\xi'|)^{-N}$ in either variable is bounded independently of $\tau$, by the substitution $\tau(\xi'-\xi)$. Cauchy-Schwarz therefore gives
\begin{equation*}
 |(\mathcal P f)(\xi)|^2
 \le C\tau^{-2/3}\int |p_\tau(\xi,\xi')|\,|f(\xi')|^2\,d\xi'\,.
\end{equation*}
Integrating in $\xi$ and using the other integral bound gives $\|\mathcal P f\|_{L^2(d\xi)}\le C\tau^{-2/3}\|f\|_{L^2(d\xi)}$. Multiplication by $A_-/A_-'$ is bounded on $L^2(d\xi)$, so the same estimate holds with this multiplication on either side of $\mathcal P$. For sufficiently large $\tau$ both products have norm at most $1/2$. Expanding either inverse in powers of its product through degree $n-1$ leaves an operator of norm at most $2(C\tau^{-2/3})^n$.
\end{proof}

At either endpoint, adding the outgoing contribution from the first term of~\eqref{neumann:coefficient} to the incident field gives
\begin{equation}\label{neumann:profile}
 a_0\left[\Ai(\tau^{2/3}\zeta)
 -\frac{\Ai'(\tau^{2/3}\zeta_0)}{A_-'(\tau^{2/3}\zeta_0)}
  A_-(\tau^{2/3}\zeta)\right]\,,
\end{equation}
together with the term in $\tau^{-1/3}a_1$ in which we differentiate only the Airy functions at $\tau^{2/3}\zeta$. The second term of~\eqref{neumann:coefficient} accounts for the remaining normal datum.

For negative argument the reciprocal of~$A_-'$ has the same phase as the reciprocal of~$A_-$ and order $-1/4$ in place of $1/4$. The quotient~$A_+'/A_-'$ has phase~$-4z^{3/2}/3$ at argument~$-z$, with the same differentiated order-zero bounds as~$A_+/A_-$. For positive argument the reciprocal of~$A_-'$ decreases exponentially. When using~\eqref{neumann:coefficient}, the inverse of~$A_-'$ on the left is paired with the outgoing Airy factor at the \emph{same} Fourier parameter. Since~$\zeta\le\zeta_0$, it compensates for its growth even when the other Fourier parameter is far away. The reciprocal at the incoming parameter is separately bounded on the real axis. We use this grouping also in the differentiated equation and boundary errors. Differentiation of any fixed order introduces at most a fixed power of $\tau$ in the grouped factors. These statements follow from the differentiated Airy expansions~\cite[\S\S9.2 and 9.7]{dlmf} and apply also to the term with~$\tau^{-1/3}a_1$.

We now compare the approximate field with $G_N$ for $a\geq c_0>0$. On a transverse chart at the point of entry, the normal derivatives of the incident and reflected phases are nonzero and opposite. The leading reflection coefficient is therefore~$+1$. At each subsequent order, the Neumann condition determines the next reflected coefficient by division by the normal derivative of the reflected phase. If we continue the incident ray along a straight line through the obstacle, it meets the boundary again at a point~$P$. At this exit point, the ray points into~$\Omega$, so that $\omega(P,Q_0)\cdot\nu_P>0$. The corresponding part of the free wave is therefore outgoing near~$P$. We subtract this continuation near~$P$ to cancel its normal derivative there.

We partition the incident wave and extend the outgoing field as in Appendix~\ref{far:incident-transport}. On a glancing chart, wherever the spatial cutoff varies along the boundary, the gradient in $\xi$ of the full phase at unit frequency is bounded away from zero for both Airy branches. We check that this lower bound persists in the additional integrals in~\eqref{neumann:coefficient}. In each term of the finite expansion of the inverse, we fix the differences $\tau(\xi'-\xi)$ at each occurrence of $\mathcal P$. The kernel bounds above allow us to discard differences larger than $\tau^{1/8}$ with an error of arbitrarily high order. For the remaining differences the shifts in $\xi$ are $O(\tau^{-7/8})$. On each branch the gradient of the Airy action differs from its value at zero shift by at most $O(\tau^{-7/16})$, since it involves the square root of the positive part of $-\zeta$ or $-\zeta_0$. The smooth parts of the phase gradients change by $O(\tau^{-7/8})$. The lower bound therefore persists, and each integration by parts in $\xi$ still gains at least $\tau^{-1/3}$, as in Appendix~\ref{far:incident-transport}. For a fixed number of spatial derivatives, the incident coefficient and the paired outgoing factors grow at most polynomially in $\tau$. The $L^2$ estimate for the remainder of the inverse expansion thus gives any prescribed decay by choosing $n$ sufficiently large.

Let $G_{\mathrm{app}}$ be the sum of $G_0$ and the outgoing corrections. Set
\begin{equation*}
 f=(-\Delta-\tau^2)G_{\mathrm{app}}-\delta_{Q_0}\,,\qquad
 g(y)=\partial_\nu G_{\mathrm{app}}(y,Q_0;\tau)\,,\quad y\in\partial\Omega\,.
\end{equation*}
The outgoing extension in Appendix~\ref{far:incident-transport} ensures that $f$ is supported in a fixed compact subset of $\overline\Omega$. For every fixed $m,N\geq 0$, taking the expansions to sufficiently high order gives
\begin{equation*}
 \|f\|_{H^m(\Omega)}+\|g\|_{H^m(\partial\Omega)}
 \leq C_{m,N}a^{-1}\tau^{-N}\,,
\end{equation*}
uniformly for $a\geq c_0$. The factor $1/a$ comes from the incident wave in Appendix~\ref{far:incident-transport}.

Choose a smooth cutoff $\kappa$ supported near $x=0$ and equal to one there. Set $E(x,y)=x\kappa(x)g(y)$. Since $\partial_\nu=\partial_x$ at the boundary, $\partial_\nu E|_{x=0}=g$. The outgoing difference $w=G_N-(G_{\mathrm{app}}-E)$ satisfies
\begin{equation*}
 (-\Delta-\tau^2)w=-f+(-\Delta-\tau^2)E\quad\text{in }\Omega\,,
 \qquad \partial_\nu w=0\quad\text{on }\partial\Omega\,.
\end{equation*}
The right-hand side is supported in a fixed compact set. 
The preceding estimate gives
\begin{equation*}
 \|(-\Delta-\tau^2)E\|_{H^m(\Omega)}
 \leq C_m(1+\tau^2)\|g\|_{H^{m+2}(\partial\Omega)}
 \leq C_{m,N}a^{-1}\tau^{-N}\,,
\end{equation*}
provided the expansions are taken to sufficiently high order. The exterior is nontrapping, so the localized Neumann resolvent estimate~\cite[Lemma~4.3, (41)]{bsw} with $s=0$ gives the local $L^2$ bound for $w$. Iterating the local elliptic estimate up to the boundary costs at most a fixed power of $\tau$ for each fixed number of derivatives. We absorb this power by increasing the order of the construction. Sobolev embedding then gives $G_N-G_{\mathrm{app}}=w-E=O_N(a^{-1}\tau^{-N})$ near the boundary, also after any fixed number of spatial derivatives in the observation variable.

\paragraph{Time reductions.}
For $v\in H^2(\Omega)$ with $\partial_\nu v=0$, the Neumann elliptic estimate gives $\|v\|_{H^2}\le C(\|\Delta_N v\|_2+\|v\|_2)$. The extension and Fourier inversion used in Lemma~\ref{lemtimelocaliz} therefore give
\begin{equation*}
 \|v\|_\infty\le Ch^{-3/2}(\|v\|_2+h^2\|\Delta_N v\|_2),\qquad 0<h\le1\,.
\end{equation*}
The spectral projection onto frequencies at most $h^{-1}\sup\operatorname{supp}\chi$ has $L^2\to L^\infty$ norm at most $Ch^{-3/2}$. Inserting it on both sides of the frequency-localized wave gives $Ch^{-3}$, as required for $|t|\le h$. Applied in both spatial variables to the cosine integrated against a time test function, the same Sobolev estimate gives the bound in Lemma~\ref{lem:common-times}, since each Laplacian becomes two time derivatives. Finite propagation then gives the same comparison with the free cosine before a wave from the boundary can reach the observation point.

For compactly supported velocity data $f\in L^2$, we apply Melrose's exponential decay estimate for the Neumann problem~\cite[Theorem~1.4 and pp.~58-59]{mel79}. To use its Neumann energy norm, we choose $\psi\in C_c^\infty(\overline\Omega)$ equal to one near the obstacle and the support of $f$. We solve $v-\Delta_N v=f$. Then
\begin{equation*}
 f=(\psi v)-\Delta_N(\psi v)-[-\Delta,\psi]v\,.
\end{equation*}
Both~$\psi v$ and~$[-\Delta,\psi]v$ are compactly supported in~$H^1$, with norms bounded by~$C\|f\|_2$ by the Neumann elliptic estimate. For the density statement in Melrose's Neumann energy space, we regularize a compactly supported~$w\in H^1(\Omega)$ by
\begin{equation*}
 w_\varepsilon=\int \eta_\varepsilon(t)\cos(t\sqrt{-\Delta_N})w\,dt\,,
\end{equation*}
where~$\eta_\varepsilon$ is an even smooth approximate identity supported in~$[-\varepsilon,\varepsilon]$. The spectral multipliers are uniformly bounded and converge pointwise to one. The Neumann form identity~$\|(1-\Delta_N)^{1/2}w\|_2^2=\|w\|_2^2+\|\nabla w\|_2^2$ thus gives~$w_\varepsilon\to w$ in~$H^1(\Omega)$. For fixed~$\varepsilon$, rapid decay of the multiplier puts~$w_\varepsilon$ in the domain of every power of~$\sqrt{-\Delta_N}$. Finite propagation keeps the supports in one compact set. In the sine evolution the Laplacian on~$\psi v$ becomes two time derivatives. Melrose's estimate, applied to each fixed number of derivatives, thus gives the compact-data bound used in the proof of Lemma~\ref{lemtimelocaliz}. Applying the local Neumann elliptic estimate in the two spatial variables as in that proof gives exponential bounds for the local sine and cosine kernels and their fixed derivatives. For two points away from the boundary we use the commutator formula~\eqref{far:large-factor}, which holds for Neumann since the spatial cutoff there vanishes near the obstacle. For two points close to the boundary the geometric exclusion of rays is unchanged, and Neumann propagation~\cite[Theorem~8.5]{vasy} and the local bounds just proved give the remaining time reductions in Lemma~\ref{lem:common-times}.

For a source away from the boundary and $Q$ near it, we use the proof of Lemma~\ref{secclose:late-wave}, placing the source at $Q$ by symmetry. Here~$r\le c_{\mathrm{obs}}<c_0/4$ and~$a\ge c_0$, so the same cutoff vanishes near both~$\Theta$ and~$Q$ and equals one at~$Q_0$. The commutator is supported in a fixed bounded set, so the free sine kernel evaluates the local Neumann cosine and its time derivative at time $t-|Q_0-Y|$, where $|Q_0-Y|=a+O(1)$ and $|Q_0-Y|\ge a/2$. The compact-set estimate above gives $Ca^{-1}e^{-c(|t|-a)}$ for $|t|\ge a+C_*$. For $|t|\ge2(a+C_*)$ the time convolution is then estimated exactly as at the end of Section~\ref{secclose}, using the same bound on the integral against a time test function for the part away from the evaluation time. For $|t|\le2(a+C_*)$, Stone's formula reduces the remaining estimate to $|G_N(Q,Q_0;\tau)|\le C/a$, since $a\ge c_0$ and $\int_0^\infty |\chi(h\tau)|\tau\,d\tau\le Ch^{-2}$.

\begin{proposition}[Both points away from the boundary]\label{neumann:far-estimate}
For every fixed $c_0>0$ there are $C,\tau_0>0$ such that, for $c_0\le r\le a$ and $\tau\ge\tau_0$,
\begin{equation*}
 |(G_N-G_0)(Q,Q_0;\tau)|\le C/(1+a)\,,
\end{equation*}
where the difference is extended to $Q=Q_0$ by continuity.
\end{proposition}

\begin{proof}
The analogue of~\eqref{ubardiez} is a double layer. The
distribution $(-\Delta_{\R^3}-\tau^2)\underline{G_N}$ for the extension by zero
is $\delta_{Q_0}-\operatorname{div}(\nu G_N\,dP)$, by Green's formula and the
Neumann condition. Convolution with $G_0$ gives
\begin{equation}\label{neumann:layer}
 G_N(Q,Q_0;\tau)-G_0(Q,Q_0;\tau)
  =\int_{\partial\Omega}\partial_{\nu_P}G_0(Q,P;\tau)\,
                          G_N(P,Q_0;\tau)\,dP,
\end{equation}
where $\nu_P$ points into $\Omega$ and
\begin{equation*}
 \partial_{\nu_P}G_0(Q,P;\tau)=
 \frac{e^{i\tau|Q-P|}}{4\pi|Q-P|}
 \left(i\tau-\frac1{|Q-P|}\right)
 \bigl(\omega(P,Q)\cdot\nu_P\bigr).
\end{equation*}
We write
\begin{equation*}
 G_N(P,Q_0;\tau)=\frac{e^{i\tau |P-Q_0|}}{|P-Q_0|}
       a^N_{Q_0}(\tau,P)
\end{equation*}
on the boundary. We need the following two properties of this coefficient. In the coordinates $P=(M,s)$ of Section~\ref{secfar}, it and its fixed $M$ derivatives are uniformly bounded, and
\begin{equation*}
 \int\! \sup_M|\partial_M^j\partial_s a^N_{Q_0}(\tau,M,s)|\,ds\le C_j
 \qquad(j\ge0)\,.
\end{equation*}
On $s\ge0$, the bounds for $\partial_M^j\partial_s^k a^N_{Q_0}$ are $C_{j,k,N}\tau^{k/3}(1+\tau^{1/3}s)^{-N}$.

Expand the inverse in~\eqref{neumann:boundary-trace} through degree~$n-1$ as in Lemma~\ref{neumann:airy-lemma}. On a fixed chart, \eqref{geom:recovered-F} gives~$\|\widehat F\|_{L^2(d\xi)}\lesssim\tau/L$. Since~$1/A_-'$ is bounded and~$|P-Q_0|\lesssim L$, Cauchy-Schwarz in~$\xi$ after applying~$J$ and removing the spherical factor bounds the remainder in~$\partial_M^j\partial_s^k a^N_{Q_0}$ by~$C_{j,k,n}\tau^{7/6+1+j+k-2n/3}$. We choose~$n$ large enough for the prescribed derivatives and decay.

In each finite term we take the Fourier parameter of the rightmost multiplier as the integration variable. The change in~$\tau\theta$ is absorbed in the amplitude by the integral of the homogeneous phase gradient along the shift. Differentiation gives at most polynomial factors in the Fourier differences. At fixed~$\tau$ we set~$z_0=-\tau^{2/3}\zeta_0$ as in Section~\ref{secclose}. Each differentiation in~$z_0$ gains a factor~$C\langle z_0\rangle^{-1}$ in the bound for the correction symbol of order~$-2/3$. Indeed, $|\partial_{z_0}^k(A_-/A_-')(-z_0)|\le C_k\langle z_0\rangle^{-1/2-k}$, and differentiating the classical factor~$\mathcal P$ gives~$\tau^{-2/3}\lesssim\langle z_0\rangle^{-1}$ on the support of the cutoff. The shifted weights are comparable up to polynomial factors in the Fourier differences, which are integrable against the kernels of~$\mathcal P$. The rightmost reciprocal keeps its original Airy action. We insert the incident coefficient~\eqref{geom:recovered-F} in~\eqref{neumann:boundary-trace} and apply $J$ with the normalization of~\eqref{opT}. Stationary phase in $(Z,\eta)$ gives the same reduced phase $G(P,\zeta_0)$ as in Appendix~\ref{far:trace-review}. For the trace $G_N(P,Q_0;\tau)$, divided by $e^{i\tau|P-Q_0|}/|P-Q_0|$, the analogue of~\eqref{far:airy-trace} has the power $\tau^{7/6+1-3/2}=\tau^{2/3}$ and denominator $A_-'(\tau^{2/3}\zeta_0)$. Here $\tau/L$ comes from the incident coefficient, and $|P-Q_0|/L$ is uniformly bounded with its derivatives. The factor~$\tau^{2/3}$ is absorbed by the change of variables~$|dz_0|=\tau^{2/3}|d\zeta_0|$. For~$z_0\ge1$, $1/A_-'(-z_0)$ has the same oscillatory factor as~$1/A_-(-z_0)$ and its amplitude has order~$-1/4$ in~$z_0$. The nonstationary estimates following~\eqref{far:airy-matching} give the bounds on the shadow side and the $C_{j,k}\tau^{k/3}$ bounds for $|s|\le\tau^{-1/3}$. For~$s<-\tau^{-1/3}$ the substitution~$-\zeta_0=s^2\sigma$ gives~$dz_0=\tau^{2/3}s^2\,d\sigma$. Together with the weight~$z_0^{-1/4}$, this gives~$(\tau|s|^3)^{1/2}$ times a bounded symbol near the critical point. The critical point is nondegenerate and its critical value is zero after taking out the spherical phase. The leading stationary coefficient is smooth up to $s=0$, since the critical root divided by $|s|$ and the Hessian of the rescaled phase are smooth and bounded away from zero. The first stationary remainder is $O((\tau |s|^3)^{-1})$ and the boundary correction is $O(\tau^{-2/3})$, including after fixed $\partial_M$ and $s\partial_s$ derivatives. In particular
\begin{equation*}
 |\partial_M^j\partial_s a^N_{Q_0}|
 \le C_j\bigl(1+\tau^{-1}|s|^{-4}+\tau^{-2/3}|s|^{-1}\bigr)
 \qquad (s<-\tau^{-1/3}),
\end{equation*}
whose integral is bounded independently of $\tau$. Indeed $\tau^{-1}\int_{\tau^{-1/3}}^{s_0}s^{-4}\,ds\le1/3$ and the remaining singular term contributes $O(\tau^{-2/3}\log\tau)$ on this fixed neighbourhood. The interval $|s|\le\tau^{-1/3}$ contributes $O(1)$ and the estimate on $s>\tau^{-1/3}$ is integrable after the change of variable $\tau^{1/3}s$. This proves the stated variation bound. The transverse and fixed shadow regions are treated by the same geometrical optics and outgoing resolvent argument as in Appendix~\ref{far:trace-review}, with the Neumann reflection coefficient and a lift of the error in the normal derivative.

In~\eqref{neumann:layer} we remove the factor $\tau/((1+a)(1+r))$ and use the phase $\Phi$ from~\eqref{far:defI}. The remaining amplitude is $a^N_{Q_0}$ times bounded smooth factors and the normal component $\omega(P,Q)\cdot\nu_P$. We estimate the whole integral across the apparent contour of $Q_0$ with the variation bound above. For $\lambda=\tau/(1+r)\le1$ the absolute bound suffices. For $\lambda\ge1$ we use the phase partition of Section~\ref{secfar}. The trace is rapidly decreasing on every fixed region in the shadow. For bounded~$r$, the phase charts near the contour apply on both sides by continuity. A nonstationary chart is estimated by one integration by parts. Near a critical point with uniformly definite Hessian, we take Morse coordinates $X=(x_1,x_2)$ centred at that point. The normalized phase is its critical value plus or minus $|X|^2$. The disk $|X|\le 2\lambda^{-1/2}$ contributes $O(\lambda^{-1})$ by its area. Outside $|X|\le\lambda^{-1/2}$ we use a smooth cutoff and integrate by parts with $X/|X|^2$. Differentiating the exponential along this vector field gives the factor $\lambda^{-1}$ after integration by parts. Its divergence vanishes in dimension two. The derivative of the radial cutoff contributes $O(\lambda^{-1})$ on its annulus. Derivatives along the contour and derivatives of smooth factors contribute the same bound since $|X|^{-1}$ is locally integrable in two dimensions. When the derivative falls on the dependence of $a^N_{Q_0}$ on $s$, the coarea formula reduces the estimate to integration along the levels of $s$. A level of~$s$ is a uniform graph $X=(x_1,g(x_1))$ in these coordinates, and
\begin{equation*}
 \int\frac{|X\cdot n|}{|X|^2}\,d\ell
 \le C\int\frac{|g(0)|+x_1^2}{g(0)^2+x_1^2}\,dx_1\le C\,.
\end{equation*}
Here $n$ and $d\ell$ are the unit normal and arclength in these coordinates. We have $|g(x_1)-x_1g'(x_1)|\le |g(0)|+Cx_1^2$ by Taylor's formula, and $|g(0)|\le |g(x_1)|+C|x_1|$. We take the graph in a slightly larger chart whenever its distance from the origin is small. Levels separated from the origin have a bounded integrand. Thus the bound on the $s$ variation gives $C\lambda^{-1}$.

Near a tangent chord the normalized phase of Section~\ref{far:illuminated-complete}, up to an additive constant, is $(\pm b_*+\sigma^2)^2+z^2$. We integrate first at fixed $s$, since the $M$ derivatives of $a^N_{Q_0}$ at fixed $s$ are uniformly bounded. Along $z=0$, $ds/d\sigma$ is bounded away from zero by the calculation following~\eqref{far:chord-weight}. We may therefore use $(s,z)$ as coordinates and regard $\sigma$ as a smooth function of $(s,z)$ with $|\partial_s\sigma|$ bounded below. At fixed $s$ the second derivative of the phase in $z$ is positive on the small chart. Its critical point satisfies
\begin{equation*}
 z_c(s)=-2\sigma(\pm b_*+\sigma^2)\partial_z\sigma
 \qquad\text{at }z=z_c(s)\,.
\end{equation*}
At this point the signed square root of the phase is $(\pm b_*+\sigma^2)(1+4\sigma^2(\partial_z\sigma)^2)^{1/2}$. Its derivative in $s$ is $2\sigma\partial_s\sigma/(1+4\sigma^2(\partial_z\sigma)^2)^{1/2}$, by the critical-point equation. Where $\sigma(s,0)=0$, we have $z_c(s)=0$, the root has value $\pm b_*$ and its first derivative vanishes. At exact tangency its second derivative there is $2(\partial_s\sigma)^2>0$. By smooth dependence this lower bound persists for nearby chords. As in Section~\ref{far:illuminated-complete}, Taylor's formula gives a smooth coordinate $\widetilde\sigma$ in which this root is $\pm b_*+\widetilde\sigma^2$.

Stationary phase in $z$ gives a factor $\lambda^{-1/2}$ with remainder $O(\lambda^{-3/2})$. At fixed $s$, differentiation in $z$ varies only $M$ in $P=\gamma_M(s)$, so the preceding bounds on the $M$ derivatives apply. On the curve $z=z_c(s)$ the outgoing normal component is $O(|\widetilde\sigma|+b_*)$. At $\widetilde\sigma=0$ we have $\sigma=z=0$, and the graph calculation of~\eqref{far:chord-weight} applied to the direction from $P$ to $Q$ gives $O(b_*)$ there. Its first derivative on the curve is bounded. On a $\widetilde\sigma$ interval of length $O(L)$ with $|\widetilde\sigma|=O(L)$, this component has supremum $O(L+b_*)$ and variation $O(L)$. The trace restricted to the curve has bounded variation by the integral of $\sup_M|\partial_s a^N_{Q_0}|$ and the bound on $\partial_M a^N_{Q_0}$. Thus the remaining amplitude has supremum and variation $O(L+b_*)$. For $b_*\le\lambda^{-1/2}$ the interval $|\widetilde\sigma|\le3\lambda^{-1/4}$ contributes $O(\lambda^{-1/2})$ by absolute integration. For $b_*>\lambda^{-1/2}$ we put $\widetilde\sigma=\sqrt{b_*}\,v$ on $|v|\le3$. The amplitude including the Jacobian has supremum and variation $O(b_*)$. The critical points of $(\pm1+v^2)^2$ are nondegenerate, so this gives $O(b_*(\lambda b_*^2)^{-1/2})$. On the remaining dyadic intervals $|\widetilde\sigma|\sim L$ the derivative of the phase has size comparable to $L^3$. Integration by parts gives $O(\lambda^{-1}L^{-2})$, summable to $O(\lambda^{-1/2})$ as in Lemma~\ref{far:near-chord}. Together the two integrations give $O(\lambda^{-1})$.

The piece with $\beta>0$ comparable to $(1+r)^{-1}$ in the forward region of Section~\ref{secfar} can be estimated directly in $s$. At $s=0$, $(1+r)\partial_s\Phi=(1+r)(1-\alpha)=(1+r)(\beta^2+\gamma^2)/(1+\alpha)\sim(1+r)^{-1}$. On this chart $(1+r)\partial_s^2\Phi$ is bounded above by a negative constant, as shown in Section~\ref{far:illuminated-complete}. Hence on $s\le0$ the derivative of $(1+r)\Phi$ is comparable to $(1+r)^{-1}+|s|$, and the outgoing normal component is bounded by the same quantity. The quotient of the outgoing normal component by $\partial_s((1+r)\Phi)$ has uniformly bounded variation. Taylor expansion in $s$ gives a derivative bounded by
\begin{equation*}
 C\left(1+\frac{(1+r)^{-1}}{((1+r)^{-1}+|s|)^2}\right).
\end{equation*}
One integration by parts gives $C\lambda^{-1}$. On the shadow side, if $(1+r)^{-1}\le\tau^{-1/3}$, absolute integration using the rapid shadow bound gives $C\tau^{-2/3}\le C\lambda^{-1}$. Otherwise integrate by parts for $0\le s\le c/(1+r)$, where the phase derivative is still comparable to $(1+r)^{-1}$. Beyond this interval the same shadow bound gives
\begin{equation*}
 C_N\tau^{-2/3}\left(\frac{\tau^{1/3}}{1+r}\right)^{2-N}
 \le C\lambda^{-1}\qquad(N\ge3)\,.
\end{equation*}
The other forward pieces are the nonstationary and definite charts already estimated. In the region normalized by $|e_{Q,Q_0}|$, the gain $(\tau|e_{Q,Q_0}|)^{-1}$ is at most $C\lambda^{-1}$. Multiplication by $\lambda/(1+a)$ gives the asserted bound. The double layer in~\eqref{neumann:layer} is smooth across $Q=Q_0$ in this region.
\end{proof}

For $h\le |t|\le2(a+r+C_*)$, and as $r\le a$, we take absolute values in the
frequency integral and use Proposition~\ref{neumann:far-estimate}
to bound the difference of the two wave kernels by
\begin{equation*}
 \frac{C}{1+a}\int_0^\infty |\chi(h\tau)|\tau\,d\tau
 \le\frac{Ch^{-2}}{1+a}\le\frac{Ch^{-2}}{|t|}\,.
\end{equation*}
 We add the free wave estimate. The short- and large-time estimates above cover the remaining times.

\begin{proposition}[Only the observation point is close to the boundary]\label{neumann:mixed-estimate}
For every fixed $c_0>0$ there are $0<c_{\mathrm{obs}}<c_0/4$ and $C,\tau_0>0$ such that
\begin{equation*}
 |G_N(Q,Q_0;\tau)|\le C/a
 \qquad(a\ge c_0,\ 0\le r\le c_{\mathrm{obs}},\ \tau\ge\tau_0)\,.
\end{equation*}
\end{proposition}

\begin{proof}
As in Proposition~\ref{prop-est2}, the free wave, the recovery of $\widehat F$ on the incoming section and the phase $\Phi$ in~\eqref{eq:correction} are those of Section~\ref{secclose}. The first term of~\eqref{neumann:coefficient} gives~\eqref{eq:correction} with boundary quotient $\Ai'(\tau^{2/3}\zeta_0)/A_-'(\tau^{2/3}\zeta_0)$. For $z_0=-\tau^{2/3}\zeta_0\ge1$, the connection formula gives the same two phases as in~\eqref{phipm}. The coefficient of $e^{-4iz_0^{3/2}/3}$ is $-e^{i\pi/6}+O(z_0^{-3/2})$, and its derivative is $O(z_0^{-5/2})$. The corresponding amplitudes therefore satisfy the estimates that follow~\eqref{secclose:curv}. For $z_0<-1$ the quotient has the same exponential decrease as in the Dirichlet calculation, and on $|z_0|\le1$ it is smooth and bounded. These bounds give $C/a$ for the first term.

We estimate the additional terms in~\eqref{neumann:coefficient} by expanding its inverse to a finite order. At fixed $\tau$, we use $\tau(\xi'-\xi)$ as integration variable for each occurrence of $\mathcal P$. The Jacobian cancels the factor $\tau^2$ in $p_\tau$, leaving $C_N\tau^{-2/3}(1+\tau|\xi'-\xi|)^{-N}$, also after angular derivatives at fixed difference. The multiplier $A_-/A_-'$ is bounded on the real axis. The first inverse of $A_-'$ in each term is at the outgoing parameter. Thus it can be grouped with the outgoing Airy factors at $Q$, with $z=-\tau^{2/3}\zeta(Q)=z_0+\tau^{2/3}rm$. If $z_0\le z\le0$, the exponential factor of this product is
\begin{equation*}
 \exp\bigl(-\tfrac23(|z_0|^{3/2}-|z|^{3/2})\bigr)\,.
\end{equation*}
Since $\partial_\eta^j z=O(z-z_0)$ for $j\ge1$ and $|z_0|^{3/2}-|z|^{3/2}\gtrsim(z-z_0)\sqrt{1+|z|}-C$, the exponential absorbs the polynomial factors from angular differentiation. If $z_0\le1$ and $\tau^{2/3}r\le C(1+|z_0|)$, the denominator's exponential decrease for $z_0<-1$ also controls the angular derivatives when $z>0$. Otherwise, or if $z_0\ge1$, we extract the Airy action~$2(-\zeta)^{3/2}/3$ at~$Q$. In this case $r\lesssim-\zeta$ and the remaining factors have bounded angular derivatives as in Section~\ref{secclose}. The second inverse of~$A_-'$, at the incoming parameter, is bounded. All shifted boundary Airy factors depend only on the first two homogeneous variables, so they are independent of~$\eta$ at fixed Fourier differences.

Each homogeneous parameter difference greater than $\tau^{1/8}$ gives a rapidly decreasing contribution by the Fourier kernel estimates and the outgoing quotient bound. When all these differences are smaller, we fix them and $\zeta_0$ in the stationary phase calculation in $(\beta,\gamma,\eta)$. The shift in the incoming phase changes its three-variable Hessian by $O(\tau^{-7/8})$. The Airy action at~$Q$, when extracted, is treated by the same estimate following~\eqref{secclose:det}. Hence the gain is $\tau^{-3/2}$ uniformly, also when the phase has no critical point on the support. Multiplication by $\tau^{13/6}$ leaves $\tau^{2/3}$, which is absorbed by one factor $\tau^{-2/3}$ from $\mathcal P$. The parameter $\zeta_0$ ranges over a fixed interval and the kernels in the differences are integrable. Each additional term is therefore $O(1/a)$. The remainder after sufficiently many terms is $O_N(a^{-1}\tau^{-N})$ for each $N$. The operator being iterated is $O(\tau^{-2/3})$ on the coefficient space $L^2$, and the grouped outgoing quotient and the incoming trace formula have at most polynomial norms there.

For transverse rays the reflection coefficient is $+1$. The transport estimates and the covering of the observation neighbourhood in Section~\ref{secclose} apply, since the two transverse normal roots are uniformly separated. The outgoing extension there also applies to the terms just estimated. Let~$\kappa$ be the height cutoff in the proof of~\eqref{est2}. On the support of~$[-\Delta,\kappa]$ the outgoing phase has positive normal derivative for~$\zeta_0$ below a sufficiently small fixed multiple of the minimum height there. On the complementary region the boundary quotients give rapid decrease, also for the shifted terms. After lifting the remaining normal derivative error, we solve the problem with homogeneous Neumann condition by the cutoff resolvent bound~\cite[Lemma~4.3]{bsw} and apply local Neumann elliptic regularity. This gives a pointwise $O_N(a^{-1}\tau^{-N})$ error. Adding the free contribution proves $|G_N(Q,Q_0;\tau)|\le C/a$, and the preceding time reduction gives the wave estimate.
\end{proof}

\begin{proposition}[Both points close to the boundary]\label{neumann:close-estimate}
For fixed $\chi\in C_c^\infty((0,\infty))$ there exist $\rho,t_*,h_0,C>0$ such that, for $0<h\le h_0$, $0\le r\le a\le\rho$ and $\max(h,a/2)\le |t|\le t_*$,
\begin{equation*}
 \big|\big(\chi(h\sqrt{-\Delta_N})e^{\pm it\sqrt{-\Delta_N}}\big)(Q,Q_0)\big|
 \le Ch^{-2}/|t|\,.
\end{equation*}
\end{proposition}

\begin{proof}
We take $t_*$ and $\rho$ as in Section~\ref{sec:near-boundary}.
By the time reductions above, this is the remaining time interval.
We use the composition~\eqref{near:composition-at-T0} for the Neumann group.
The exclusion of intermediate points near the boundary and the choice of
common charts depend only on the rays. On transverse charts the same
geometric optics estimates apply with the Neumann reflection symbol.
{
To identify the incident operator on a glancing chart, take~$f$ supported in the intermediate chart in~$\{x>x_*\}$ and extend it by zero to~$\R^3$. For~$s\ge0$ put
\begin{equation*}
 w(s,Q)=(\cos(s\sqrt{-\Delta_N})f)(Q)-\bigl(\cos(s\sqrt{-\Delta_{\R^3}})f\bigr)(Q), \quad Q\in\Omega\,.
\end{equation*}
The two cosines have the same Cauchy data in~$\Omega$. By finite propagation~$w=0$ for~$0\le s<x_*$. Its extension by zero to~$s<0$ therefore satisfies the homogeneous wave equation in~$\R\times\Omega$, with no source at~$s=0$.

For an integer~$k\ge0$ take~$f\in H^{-k}(\R^3)$ with the indicated compact support. By interior elliptic regularity and duality, $f$ belongs to the spectral Sobolev space of order~$-k$ for~$\sqrt{-\Delta_N}$ as well. To define the traces, choose an integer~$L$ with~$2L-k\ge2$ and write
\begin{align*}
 \cos(s\sqrt{-\Delta_N})f
 &=(1-\partial_s^2)^L\cos(s\sqrt{-\Delta_N})(1-\Delta_N)^{-L}f\,,\\
 \cos(s\sqrt{-\Delta_{\R^3}})f
 &=(1-\partial_s^2)^L\cos(s\sqrt{-\Delta_{\R^3}})(1-\Delta_{\R^3})^{-L}f\,.
\end{align*}
Before time differentiation both fields on the right are locally in~$H^2$ in space up to the boundary. We take their Dirichlet and normal traces and then differentiate in~$s$ in the sense of distributions. Approximation by smooth data supported in~$\{x>x_*\}$ gives the same vanishing interval.

Let~$g=w|_{\partial\Omega}$ and let~$E_+$ be the forward Dirichlet Poisson parametrix. At tangency the second derivative of~$x$ along a straight ray is strictly positive by the curvature assumption, so the contact is diffractive. Applied to~$w$ with its own Dirichlet trace, Proposition~7.3.2 of Melrose and Taylor~\cite{meta87} gives~$w=E_+g$ modulo a smooth function. We may cut off~$g$ after the time interval under consideration by causality. These time cutoffs are equal to one on a larger contact interval and are kept outside the fixed-frequency calculation. We use the representation on a smaller spatial and conic chart. Indeed, by~\eqref{common:ray-length}, the segment from the boundary to an endpoint of height at most~$2\rho$ has length~$O(\sqrt{\rho})$. Its point of contact stays in the enlarged chart. No outgoing ray meets the boundary again, by strict convexity and the supporting plane at contact. Thus the forward propagation property~\cite[(7.4.1)]{meta87} excludes contributions from the other boundary directions on the smaller chart.

Let~$\mathcal N_+$ map a Dirichlet trace~$g$ to~$\partial_\nu(E_+g)|_{\partial\Omega}$. Since the Neumann cosine has zero normal derivative, taking the normal trace of~$w=E_+g$ gives
\begin{equation*}
 \mathcal N_+g=-\left.\partial_\nu\bigl(\cos(s\sqrt{-\Delta_{\R^3}})f\bigr)\right|_{\partial\Omega}
 \pmod{C^\infty}\,.
\end{equation*}
By the microlocal inverse in~\cite[Proposition~8.1.12 and (8.1.16)]{meta87}, we have on this chart, for~$s$ near~$T_0$,
\begin{equation*}
 w(s)=-E_+\mathcal N_+^{-1}
 \left(\left.\partial_\nu\bigl(\cos(s\sqrt{-\Delta_{\R^3}})f\bigr)\right|_{\partial\Omega}\right)
 \pmod{C^\infty}\,.
\end{equation*}
In particular the correction is determined by the free incident field. The initial data have already been imposed by the choice of the forward solution.

On the branch~$e^{-is\tau}$, $\tau>0$, twice the free cosine has the incident operator~$K$ of order~$1/6$ in the conjugated representation of~\cite[pp.~146-148]{ss}. As in Section~\ref{secglancing}, we take $K$ before the time translation by~$T_0$. We use the measure~$d\lambda=\tau^2\,d\tau\,d\xi$ and the coefficient~$\widehat{Kf}(\lambda)$. In the fixed-frequency normalization of~\eqref{opT}, this gives~$\widehat F(\xi)=\tau^{5/6}\widehat{Kf}(\lambda)$ since~$7/6+5/6=2$. This scalar factor is common to the incident and outgoing coefficients and cancels in the normal equation of Lemma~\ref{neumann:airy-lemma}, since~$\mathcal P$ acts at fixed~$\tau$. In the model variables we solve for~$A_-'\widehat F_{\rm out}$ and obtain~\eqref{neumann:coefficient}. Thus the same~$K$ gives the incident coefficient for the Neumann field. We keep the factor~$1/A_-'$ at the outgoing parameter paired with the Airy functions at that same parameter, also in the error terms.

We justify the smooth kernel remainder before composing. Choose~$T_0$ in the local chart of~\cite[p.~146]{ss} and restrict the glancing chart to~$|\zeta_0|\le\epsilon x_*$, with~$2\epsilon<\inf m$ for the function~$m$ in~\eqref{near:eik}. At the initial point, $-\zeta(Z,\xi)=x(Z)m(Z,\xi)-\zeta_0\ge x_*\inf m/2$. Thus the incoming phase on the compact interior chart is smooth. Each derivative in~$Z$ of its exponential introduces at most one factor~$\tau$. The amplitude of order~$1/6$ in~\cite[p.~146]{ss} and duality give~$|\widehat{Kf}(\lambda)|\le C_k\tau^{k+1/6}\|f\|_{H^{-k}(\R^3)}$ for~$\tau\ge1$. With at most~$j$ derivatives in time and at the endpoint, the paired factors are bounded by~$C_j\tau^{b_j}$ for some fixed~$b_j$, by the Airy bounds following~\eqref{neumann:profile}. By Cauchy-Schwarz on the compact~$\xi$ support, the inverse remainder in Lemma~\ref{neumann:airy-lemma} after~$n$ terms contributes at most
\begin{equation*}
 C_{k,j,n}\tau^{2+k+1/6+b_j-2n/3}\|f\|_{H^{-k}(\R^3)}\,d\tau\,,
\end{equation*}
where~$\tau^2$ comes from~$d\lambda$. We take~$n$ large enough for integrability. This also shows distributional continuity of the representation, since the finite terms have polynomial growth and testing in time gives rapid decay. After localization in space, time and direction, the smooth error above is a continuous map from~$H^{-k}$ on fixed compact supports to~$C^j$ by the closed graph theorem. For~$k>j+3/2$, the map~$Z\mapsto\delta_Z$ is~$C^j$ into~$H^{-k}(\R^3)$ by Fourier inversion. Hence the error kernel is jointly smooth in~$Z$, the endpoint and~$s$.

Since~$\chi$ is supported in~$(0,\infty)$, the multiplier~$\chi(ih\partial_s)$ selects the branch~$e^{-is\tau}$ with~$\tau>0$. Thus
\begin{equation*}
 2\chi(ih\partial_s)\cos(s\sqrt{-\Delta_N})
 =\chi(h\sqrt{-\Delta_N})e^{-is\sqrt{-\Delta_N}}\,.
\end{equation*}
The same identity holds for~$\widetilde\chi$. The time localization in the proof of Lemma~\ref{near:glancing-reduction} makes the smooth errors~$O(h^\infty)$ on the smaller interval. The spatial operators in~\eqref{neumann:coefficient} preserve~$\tau$ since their symbols and cutoffs are independent of time. Integrating the two incident factors over~$Z$ against~$\psi_j^2\,dZ$, including the phase~$e^{iT_0(\tau'-\tau)}$, therefore gives the same coefficient~$\tau^{1/3}q(\lambda,\lambda')$ as in~\eqref{near:product}. We apply the additional operators in~\eqref{neumann:coefficient} at the two endpoints, with conjugation at~$Q_0$. Only~$q$ relates distinct temporal frequencies. We subtract the free contribution formed with the same incident operator.}

We first estimate the error when either inverse is expanded through degree $n-1$. At an endpoint $X$ the outgoing Airy function in a correction term is paired with $1/A_-'(\tau^{2/3}\zeta_0)$ at the same parameter. The resulting quotient and the corresponding quotient with $\tau^{-1/3}A_-'(\tau^{2/3}\zeta(X,\xi))$ in the numerator are bounded. For positive arguments this follows from $\zeta(X,\xi)\le\zeta_0$. For negative arguments we also use $\tau^{-1/3}(1+\tau^{2/3}|\zeta(X,\xi)|)^{1/4}\le C$ on the chart. The reciprocal at the incoming parameter is bounded separately. Since $\tau\sim h^{-1}$ and $d\lambda=\tau^2\,d\tau\,d\xi$, the support has volume $O(h^{-3})$. At a fixed endpoint these bounded factors have $L^2(d\lambda)$ norm at most $Ch^{-3/2}$. The integrals in $\lambda$ and in $\lambda'$ of the absolute value of the localized kernel $\tau^{1/3}q(\lambda,\lambda')$ are at most $Ch^{-1/3}$, by its rapid decrease in $\lambda'-\lambda$. The preceding weighted Cauchy-Schwarz argument gives the same bound for its $L^2$ operator norm. A term with at least one inverse remainder is therefore $O_n(h^{2n/3-10/3})$. Given $N$, we choose $n$ sufficiently large to bound it by $C_N h^N$ uniformly at both endpoints.

In each of the finitely many remaining terms, $\mathcal P$ preserves temporal frequency and its kernel decreases rapidly in the difference of the two spatial Fourier parameters. We may restrict this difference at each occurrence, as well as $\lambda'-\lambda$ in $q$, to magnitude at most $\tau^{1/8}$. The complementary contributions are $O(h^N)$ for every $N$ by the bounds just proved, keeping the outgoing factor with the reciprocal at its own parameter. On the retained supports, a change in a homogeneous parameter by a difference of magnitude at most $\tau^{1/8}$ changes its rescaled boundary Airy argument by $O(\tau^{-5/24})$, as in Section~\ref{sec:near-boundary}.

In the transition region of~\eqref{common:transition-weight}, the
principal quotient $\Ai'/A_-'$ has the same exponential decay as
$\Ai/A_-$. In a correction term the reciprocal of~$A_-'$ at the outgoing parameter compensates for the growth of the outgoing Airy function. The reciprocal at the incoming parameter then gives exponential decay on the shadow side.
Every term in the difference with the free contribution contains
one of these factors. Here $v=-h^{-2/3}\zeta_0$ as in Section~\ref{common:transition}. At height $x\gg h^{2/3}\langle v\rangle$ we extract
the Airy action, leaving the weight $(1+x/h^{2/3})^{-1/4}$, also for
$\tau^{-1/3}A_-'$, since the extra factor is $O(\sqrt{x})$.
At smaller heights we keep the factors in Airy form, without asymptotic expansion.
With each growing factor paired with its own reciprocal, all required derivatives
grow at most polynomially in~$\langle v\rangle$. Differentiation in $v$, $\eta$ and
$\tau\partial_\tau$ at fixed Fourier differences preserves these estimates.
{ As in Lemma~\ref{near:airy-transition}, we include~$\tau^{1/3}h^{2/3}$ in the amplitude and obtain~\eqref{common:transition-weight} with~$\chi(h\tau)\tau^2\,d\tau\,dv\,d\eta$ factored out.}

On~$\zeta_0\le-h^{2/3}$, the phase computation below shows that every term of~\eqref{neumann:coefficient} gives the same outgoing action on the reflected branch once the Fourier shifts are included in the amplitude. In the first term, the connection formula cancels the outgoing component of the free wave in~\eqref{neumann:profile}. The reflected quotient~$A_+'/A_-'$ replaces~$A_+/A_-$ in the calculation leading to~\eqref{common:actions}, with the same phase and the same differentiated amplitude bounds. Thus Sections~\ref{common:normal-actions} and~\ref{common:normal-curvature} give the required estimate for the product of the two principal Airy amplitudes after subtracting the free contribution.

In every other term at least one endpoint contains $\mathcal P$ and two reciprocals of $A_-'$. On the oscillatory side each reciprocal has size $O((\tau^{2/3}|\zeta_0|)^{-1/4})$. With $\mathcal P$ the gain over the endpoint weight of Section~\ref{common:normal-actions} is therefore $O(\tau^{-1}|\zeta_0|^{-1/2})$. The two reciprocals each contribute the action $-2|\zeta_0|^{3/2}/3$, up to the change of parameters at fixed Fourier differences. Their sum gives precisely the phase shift at reflection. We include the exponential of the change in the amplitude as in Section~\ref{common:normal-actions}. The angular and $\tau\partial_\tau$ derivatives preserve the extra gain after the Fourier differences have been integrated. Angular derivatives of $\zeta(X,\xi)$ are $O(x)$ at height $x$, and the changes in normalized parameters are $O(|\lambda'-\lambda|/\tau)$ as in~\eqref{common:shifts}, with the same estimate at each intermediate factor. These changes are~$O(\tau^{-7/8})$, hence~$O(|\zeta_0|)$. The rapid decrease of the Fourier kernels absorbs the resulting polynomial factors in the differences.

Recall that $\ell=|y-y_0|$ is the separation in boundary coordinates between the points of the boundary closest to $Q$ and $Q_0$. Since $W(|\zeta_0|)\le |\zeta_0|^{-1/2}$, the integral of the improved amplitude in $|\zeta_0|$ is bounded by $C\tau^{-1}(1+\log\tau)$. If $\ell\gtrsim|t|$, the angular estimate of Section~\ref{common:normal-actions} gives in addition $\min\{1,(\tau\ell)^{-1/2}\}$. The product is at most $C/(\tau|t|)$, since $|t|\le t_*$ and $(1+\log\tau)/\sqrt{\tau}$ is bounded. If $\ell\ll|t|$, every term under consideration pairs two branches of the total Neumann field. At equal parameters the common boundary phase cancels as in~\eqref{common:actions}. The spatial phase is then bounded by $|t|/2$ by Section~\ref{common:normal-actions}. One integration by parts in $\tau$ gives the required bound, since $\tau^{-1}(1+\log\tau)$ is bounded also as a majorant for the differentiated amplitude with $\tau\partial_\tau$. Restoring $\chi(h\tau)\tau^2\,d\tau$ gives $Ch^{-2}/|t|$ in both cases. In the transition region the estimate already follows from the proof in Section~\ref{common:transition} with~\eqref{common:transition-weight}. This completes the estimate in the remaining time interval.
\end{proof}

To prove the high-frequency estimate in Theorem~\ref{thm:neumann}, we assume $r\le a$ by symmetry. We take $\rho$ from Proposition~\ref{neumann:close-estimate} and choose {$0<c_{\mathrm{obs}}<\rho/4$} from Proposition~\ref{neumann:mixed-estimate} with $c_0=\rho$. For $r\ge c_{\mathrm{obs}}$ we use Proposition~\ref{neumann:far-estimate} with $c_0=c_{\mathrm{obs}}$. For $r<c_{\mathrm{obs}}$ we use the mixed estimate if $a\ge\rho$ and the estimate for two points close to the boundary if $a<\rho$. The time reductions above cover the remaining times. We take the smallest of the three admissible values of $h_0$.
At bounded frequencies we use Stone's formula, as in~\cite[\S4.5]{ivan}. One integration by parts in $\tau$ requires the following bounds.

\begin{lemma}[The Green function at bounded frequencies]\label{neumann:low-estimate}
For every $T>0$ there exists $C_T>0$ such that, for $0\le\tau\le T$ and all $Q,Q_0\in\Omega$,
\begin{equation*}
 \bigl|\operatorname{Im}G_N(Q,Q_0;\tau)\bigr|\le C_T\tau,
 \qquad
 \bigl|\partial_\tau\operatorname{Im}G_N(Q,Q_0;\tau)\bigr|\le C_T\,.
\end{equation*}
The bounds include the diagonal and also hold for $G_D$.
\end{lemma}

\begin{proof}
For a smooth obstacle with connected exterior in dimension three, the outgoing Dirichlet and Neumann resolvents have no real poles. For~$\tau>0$ use uniqueness~\cite[Theorem~3.13]{ColKre83} and~\cite[Theorem~4.18]{dyatlovzworski}, for~$\tau<0$ use conjugation, and at zero use~\cite[Theorem~4.19]{dyatlovzworski}. In particular the constant harmonic function for the Neumann problem does not give a pole at zero. A zero-frequency outgoing state in dimension three must decay at infinity. We give the argument for the Neumann condition and indicate the Dirichlet data at the two steps involving the boundary. On any fixed bounded interval of real frequencies, the outgoing resolvent and its first frequency derivative therefore map $L^2$ data supported in a fixed ball to $H^2$ on every fixed bounded set up to the boundary, with uniform bounds. For real $\tau$, the incoming kernel is the complex conjugate of the outgoing kernel and equals its continuation at $-\tau$. The two agree at zero. It therefore suffices to bound the frequency derivative of their difference.

When both points lie in a fixed ball, the Dirac sources cancel in the difference of the outgoing and incoming Green functions. This difference satisfies the homogeneous Helmholtz equation with Neumann boundary condition in each variable. Its frequency derivative satisfies the same boundary condition, with right-hand side equal to $2\tau$ times the difference for the operator $-\Delta-\tau^2$. In the Dirichlet case these two differences have zero boundary values. By $H^2\subset L^\infty$ in dimension three, evaluation at $Q$ of the resolvent difference, or of its derivative, is a bounded functional on $L^2$ data supported in a slightly larger ball. Thus its kernel at fixed $Q$ is bounded in $L^2$ in $Q_0$. The local elliptic estimate in $Q_0$ with the corresponding homogeneous boundary condition and a second Sobolev embedding give a uniform pointwise bound on the derivative, including on the diagonal.

If one point lies outside a sufficiently large ball, we may take it to be $Q_0$ by symmetry. The correction $G_N-G_0$ has Neumann datum $-\partial_\nu G_0$ on $\partial\Omega$. For the Dirichlet problem the corresponding datum is $-G_0$. Both data and their first frequency derivatives are bounded in each fixed boundary Sobolev norm, uniformly for $Q_0$ outside that ball. Indeed $\partial_\tau G_0=i e^{i\tau |P-Q_0|}/(4\pi)$. In a fixed neighbourhood of the boundary, the spatial derivatives of $|P-Q_0|$ of every positive order are uniformly bounded for $Q_0$ outside the chosen ball. Lifting the datum in a fixed neighbourhood of the boundary and applying the resolvent to the error gives local $H^2$ bounds for the correction and its frequency derivative. To extend these bounds to large $Q$, we multiply the correction by a smooth cutoff that vanishes near the obstacle and is one outside a fixed ball. The resulting equation in $\mathbb R^3$ has forcing supported where the cutoff varies. This forcing and its frequency derivative have bounded $L^1$ norm by the local $H^2$ estimates and their fixed compact support. When $Q$ is at distance at least one from this support, the free resolvent kernel and its first frequency derivative are uniformly bounded there. Differentiating the free representation once therefore bounds the derivative of the correction, uniformly also in $Q_0$. The remaining bounded region of $Q$ is covered by the local estimate for the correction. For the free contribution, $\partial_\tau\operatorname{Im}G_0=\cos(\tau|Q-Q_0|)/(4\pi)$ extends to the diagonal. Integration from zero gives the first bound of the lemma.
\end{proof}

To conclude the proof of Theorem~\ref{thm:neumann}, we apply Stone's formula and Lemma~\ref{neumann:low-estimate}. The spectral density of $\sqrt{-\Delta_N}$ is $(2/\pi)\tau\operatorname{Im}G_N$. For a fixed smooth cutoff $\widetilde\chi$ supported in a compact subinterval of $(0,\infty)$, the density multiplied by $\widetilde\chi(2^j\tau)$ is $O(2^{-2j})$ and its first derivative is $O(2^{-j})$ on an interval of length $O(2^{-j})$. Direct integration and one integration by parts give, for $j\ge0$,
\begin{equation*}
 \bigl\|\widetilde\chi(2^j\sqrt{-\Delta_N})e^{\pm it\sqrt{-\Delta_N}}
 \bigr\|_{L^1(\Omega)\to L^\infty(\Omega)}
 \le C2^{-3j}\min\left\{1,\frac{2^j}{|t|}\right\}\,.
\end{equation*}
For a general fixed $\chi_0\in C_c^\infty([0,\infty))$, the density $(2/\pi)\chi_0(\tau)\tau\operatorname{Im}G_N(Q,Q_0;\tau)$ vanishes at zero. Its $L^1$ norm and that of its first derivative on $[0,\infty)$ are uniformly bounded. Absolute integration for $|t|\le1$ and one integration by parts for $|t|>1$ give $C(1+|t|)^{-1}$, with zero boundary terms. The same argument applies to $G_D$ and to any fixed compact frequency interval between zero and the high-frequency regime.

{
\begin{proof}[Proof of Corollary~\ref{rmq:neumann-strichartz}]
We first take~$f\in L^2(\Omega)$ with spectral support for~$\sqrt{-\Delta_N}$ in the union of finitely many open dyadic intervals, at positive distance from their endpoints. For~$\lambda=2^j$ let
\begin{equation*}
 f_j=\mathbf{1}_{(\lambda,2\lambda)}(\sqrt{-\Delta_N})f\,,
 \qquad u_j(t)=e^{it\sqrt{-\Delta_N}}f_j\,.
\end{equation*}
Take a real~$\varphi\in C_c^\infty((0,\infty))$ equal to one on~$[1,2]$. Applying the high-frequency estimate and the dyadic bound just proved to~$\varphi^2$, and using the fixed-cutoff estimate on the finitely many intermediate bands, gives
\begin{equation*}
 \bigl\|\varphi^2(\lambda^{-1}\sqrt{-\Delta_N})e^{i(t-s)\sqrt{-\Delta_N}}\bigr\|_{L^1(\Omega)\to L^\infty(\Omega)}
 \lesssim \lambda^3(1+\lambda|t-s|)^{-1}\,.
\end{equation*}
Set~$T=\lambda t$ and~$S=\lambda s$. The operators~$\lambda^{-3/2}\varphi(\lambda^{-1}\sqrt{-\Delta_N})e^{i(T/\lambda)\sqrt{-\Delta_N}}$ are uniformly bounded from~$L^2(dQ)$ to~$L^2(\lambda^3\,dQ)$. Relative to~$\lambda^3\,dQ$, the kernel of the product at~$T$ with the adjoint at~$S$ is~$\lambda^{-3}$ times the kernel above, hence bounded by~$C(1+|T-S|)^{-1}$. Applying Keel and Tao~\cite[Theorem~1.2]{keta98} and returning to~$t$ and~$dQ$ gives
\begin{equation*}
 \|u_j\|_{L^p_tL^q(\Omega)}
 \lesssim \lambda^{3/2-1/p-3/q}\|f_j\|_{L^2(\Omega)}\,.
\end{equation*}

Let~$J$ be the finite set of indices for which~$f_j\ne0$. With the Fourier convention~$e^{-2\pi it\xi}$, the time Fourier support of~$u_j(2\pi t)$ lies in~$(2^j,2^{j+1})$. Thus the time Fourier projection of~$\sum_{k\in J}u_k(2\pi t)$ onto this interval is precisely~$u_j(2\pi t)$. For~$1<p,q<\infty$ the Littlewood-Paley inequality in time applies to functions with values in~$L^q(\Omega)$, by~\cite[p.~13 and Theorem~3.1]{Hyt07}. Its lower bound controls the norm of the sum by the average of the norms obtained by changing the signs of its dyadic pieces. Returning to the original time variable, we obtain
\begin{align*}
 \Big\|\sum_{j\in J} u_j\Big\|_{L^p_tL^q(\Omega)}
 &\lesssim 2^{-|J|}\sum_{\varepsilon\in\{-1,1\}^J}
 \Big\|\sum_{j\in J}\varepsilon_j u_j\Big\|_{L^p_tL^q(\Omega)}\\
 &\lesssim \Big\|\Big(\sum_{j\in J}|u_j|^2\Big)^{1/2}\Big\|_{L^p_tL^q(\Omega)}
 \le \Big(\sum_{j\in J}\|u_j\|_{L^p_tL^q(\Omega)}^2\Big)^{1/2}\,.
\end{align*}
To estimate the average over the~$2^{|J|}$ choices of signs, we bound it by the power mean of order~$\max(p,q)$, move that mean inside both norms by Minkowski's inequality and apply Khintchine's inequality pointwise. The last inequality uses~$p,q\ge2$. The dyadic bound and spectral orthogonality now give
\begin{equation*}
 \bigl\|e^{it\sqrt{-\Delta_N}}f\bigr\|_{L^p_tL^q(\Omega)}
 \lesssim \bigl\|(-\Delta_N)^{3/4-1/(2p)-3/(2q)}f\bigr\|_{L^2(\Omega)}\,.
\end{equation*}
By Stone's formula and Lemma~\ref{neumann:low-estimate}, the positive dyadic endpoints carry no spectral mass. At zero the energy identity forces an eigenfunction to be constant, hence zero in~$L^2(\Omega)$. We can therefore approximate the data in the norm on the right by truncating to finitely many bands and then removing shrinking neighbourhoods of their endpoints. The estimate extends by density to the homogeneous completion. Time reversal gives the other sign.
\end{proof}}

\appendix
\section[The normal derivative for a point source]{Proof of Proposition~\ref{propformdnu}}\label{far:trace-review}

We compute the normal derivative of the outgoing Dirichlet Green function $G_D(Q,Q_0;\tau)$ at $Q=P\in\partial\Omega$, for $a\ge c_0$. With the Fourier convention of Section~\ref{secfar}, the time Fourier transform of the Dirichlet sine kernel extended by zero to $t<0$ is $\overline{G_D(Q,Q_0;\tau)}$ for $\tau>0$. The sine kernel vanishes at $t=0$, so the time derivative of its extension is $u_+$. Hence~\eqref{far:trace-exact} gives
\begin{equation*}
 a_{Q_0}(\tau,P)
 =i\,\frac{|P-Q_0|}{\tau}\,\overline{ e^{-i\tau|P-Q_0|}
         \partial_\nu G_D(P,Q_0;\tau)}\,.
\end{equation*}
Near the apparent contour we differentiate the Airy representation of Section~\ref{secclose}. We then estimate the resulting integral on the illuminated side and in the shadow. All estimates below are uniform for $a\ge c_0$.

\subsection{The normal derivative near the apparent contour}

We fix $M\in\mathcal C_{Q_0}$ and write $P=\gamma_M(s)$ and $L=|M-Q_0|$ as in Section~\ref{secclose}. Recall that $\nu_P=-\vec n_P$ points into~$\Omega$. The incident wave is given by~\eqref{opT}, with coefficient $\widehat F$ determined by~\eqref{geom:recovered-F}. Lemma~\ref{secclose:dirichlet-airy} gives the wave~\eqref{outgowave} which enforces the Dirichlet condition. We use the normalization in~\eqref{opT}. The two phases are~$\theta\pm 2(-\zeta)^{3/2}/3$ for~$\zeta\le0$, as in the formula following~(3.11) in~\cite[p.~560]{zw90}. For the construction to arbitrary order, see~\cite[\S3, (3.5)-(3.9), Lemma~3.1 and Theorem~3.1]{zw90} and~\cite[Appendix, pp.~143-146]{ss}.

\begin{lemma}[The integral for the normal derivative]\label{far:reduced-normal-trace}
For $P=\gamma_M(s)$ near $M$, the normal derivative of the local
outgoing Green function, divided by $\tau e^{i\tau|P-Q_0|}/|P-Q_0|$,
has the form
\begin{equation}\label{far:airy-trace}
{\color{correctionverte}
 \tau^{1/3}\int e^{i\tau(G(P,\zeta_0)-|P-Q_0|)}
 \frac{a_{\rm tr}(P,\zeta_0,\tau)}{A_-(\tau^{2/3}\zeta_0)}
 \,d\zeta_0 + O_N(\tau^{-N})\,.
}
\end{equation}
For all nonnegative integers $j,k,N$, the derivative
$\partial_M^j\partial_s^k$ of the remainder is bounded by
$C_{j,k,N}\tau^{-N}$. Here $\partial_M$ denotes differentiation
with respect to arclength along $\mathcal C_{Q_0}$ at fixed $s$,
and $\partial_s$ is taken at fixed $M$.

For fixed $P$ and $\zeta_0$, $G(P,\zeta_0)$ is the critical value
in $(Z,\eta)$ of the phase $\theta(P,\xi)-\varphi(Z,\xi)+|Z-Q_0|$,
with $\xi=(\zeta_0,\eta)$. The amplitude $a_{\rm tr}$ is a classical
symbol of order zero in $\tau$, supported in a fixed small interval
about $\zeta_0=0$. Its derivatives in $M,s,\zeta_0$ satisfy the
same symbol bounds. All estimates are uniform for $a\ge c_0$.
\end{lemma}

\begin{proof}
We differentiate the sum of~\eqref{opT} and~\eqref{outgowave} at the boundary. Since $\zeta=\zeta_0$ and $a_1=0$ there, the terms obtained by differentiating $e^{i\tau\theta}$ or $a_0$ vanish. The other terms contain the same factor
\begin{equation*}
 \Ai'(\tau^{2/3}\zeta_0)
 -\Ai(\tau^{2/3}\zeta_0)\frac{A_-'(\tau^{2/3}\zeta_0)}{A_-(\tau^{2/3}\zeta_0)}\,.
\end{equation*}
The Wronskian of $\Ai$ and $A_-$ is constant. The normal derivative is therefore a constant multiple of
\begin{equation*}
 \tau^{7/6+2/3}\int e^{i\tau\theta(P,\xi)}
 \frac{a_0\partial_\nu\zeta{\color{correctionverte}+\tau^{-1}\partial_\nu a_1}}
      {A_-(\tau^{2/3}\zeta_0)}\,\widehat F(\xi)\,d\xi\,.
\end{equation*}
The term in $\partial_\nu a_1$ comes from differentiating the coefficient of $\Ai'$ in~\eqref{opT} and that of $A_-'$ in~\eqref{outgowave}.

We insert~\eqref{geom:recovered-F}. At fixed $P,\zeta_0$ the phase in $(Z,\eta)$ is precisely the phase of~\eqref{eq:correction} at $Q=P$. By Lemma~\ref{secclose:three-variables}, its critical point is nondegenerate, uniformly for $a\ge c_0$. Stationary phase in these three variables gives $G(P,\zeta_0)$ and the factor $\tau^{-3/2}$. The denominator $A_-(\tau^{2/3}\zeta_0)$ is independent of these variables and its reciprocal is $O((1+\tau^{2/3}|\zeta_0|)^{1/4})$. We keep the incoming disk fixed as $P$ varies on this chart. The expansion therefore holds to arbitrary order after any fixed number of derivatives in the two boundary coordinates. The coefficient in~\eqref{geom:recovered-F} contributes $\tau/L$. After dividing by $\tau e^{i\tau|P-Q_0|}/|P-Q_0|$, the power of $\tau$ is $7/6+2/3+1-3/2-1=1/3$. The bounded factor $|P-Q_0|/L$ and the constant from the Wronskian are included in $a_{\rm tr}$.
\end{proof}

\begin{lemma}[The phase at the apparent contour]\label{far:phase-at-contour}
For $P=\gamma_M(s)$ near the apparent contour, there is a smooth $c(M)$, bounded above and below by positive constants, such that
\begin{equation*}
 \partial_{\zeta_0}G(P,0)=c(M)s+O(s^2),\qquad
 G(P,0)-|P-Q_0|=O(s^3)\,.
\end{equation*}
The Taylor estimates are uniform in $M$ and in $Q_0$ for $a\ge c_0$.
\end{lemma}

\begin{proof}
On the illuminated side, $s<0$, the incident ray reaches $P$ with direction $\omega(P,Q_0)$. For the incoming phase $\varphi=\theta-2(-\zeta)^{3/2}/3$ of~\eqref{secclose:inbranch}, the normal component at $P$ is $\sqrt{-\zeta_0}\,\partial_\nu\zeta$, since $\partial_\nu\theta=0$ there by~\eqref{secclose:eik}. For $P$ on the illuminated side, we choose $(\zeta_0,\eta)$ so that
the incoming phase at $P$ has spatial gradient $\omega(P,Q_0)$,
the direction of the ray from $Q_0$ to $P$. We denote the value of
$\zeta_0$ determined in this way by $\zeta_{0,*}(P)$. To determine it, we equate the components of $\nabla\varphi$ and $\omega(P,Q_0)$ along $\vec n_M$ and $\vec b_M$. At $M$, differentiation in the signed square root of $-\zeta_0$ gives a nonzero normal component, and differentiation in $\eta$ gives a nonzero multiple of $\vec b_M$, as in Lemma~\ref{secclose:geometry-lemma}. The implicit function theorem gives a smooth signed square root and a smooth angle near $M$. The component along $\vec t_M$ is then determined by unit length and its sign. By the proof of Lemma~\ref{lem:contour-coordinates}, $\omega(P,Q_0)\cdot\nu_P=\rho_M s+O(s^2)$. In particular,
\begin{equation*}
 \sqrt{-\zeta_{0,*}(P)}\,\partial_\nu\zeta
   =\rho_M s+O(s^2),\qquad
 \sqrt{-\zeta_{0,*}(P)}\sim -s \quad(s<0)\,.
\end{equation*}
The incident ray meets the incoming section at the critical point in $Z$. Along the ray, $\nabla\varphi\cdot\nabla\partial_\xi\varphi=0$ by differentiation of $|\nabla\varphi|^2=1$. Hence the parameter derivatives of $\varphi$ agree at $Z$ and $P$. This gives stationarity in $\eta$ and in $\zeta_0$ for the phase with the incoming Airy action included. Since $\varphi$ increases by the length $|P-Z|$ along the ray and $|Z-Q_0|+|P-Z|=|P-Q_0|$, we obtain
\begin{equation}\label{far:airy-matching}
{\color{correctionverte}
 \partial_{\zeta_0}G(P,\zeta_{0,*})=-\sqrt{-\zeta_{0,*}},\qquad
 G(P,\zeta_{0,*})-\tfrac23(-\zeta_{0,*})^{3/2}=|P-Q_0|\quad(s<0)\,.
}
\end{equation}
Let $\eta_M$ be the angle of the tangent ray at $M$. The normal component identity gives $\sqrt{-\zeta_{0,*}}=-c(M)s+O(s^2)$ with $c(M)=\rho_M/[-\partial_\nu\zeta(M,0,\eta_M)]>0$. Since $\zeta_{0,*}=O(s^2)$, Taylor's formula and the first identity in~\eqref{far:airy-matching} give $\partial_{\zeta_0}G(P,0)=c(M)s+O(s^2)$. In the second identity, both $(-\zeta_{0,*})^{3/2}$ and $G(P,0)-G(P,\zeta_{0,*})$ are $O(s^3)$. This proves the claimed estimates for $s<0$. Both functions in the statement are smooth in $(M,s)$ across $s=0$, so their Taylor coefficients give the same estimates for $s>0$. The remainders divided by $s^2$ and $s^3$, respectively, extend smoothly to $s=0$, with uniform bounds for all fixed derivatives in~$M,s$.
\end{proof}

\subsection{Estimates of the reduced integral}

\begin{lemma}[Bounds on the two sides of the contour]\label{far:reduced-integral-bounds}
The integral~\eqref{far:airy-trace} satisfies the illuminated and shadow estimates in~\eqref{boundsforaQ0}, including all the indicated derivatives in $M$ and $s$. On each fixed illuminated region in the chart separated from the contour, it is a classical symbol of order zero in $\tau$.
\end{lemma}

\begin{proof}
We use $z_0=-\tau^{2/3}\zeta_0$ as in Section~\ref{secclose}, and $l=\tau^{1/3}s$ as in~\eqref{boundsforaQ0l}. The change from $\zeta_0$ to $z_0$ gives the factor $\tau^{-1/3}$ in front of the integral. The reciprocal of $A_-(-z_0)$ is smooth on the real axis. For $z_0\le-1$ it decreases exponentially, with all its derivatives up to polynomial factors. For $z_0\ge1$ it is $e^{-2iz_0^{3/2}/3}$ times a symbol of order $1/4$ in $z_0$. These facts follow from $2e^{-i\pi/3}A_-(-z_0)=\Ai(-z_0)-i\Bi(-z_0)$, the Wronskian of $\Ai,\Bi$, and the differentiated Airy expansions~\cite[\S\S9.2, 9.7]{dlmf}.

\smallskip\noindent\emph{The range $|l|\le1$.}
For $z_0\ge1$, the derivative in $z_0$ of the full phase, including the exponential in the reciprocal of $A_-$, is
\begin{equation*}
 -\tau^{1/3}\partial_{\zeta_0}G(P,-\tau^{-2/3}z_0)-\sqrt{z_0}\,.
\end{equation*}
Lemma~\ref{far:phase-at-contour} and smoothness in $\zeta_0$ give $\partial_{\zeta_0}G(P,\zeta_0)=O(|s|+|\zeta_0|)$. Since $\tau^{1/3}|s|\le1$ and $\tau^{1/3}|\zeta_0|=\sqrt{z_0}\sqrt{|\zeta_0|}$, the absolute value of this derivative is comparable to $\sqrt{z_0}$ for $z_0$ larger than a fixed constant, on a sufficiently small fixed $\zeta_0$ interval. On $z_0\sim2^m$, after rescaling to an interval of fixed length, the first derivative has absolute value at least $c2^{3m/2}$ and all higher derivatives are $O(2^{3m/2})$. Any fixed number of $\partial_M$ and $\tau^{-1/3}\partial_s$ derivatives introduces at most a polynomial in $1+|z_0|$, by the same Taylor estimates. Repeated integration by parts gives a summable bound. For bounded $z_0$ and for $z_0\le-1$ we integrate absolutely. Restoring $\tau^{-1/3}$ gives $C_{j,k}\tau^{(k-1)/3}$ after $j$ derivatives in $M$ and $k$ in $s$. This argument also holds for $|l|$ bounded by any fixed constant.

\smallskip\noindent\emph{The range $|l|\ge1$.}
We may assume $|l|$ is large. For bounded $z_0$, the derivative in $z_0$ of $\tau G(P,-\tau^{-2/3}z_0)$ has absolute value at least $c|l|$. On a positive interval $z_0\sim2^m$ we include the Airy exponential in the phase. If $1\lesssim2^m\le c|l|^2$, the rescaled derivative has absolute value at least $c'|l|2^m$. If $2^m\ge C|l|^2$, the lower bound is $c'2^{3m/2}$. These bounds follow from $\partial_{\zeta_0}G(P,0)=c(M)s+O(s^2)$ and $\partial_{\zeta_0}G(P,\zeta_0)-\partial_{\zeta_0}G(P,0)=O(|\zeta_0|)$, by taking $c$ small and $C$ large. The higher rescaled derivatives satisfy the corresponding upper bounds.

For $z_0<0$ and $|z_0|\le c|l|^2$, the derivative in $z_0$ of $\tau G$ has absolute value at least $c'|l|$. We integrate by parts there and use exponential decay for $z_0<-c|l|^2$. We use smooth cutoffs throughout, treating both signs of $z_0$ together near zero. The estimate
\begin{equation*}
 G(P,\zeta_0)-|P-Q_0|=O\bigl(|s|^3+|s\zeta_0|+\zeta_0^2\bigr)
\end{equation*}
also holds after $\partial_M$ and $s\partial_s$ derivatives. Thus fixed numbers of these derivatives on the integrand introduce at most a polynomial in $|l|+|z_0|$. Repeated integration by parts with the preceding lower bounds, followed by summation in $m$, bounds all these contributions by $C_N\tau^{-1/3}|l|^{-N}$ for every $N$.

There remains $z_0\sim |l|^2$. We set $-\zeta_0=s^2\sigma$, so $\sigma$ stays in a fixed compact subinterval of $(0,\infty)$. After division by $\tau|s|^3$, the phase is smooth with bounded derivatives on each side of $s=0$. Its derivative in $\sigma$ is
\begin{equation*}
 -\frac{\partial_{\zeta_0}G(P,-s^2\sigma)}{|s|}-\sqrt{\sigma}\,.
\end{equation*}
On the shadow side $s>0$ the first term is $-c(M)+O(s)$. Integration by parts in $\sigma$ therefore gives arbitrarily many powers of $(\tau|s|^3)^{-1}=|l|^{-3}$. On the illuminated side $s<0$, the second derivative is $-1/(2\sqrt{\sigma})+O(|s|)$. By~\eqref{far:airy-matching}, the critical value of the phase is zero after removal of the incident phase.

The Airy symbol has size $O(|l|^{1/2})$ on this interval, and $dz_0=|l|^2\,d\sigma$ in absolute value. Including $\tau^{-1/3}$, the amplitude in $\sigma$ is therefore bounded by $C|s|(\tau|s|^3)^{1/2}$, also after fixed derivatives in $M$, $s\partial_s$ and $\sigma$. Near the critical point we use a smooth coordinate in which the normalized phase is the negative of a square. Stationary phase gives a factor $(\tau|s|^3)^{-1/2}$, also after fixed $\partial_M$ and $s\partial_s$ derivatives. Each differentiation of the exponential through $\tau|s|^3$ introduces this parameter times the square of the coordinate. The extra square gives one further inverse power of the parameter in stationary phase. Away from the critical point we integrate by parts.

We obtain the bound $C_{j,k}|s|$ after $\partial_M^j(s\partial_s)^k$ on the illuminated side. Since $s^k\partial_s^k$ is a polynomial in $s\partial_s$, ordinary derivatives give $C_{j,k}|s|^{1-k}$. In the shadow the same conversion gives $|s|^{-k}=\tau^{k/3}|l|^{-k}$ in the rapidly decreasing bounds. Together with the estimates for bounded $l$, this proves~\eqref{boundsforaQ0} for the local contribution. On each fixed illuminated region in this chart separated from the contour, stationary phase gives a classical expansion in integer powers of $\tau^{-1}$, since the critical value is zero and the Airy symbol has the expansion in~\cite[\S9.7]{dlmf}.
\end{proof}

\subsection{Assembly of the incident and outgoing fields}\label{far:incident-transport}

We partition the incident spherical wave before it reaches the boundary so that the local constructions agree where the charts overlap.

\begin{lemma}[Partition of the incident wave]\label{far:incident-partition}
Near the boundary, the free spherical wave is the sum of finitely many pieces carried by the chosen rays. Each piece solves the free equation to any prescribed order. After removal of $e^{i\tau|Y-Q_0|}$, its transport coefficients and their fixed spatial derivatives are $O(1/a)$, uniformly for $a\ge c_0$. The number of pieces is uniform as well.
\end{lemma}

\begin{proof}
The sphere centred at $Q_0$ of
radius $a-c_0/2$ is at distance at least $c_0/2$ from $\Theta$. For any point $Y$ at distance
less than $c_0/4$ from $\partial\Omega$, on either side of the boundary, the ray from $Q_0$
meets the sphere before it reaches $Y$. The length of the segment from the sphere to $Y$ is
\[
 |Y-Q_0|-(a-c_0/2)\in[c_0/4,\operatorname{diam}\Theta+3c_0/4].
\]
In particular, the relevant crossing points lie in a fixed compact set even as $a\to\infty$.
Along those segments the distance to $Q_0$ is comparable to $a$.

We take a partition of unity in the incident rays on an open neighbourhood of the rays
reaching the fixed boundary charts. An oriented line is specified by its unit direction and
by its point closest to the fixed origin. These quantities on the relevant rays vary in a
compact set. A line tangent at $M$ has only one point of contact. The compact part of
$\partial\Omega$ outside any chosen neighbourhood of $M$ has positive distance from that line.
Thus for nearby lines both boundary crossings, when present, belong to the same glancing
chart. Finitely many such charts cover the tangent lines. On the complement of slightly
smaller neighbourhoods of the tangent lines, the incidence of every crossing is bounded away
from zero by compactness. We use transverse charts at the entry and exit points on this
complement. Lines separated from the boundary need no boundary correction.
The partition is pulled back to the sphere and then extended constantly along the rays. The
direction and the point closest to the origin have bounded derivatives in the spatial
coordinates on the region under consideration, since its points lie in a fixed compact set
and their distance to $Q_0$ is at least $a/2$. This gives uniform bounds for the differentiated
cutoffs and a uniform bound on the number of pieces.

For the $j$th piece let $b_{j,0}(Y)$ be the cutoff extended along the rays times $1/(4\pi|Y-Q_0|)$.
The identity
\begin{equation*}
 (\Delta_Y+\tau^2)\bigl(e^{i\tau|Y-Q_0|}b(Y)\bigr)
 =e^{i\tau|Y-Q_0|}
 \left(\Delta_Y b+\frac{2i\tau}{|Y-Q_0|}\,
       \omega(Y,Q_0)\cdot\nabla_Y\bigl(|Y-Q_0|b\bigr)\right)
\end{equation*}
determines the higher coefficients. For $k\ge1$ we prescribe $b_{j,k}=0$ on the sphere and set
\begin{equation}\label{far:transport-inc-pieces}
 2i\,\omega(Y,Q_0)\cdot\nabla_Y\bigl(|Y-Q_0|b_{j,k}\bigr)
 =-|Y-Q_0|\Delta_Y b_{j,k-1}.
\end{equation}
We integrate backwards from $Y$ along the ray, with $\ell$ the distance from $Y$. This gives
\begin{equation*}
 b_{j,k}(Y)=\frac{i}{2}\int_0^{|Y-Q_0|-a+c_0/2}
 \left(1-\frac{\ell}{|Y-Q_0|}\right)
 (\Delta b_{j,k-1})\bigl(Y-\ell\,\omega(Y,Q_0)\bigr)\,d\ell\,.
\end{equation*}
The upper limit and all its spatial derivatives are bounded uniformly on the region under consideration. The same holds for the weight and the derivatives of the point along the ray, since $|Y-Q_0|\ge a/2$. Induction gives $|\partial_Y^\alpha b_{j,k}|\le C_{\alpha,k}/a$ for every fixed $\alpha,k$, on the segments from the sphere to this region. Each coefficient remains supported on the rays of its initial cutoff.

On the set where the partition sums to one we have
$\sum_j b_{j,0}=1/(4\pi|Y-Q_0|)$, which is harmonic there. Hence the sum of the right-hand
sides of~\eqref{far:transport-inc-pieces} for $k=1$ vanishes. The initial data of the sum
are zero, so $\sum_j b_{j,1}=0$. Induction gives $\sum_j b_{j,k}=0$ for every $k\ge1$.
For any $N$, the pieces
\[
 e^{i\tau|Y-Q_0|}\sum_{k=0}^{N}\tau^{-k} b_{j,k}(Y)
\]
therefore sum to the free spherical wave on this set. Their equation errors are
$e^{i\tau|Y-Q_0|}\tau^{-N}\Delta_Y b_{j,N}$. By choosing $N$ large we obtain
$O(a^{-1}\tau^{-m})$ for any prescribed $m$, also after any prescribed number
of spatial derivatives.
\end{proof}

For each incident piece in Lemma~\ref{far:incident-partition} we add a wave whose boundary value cancels the trace of that piece to the prescribed order. On a glancing chart we add the outgoing Airy integral~\eqref{outgowave} with the incident coefficient of that piece. At a transverse entry point we add the reflected wave of Lemma~\ref{secclose:transverse-lemma}. At a transverse exit point we subtract the continuation of the incident piece, which is already outgoing there. We denote the sum of these added waves, with their spatial cutoffs, by~$v$. The free spherical wave is kept separate.

\begin{lemma}[Comparison with the exact normal derivative]\label{far:exact-normal-trace}
For each $N$, the sum of the free spherical wave and~$v$ gives $\partial_\nu G_D(P,Q_0;\tau)$ on normal differentiation up to an error $O_N(a^{-1}\tau^{-N})$, provided the transport expansions are taken to sufficiently high order. The estimate holds after any fixed number of tangential derivatives at $P$.
\end{lemma}

\begin{proof}
We take the disk about $Z_*=M-d\vec t_M$ of~\eqref{geom:section-centre} sufficiently small that $x<c_0/4$ on it and that $d$ plus its radius is less than $c_0/2$. Each point in the disk then lies beyond the sphere along its ray from $Q_0$. Lemma~\ref{secclose:inverse-lemma} applies to each incident piece on this disk. Its smooth amplitude changes only the symbol $c$ in~\eqref{geom:recovered-F}. The transport equations determine the coefficients along each ray from their values on the disk. The free wave so obtained continues across the boundary~\cite[Lemma~A.2, pp.~144-146]{ss}, and hence represents the same incident piece up to the exit point. At tangency, Lemma~\ref{secclose:dirichlet-airy} gives the outgoing term which cancels its boundary value.

At transverse entry the reflected phase equals $|P-Q_0|$ on the boundary and the reflected amplitude cancels the incident amplitude there. Differentiating the two expansions in the normal direction and dividing by $\tau e^{i\tau|P-Q_0|}/|P-Q_0|$ gives a classical symbol of order zero, uniformly on fixed regions separated from tangency, by the transport bounds of Lemma~\ref{secclose:transverse-lemma}. At transverse exit the continuation of the incident wave is already outgoing. We subtract this continuation in a neighbourhood of the exit point, so its normal derivative cancels there to every order as well.

On a transverse chart we choose a spatial cutoff equal to one on the reflected
or exiting rays carrying the transported amplitude, for the fixed heights in the chart.
Where this cutoff varies along the boundary, the transported amplitude vanishes. On a glancing
chart we use the parameter gradients of $\theta$. At $\zeta_0=0$ the angular derivative of $V=\nabla_{\partial\Omega}\theta$ is nonzero and orthogonal to $V$, whereas $2V\cdot\partial_{\zeta_0}\nabla_{\partial\Omega}\theta=|\nabla\zeta|^2>0$ by~\eqref{secclose:eik}.
Thus the mixed derivative of $\theta$ in the boundary point and $(\zeta_0,\eta)$
is invertible. At $\xi=(0,\eta_M)$ the differentiated eikonal equation along the central ray gives $\partial_\xi\varphi(Z_*,\xi)=\partial_\xi\theta(M,\xi)$.
The inverse function theorem separates this value from $\partial_\xi\theta(P,\xi)$ for
boundary points $P$ away from $M$ on the chart. Shrinking the incoming support first, and then the
heights and the range of $\zeta_0$, maintains the separation. On the oscillatory
side the real Airy actions change those gradients by
$O(\sqrt{x+|\zeta_0|})$. We include the oscillatory exponential of an Airy factor in the phase wherever its unscaled argument is negative with absolute value at least $\tau^{-2/3}$.
Where $-\zeta\ge\tau^{-2/3}$, the $k$th derivatives in $\xi$ of $\nabla_\xi(-\zeta)^{3/2}$ are bounded by $C_k(1+|\zeta|^{1/2-k})$ for $k\ge1$. The same bound holds with $\zeta_0$ in place of $\zeta$.
The usual symbol bounds for the Airy amplitudes then give at most
$\tau^{2k/3}$ for $k$ derivatives of the amplitudes, up to a fixed polynomial
factor. We choose smooth cutoffs which change only where the absolute value of the scaled argument lies between one and two. Their first derivatives with respect to the unscaled argument are bounded by $C\tau^{2/3}$. On their compact transition intervals the Airy functions and their derivatives are bounded, as are the reciprocals of the rotated factors used here.
Where the spatial cutoff varies along the boundary, the gradient of the full phase in $\xi$ stays bounded away from zero. Each integration by parts in $\xi$ therefore gives at least a factor $\tau^{-1/3}$.
For positive large argument the free Airy factor decreases exponentially.
In the correction the factor $\Ai(\tau^{2/3}\zeta_0)/A_-(\tau^{2/3}\zeta_0)$
also absorbs the growth of $A_-(\tau^{2/3}\zeta)$ when $0<\zeta\le\zeta_0$.
These spatial cutoff errors are thus $O_N(a^{-1}\tau^{-N})$ for every $N$.

{We extend only~$v$ by the construction in the proof of~\eqref{est2}. With~$\kappa$ the height cutoff, equal to one near the boundary, the extension is} $\kappa v-R_0^+(\tau)([-\Delta,\kappa]v)$, where $R_0^+(\tau)$ is the free outgoing resolvent. The integration by parts on the support of $\nabla\kappa$ in that proof applies also at $Q=P\in\partial\Omega$, since the derivative of $|Q-Y|$ in the direction $\nabla x(Y)$ has a fixed positive lower bound there. The same argument applies after any fixed number of derivatives in $Q$, since $Q$ is separated from that support and each derivative introduces at most a fixed power of $\tau$. The free resolvent term and its normal derivative are therefore $O_N(a^{-1}\tau^{-N})$ at the boundary, for every $N$.

{Adding the free spherical wave to this extension of~$v$} gives the prescribed pole
at $Q_0$. The remaining equation error has compact support, and both it and the
Dirichlet trace are $O_N(a^{-1}\tau^{-N})$ in every fixed Sobolev norm. The incident pieces sum to the free spherical wave, and the outgoing wave for each piece cancels its boundary value.
We lift the trace error in a fixed neighbourhood of the boundary and apply the nontrapping
cutoff resolvent bound~\cite[Theorem~3.1(a)]{bsw} to the resulting compactly supported forcing
with zero Dirichlet data. Local Dirichlet elliptic regularity then bounds the normal trace
and its fixed derivatives with only a polynomial factor in $\tau$. The arbitrary order
of the forcing absorbs this factor.

For the frequency derivatives in the classical symbol assertion, we first remove
$e^{i\tau|Q_0|}$ from the errors. For the incident phase, $\bigl||Y-Q_0|-|Q_0|\bigr|\le |Y|$ on the fixed supports. The phases of the added waves differ from it by bounded phase terms there. Thus any fixed number of $\tau$ derivatives
preserves rapid decrease. With spatial cutoffs on both sides, the outgoing
resolvent is the time integral of
$\sin(t\sqrt{-\Delta})/\sqrt{-\Delta}$ against $e^{i\tau t}$ for $t\ge0$.
For compactly supported velocity data, local energy decay and the local
Dirichlet Poincar\'e inequality bound the localized $L^2\to L^2$ norm of
this propagator by $Ce^{-ct}$ at large times. At bounded times its
$L^2\to L^2$ norm is at most $t$. Thus the integral with any fixed
factor $t^j$ converges in operator norm. This bounds every fixed frequency derivative of the localized resolvent. Differentiating the elliptic equation then gives
the corresponding bounds up to the boundary, with at most polynomial factors
in $\tau$. Finally $|P-Q_0|-|Q_0|$ is uniformly bounded on the surface, so passing
to the normalization of~\eqref{far:trace-exact} preserves this rapid decrease after differentiation. This proves the lemma and completes the proof of Proposition~\ref{propformdnu}.
\end{proof}

\section{Estimates for the composed kernel}\label{app:estimates}

We first fix the geometric constants and reduce the time range for the exact kernel. We then estimate the two Airy amplitudes in the representation of Section~\ref{sec:near-boundary}.

\subsection{Ray length and the fixed geometric constants}\label{common:geometry}

\begin{lemma}[Ray length near the boundary]\label{lem:ray-length}
There is a constant $c_\Theta>0$ such that, for every $x_*>0$, every unit-speed direct, reflected or tangent
generalized ray of length $T$ whose endpoints are at distance at most $x_*$ from the boundary satisfies
\begin{equation}\label{common:ray-length}
 T^2\le \frac{8}{c_\Theta}(x_*+x_*^2/2).
\end{equation}
The endpoints need not belong to the boundary.
\end{lemma}
\begin{proof}
We use the function $x+x^2/2$, whose second derivative along a ray gives a uniform lower
bound even for a normal ray. We write a point in exterior normal coordinates as $P+x\nu_P$,
where $P$ is its nearest boundary point and $\nu_P$ points into $\Omega$.
If $e_j$ is a unit principal direction, with $D_{e_j}\nu=\kappa_j e_j$ and $\kappa_j>0$,
the normal-coordinate map $\Psi(P,x)=P+x\nu_P$ satisfies
\[
 d\Psi(e_j,0)=(1+x\kappa_j)e_j,\qquad d\Psi(0,1)=\nu_P.
\]
Since $\nabla x(P+x\nu_P)=\nu_P$, differentiation gives the eigenvalues
$\kappa_j/(1+x\kappa_j)$ of $D^2x$ in the principal directions and zero in the normal direction.
The Hessian of $x+x^2/2$ has normal eigenvalue one and tangential eigenvalues
$(1+x)\kappa_j/(1+x\kappa_j)$. It is therefore bounded below by $c_\Theta I$, with
$c_\Theta=\min(1,\inf_{P,j}\kappa_j(P))>0$.

We write $X(s)$ for the point on the ray at arclength $s\in[0,T]$. On each straight
segment, the Hessian bound just proved and $|X'(s)|=1$ give
\[
 \frac{d^2}{ds^2}\left(x(X(s))+\tfrac12 x(X(s))^2\right)\ge c_\Theta.
\]
At reflection, the derivative of this expression jumps upward by twice the magnitude
of the incoming normal component. Indeed $x=0$ at the reflection point and
$\nabla x=\nu_P$, and reflection reverses the normal component of the velocity.
At a tangent contact the ray continues on the tangent line. It follows that
\[
 x(X(s))+\tfrac12 x(X(s))^2-c_\Theta s^2/2
\]
is convex on $[0,T]$. Its value at $T/2$ is at most the average of its endpoint
values. Using $x(X(0)),x(X(T))\le x_*$ and $x(X(T/2))\ge0$ gives
$0\le x_*+x_*^2/2-c_\Theta T^2/8$.
This proves~\eqref{common:ray-length}.
\end{proof}

We fix $T_0>0$ within the time interval of the local construction used in Section~\ref{sec:near-boundary}. We then choose $0<x_*\le1$ so that
\[
  x_*+x_*^2/2<c_\Theta T_0^2/32.
\]
We slightly enlarge the spatial and directional charts for the composition at time~$T_0$ so that the same representations apply at $T_0+t$ for small $|t|$. We choose the width of the Airy parameter and the angular cutoffs on these fixed charts. The compactness of the boundary and of the unit directions permits a finite choice of these charts. We fix $0<t_*<T_0/2$ sufficiently small for this choice and for the common spatial chart reduction below. We next take $0<\rho<x_*/8$ small enough for the endpoint charts and phase estimates, and so that
\begin{equation*}
 3\rho+(3\rho)^2/2<c_\Theta t_*^2/32\,.
\end{equation*}
By~\eqref{common:ray-length}, any ray with both endpoints at distance at most $3\rho$ from the boundary then has length less than $t_*/2$. Finally, we choose $h_0>0$ so that the frequencies on $\operatorname{supp}\chi(h\tau)$ are sufficiently large and $h^{2/3}$ lies within the fixed interval of the Airy parameter for all $0<h\le h_0$.

\subsection{Time reductions for the exact kernel}\label{common:times}

\begin{lemma}\label{lem:common-times}
Let $0\le r\le a\le\rho$. Estimate~\eqref{eq:goal} holds for
$|t|\le\max(h,a/2)$ and for $|t|\ge t_*$. In the remaining interval
\begin{equation}\label{common:time-reduction}
 \max(h,a/2)\le |t|\le t_*\,,
\end{equation}
it suffices to consider the case where the boundary point closest to
$Q$ and the boundary point closest to $Q_0$ belong to the same
coordinate chart.
\end{lemma}

\begin{proof}
On the support of $\chi(h\tau)$ we have $\tau\sim h^{-1}$, since $\chi\in C_c^\infty((0,\infty))$. The Sobolev estimate at the beginning of the proof of Lemma~\ref{lemtimelocaliz} holds throughout $\Omega$. The spectral projection onto frequencies at most $h^{-1}\sup\operatorname{supp}\chi$ therefore has $L^2\to L^\infty$
norm at most $Ch^{-3/2}$, so the kernel of this projection on the diagonal is bounded
by $Ch^{-3}$. Applying the projection on both sides of the wave
operator gives $|\chi(hD_t)u(t,Q,Q_0)|\le Ch^{-3}$, as required
for $|t|\le h$. Applied on one side, the same estimate bounds the
$L^2$ norm of the frequency-localized wave kernel in either space
variable by $Ch^{-3/2}$, uniformly in the other variable and in $t$.

\smallskip\noindent
\emph{Before the wave from the boundary reaches $Q$.}
We set $ T_{\partial}
 =\inf_{Y\in\partial\Omega}\bigl(|Q_0-Y|+|Y-Q|\bigr)\,$.
The free wave first reaches $Y$ at time $|Q_0-Y|$. A wave starting
there takes at least another $|Y-Q|$ to reach $Q$. By finite
propagation and evenness in time, the free and Dirichlet cosine
kernels therefore agree at $(Q,Q_0)$ for $|s|<T_{\partial}$.
We use the positive frequency support of $\chi$ to write
\begin{equation}\label{common:cosine-representation}
 \chi(h\sqrt{-\Delta})e^{it\sqrt{-\Delta}}
 =2\int_{\R}h^{-1}\check\chi((t-s)/h)
        \cos(s\sqrt{-\Delta})\,ds\,,
\end{equation}
where $\check\chi$ is the inverse Fourier transform of $\chi$.
To estimate the part of this integral away from $s=t$, we use
the Sobolev inequality of Lemma~\ref{lemtimelocaliz} at scale $h$ in each space variable. Each Laplacian becomes two derivatives in $s$ by the wave equation. Integration by parts transfers these derivatives to $f$, and the $L^2$ operator norm of the cosine is at most one. This gives, for every smooth rapidly
decreasing $f$,
\begin{equation*}
 \left|\int_{\R}f(s)u(s,Q,Q_0)\,ds\right|
 \le Ch^{-3}\sum_{j=0}^{2}h^{2j}
                 \|\partial_s^{2j}f\|_{L^1(\R)}\,.
\end{equation*}
The same estimate holds for the free cosine kernel.

Suppose $h<|t|\le T_{\partial}/2$. In the difference of the two
kernels we may multiply $h^{-1}\check\chi((t-s)/h)$ by a smooth
cutoff which is zero for $|s|\le 3T_{\partial}/4$ and one for
$|s|\ge T_{\partial}$. On its support $|s-t|\ge T_{\partial}/4$.
Its $k$th derivative is bounded by $C_kT_{\partial}^{-k}$, and
$T_{\partial}\ge 2h$. The rapid decrease of $\check\chi$ and its
derivatives thus bounds the difference by
$C_Nh^{-3}(1+T_{\partial}/h)^{-N}$ for every $N$. Adding the
free-space estimate gives~\eqref{eq:goal}. Since $T_{\partial}\ge a+r$,
this covers $h<|t|\le a/2$.

Let $y$ and $y_0$ be the boundary points closest to $Q$ and $Q_0$,
respectively. By compactness, if they belong to no common coordinate
chart of the chosen cover, $|y-y_0|$ is bounded below by a fixed
positive constant. With $t_*$ and $\rho$ chosen sufficiently small
as in Section~\ref{common:geometry}, we then have
$T_{\partial}\ge |Q-Q_0|\ge |y-y_0|-a-r\ge 2t_*$. The same
comparison with the free wave applies throughout $|t|\le t_*$
in this case.

\smallskip\noindent
\emph{Times $|t|\ge t_*$.}
Both $Q$ and $Q_0$ belong to a fixed bounded neighbourhood of the
obstacle. Melrose's decay estimate~\cite[Theorem~1.4]{mel79},
applied in the two space variables as in Lemma~\ref{lemtimelocaliz},
gives $|u(s,Q,Q_0)|\le Ce^{-c|s|}$ for $|s|\ge S$, with
$S>1+t_*$ fixed. For $|t|\ge 2S$, we insert a smooth cutoff equal
to one for $|s-t|\le |t|/4$ and zero for $|s-t|\ge |t|/2$.
On its support $|s|\ge |t|/2$, so this part of the integral is
bounded by $Ce^{-c|t|/2}\|\check\chi\|_{L^1}$. On the complement
of the region where the cutoff equals one, the preceding estimate
for the integral against $f$ gives $C_Nh^{-3}(1+|t|/h)^{-N}$.
These bounds imply~\eqref{eq:goal} for $|t|\ge 2S$.

It remains to consider $t_*\le |t|\le 2S$. By
Lemma~\ref{lem:ray-length} and the choice of $\rho$, every ray with
both endpoints at distance at most $3\rho$ from the boundary has
length less than $t_*/2$. Hence no ray joins two points of this
neighbourhood for $t_*\le |t|\le 2S$, or even for
$t_*/2<|t|<3S$.

We take $L^2$ initial velocity supported in $x<2\rho$ and zero
initial displacement. Propagation of singularities for the Dirichlet
wave~\cite[\S1 and Corollary~8.4]{vasy} gives smoothness in time
with values in $L^2(x<2\rho)$ on this time range. Time
differentiation is tangential to the boundary, and none of the
generalized rays from the initial support reaches this region.
These are the rays used in the geometric control condition
of~\cite{BLR}. Differentiating once gives the same conclusion for
the cosine. After multiplication by a smooth time cutoff supported
in this time range and equal to one near $t_*\le |t|\le 2S$, the
closed graph theorem gives a bound from $L^2$ initial data to $H^m$
in time with values in $L^2(x<2\rho)$ for every $m$. On frequencies
of order $1/h$, Fourier inversion and Cauchy-Schwarz give a factor
$C_mh^{m-j-1/2}$ after $j$ time derivatives. For the complementary
part, $|s-t|$ is bounded below on its support. The rapid decrease of
$\check\chi$ and its derivatives, together with the $L^2$ bound for
the cosine, gives $O_N(h^N)$ for every $N$. This gives an
$O_N(h^N)$ local $L^2\to L^2$ bound for the frequency-localized
cosine and its time derivatives of orders $2$ and $4$.

To evaluate the kernel at $Q$, we use the local Dirichlet $H^2$
estimate and Sobolev embedding on $x\le\rho$, using the preceding
$L^2$ bounds on $x<2\rho$. The wave equation replaces $\Delta_Q$
by $\partial_t^2$. This gives the pointwise bound $C_Nh^N$ times
the $L^2$ norm of the initial datum, both for the wave and for its
second time derivative. By duality, with $Q$ fixed, the kernel and
its second time derivative have $L^2$ norm at most $C_Nh^N$ in the
other variable on $x<2\rho$. The kernel satisfies the Dirichlet
condition in that variable as well, and $\Delta_{Q_0}$ again equals
$\partial_t^2$ on the kernel. A second application of the local
$H^2$ estimate gives the same bound at $Q_0$. This
proves~\eqref{eq:goal} on the remaining compact time interval.

The same argument gives the pointwise bound $C_Nh^N$ used in
Section~\ref{sec:near-boundary} whenever no ray joins fixed
neighbourhoods of the two spatial supports for times in an open
interval containing the compact time interval in question.
\end{proof}

\subsection{The short-time oscillatory estimate}\label{common:short-time}

At $Q$ we use $\lambda=(\tau,-\tau\zeta_0,\tau\eta)$ and $\xi=(\zeta_0,\eta)$. At $Q_0$ we
use $\lambda'$ with $(\tau',\xi')$ given by~\eqref{common:shifts}.

\begin{lemma}[Oscillatory estimate for the composition of the two kernels]\label{lem:common}
Let $0\le r\le a\le\rho$ and assume~\eqref{common:time-reduction}. For fixed $Q$ and $Q_0$, we denote by $\mathcal G_h(t)$ the
contribution to the Dirichlet wave kernel from the chosen
neighbourhood of a tangent ray, after subtracting the free wave
kernel with the same localization. By Section~\ref{sec:near-boundary}, for every $N$ we have
\begin{equation}\label{common:product}
\begin{aligned}
 \mathcal G_h(t)={}&\int_0^\infty\chi(h\tau)\tau^2
 \iint e^{-it\tau+i\tau\theta(Q,\xi)-i\tau'\theta(Q_0,\xi')}
       \tau^{1/3}q(\lambda,\lambda')\\[-2pt]
 &\quad\times\bigl[b_D(Q,\tau,\xi)\overline{b_D(Q_0,\tau',\xi')}
           -b_F(Q,\tau,\xi)\overline{b_F(Q_0,\tau',\xi')}\bigr]
       \,d\xi\,d\lambda'\,d\tau+O_N(h^N)\,.
\end{aligned}
\end{equation}
As in~\eqref{near:product}, $q(\lambda,\lambda')$ includes the factor~$e^{iT_0(\tau'-\tau)}$, which is constant at fixed~$\lambda'-\lambda$.
We assume the phase normalization~\eqref{near:eik}, with $m$ bounded above and below
by positive constants and a nondegenerate angular parameter, $|\partial_\eta V|>0$, where $V=\nabla_{\partial\Omega}\theta$ at $x=\zeta_0=0$.
The endpoint factor $b_D$ has the form~\eqref{eq:profile}, with order-zero transport symbols and
$a_1|_{x=0}=0$; $b_F$ contains the corresponding free $\Ai$ and $\Ai'$ terms. The smooth
coefficient $q$, supported in a fixed phase chart, satisfies
\[
 |\partial_\xi^\alpha(\tau\partial_\tau)^j\partial_{\lambda'}^\beta q(\lambda,\lambda')|
 \le C_{\alpha j\beta N}(1+|\lambda'-\lambda|)^{-N}
\]
for each $\alpha,j,\beta,N$. Here $\partial_\xi$ and $\partial_\tau$ are taken at fixed
$\lambda'-\lambda$, and $\partial_{\lambda'}$ at fixed $\lambda$. We work on $|\lambda'-\lambda|\le\tau^{1/8}$, the contribution from its complement
being rapidly decreasing as verified in Section~\ref{sec:near-boundary}.

On $\zeta_0\ge-2h^{2/3}$ we set $v=-h^{-2/3}\zeta_0$. For $X\in\{Q,Q_0\}$ we write $x$ for its distance to the boundary. We keep the Airy factor in the amplitude or extract the Airy action $\pm2(-\zeta(X,\xi))^{3/2}/3$ where $-\zeta(X,\xi)\sim x\gtrsim h^{2/3}$.
For~$Q_0$ we evaluate the Airy action at~$\lambda$ and include the exponential of its change under the shift in the amplitude, with the sign from conjugation. After integration in~$\delta=\lambda'-\lambda$, we factor out~$\chi(h\tau)\tau^2\,d\tau\,dv\,d\eta$. Since~$|d\zeta_0|=h^{2/3}|dv|$, each amplitude includes the factor~$\tau^{1/3}h^{2/3}$. By Lemma~\ref{near:airy-transition}, for every~$N$ its absolute value is bounded by
\begin{equation}\label{common:transition-weight}
  C_N\langle v\rangle^{-N}
 \frac{h^{2/3}}{\bigl((h^{2/3}+a)(h^{2/3}+r)\bigr)^{1/4}}\,,
 \qquad \langle v\rangle=(1+v^2)^{1/2}\,,
\end{equation}
also after any fixed number of~$\partial_v,\partial_\eta,\tau\partial_\tau$ derivatives, with~$h,v,\eta$ fixed in the radial derivative.
Then $|\mathcal G_h(t)|\le Ch^{-2}/|t|$, uniformly in both heights.
The corresponding direct and transversely reflected products with order-zero geometric-optics
symbols satisfy the same bound. The conclusions also hold with the opposite temporal sign and
with conjugated coefficients.
\end{lemma}

\begin{proof}
The proof occupies Sections~\ref{common:tangential}-\ref{common:transverse}.
In Section~\ref{common:tangential} we estimate the angular derivatives
of the boundary phase in terms of the distance between the boundary
points closest to $Q$ and $Q_0$. In Section~\ref{common:transition}
we use these estimates and the amplitude bound~\eqref{common:transition-weight}
to treat the Airy transition.
In Section~\ref{common:normal-actions} we consider the region where
both Airy factors are oscillatory. We write out their phases at $Q$
and $Q_0$ and integrate in the angular variable $\eta$. Near a
critical angle, this leaves an integral in $\zeta_0$, which we
estimate in Section~\ref{common:normal-curvature}. Finally, in
Section~\ref{common:transverse} we treat all combinations of direct
and transversely reflected waves and conclude the bound $Ch^{-2}/|t|$.
This bound includes the integration in $\tau$. In particular, when
the spatial part of the phase is small compared with $|t|$, we
integrate by parts directly in $\tau$.

\subsection{Tangential oscillation}\label{common:tangential}
We denote by $y$ and $y_0$ the nearest boundary points to $Q$ and $Q_0$, respectively, using their coordinates in the same boundary chart. We choose these coordinates orthonormal at $y_0$ and write $\ell=|y-y_0|$ for the Euclidean length of the difference of the two coordinate vectors. We use a smooth partition with one term supported in $\zeta_0\ge-2h^{2/3}$ and the other in $\zeta_0\le-h^{2/3}$. The following identities are evaluated at $y_0$ and $\zeta_0=0$.

At $\zeta_0=0$ the unit vector $V=\nabla_{\partial\Omega}\theta$ satisfies
\begin{equation*}
 |V_\eta|>0,\qquad V\cdot V_{\eta\eta}=-|V_\eta|^2,\qquad
 2V\cdot\partial_{\zeta_0} d_y\theta=m(0,y_0,0,\eta)^2\,.
\end{equation*}
At $x=0$ we have $d_y\zeta=0$ and $\partial_x\zeta=-m$. Thus $\partial_x\theta=0$ for $\zeta_0\le0$ by orthogonality in~\eqref{near:eik}, and the boundary eikonal equation is $|d_y\theta|^2-\zeta_0m^2=1$. Differentiation at $\zeta_0=0$ gives the last identity. The first two follow from the angular rank condition and $|V|=1$.

The difference of the boundary values of $\theta$ is $(y-y_0)\cdot d_y\theta(0,y_0,\xi)+O(\ell^2)$, with the same error after parameter differentiation. At glancing, $V_\eta$ is perpendicular to $V$. When $V$ is parallel or antiparallel to $y-y_0$ (the \emph{aligned directions}), the displayed identities give lower bounds proportional to $\ell$ for the absolute values of the second $\eta$ derivative and the first $\zeta_0$ derivative of the boundary phase difference. They persist on small angular charts centred at these directions, which we call \emph{aligned charts}. Away from the two directions the first $\eta$ derivative has absolute value bounded below by a fixed multiple of $\ell$. Here and below we use these lower bounds only for $\ell>0$. Replacing the boundary values of $\theta$ by their values at $Q$ and $Q_0$ introduces an $O(a^2)$ error for $\zeta_0\le0$, also after fixed parameter derivatives, since $\partial_x\theta=0$ at $x=0$. On $\zeta_0>0$ there is an additional $O_N(a\zeta_0^N)$ error for every $N$, by~\eqref{near:eik}.

\subsection{Estimating the Airy transition}\label{common:transition}
We use $v=-h^{-2/3}\zeta_0$, independently of $\tau$, so radial differentiation keeps $v$ fixed.
The boundary Airy argument is $\tau^{2/3}\zeta_0=-(h\tau)^{2/3}v$.
By Lemma~\ref{near:airy-transition}, the integral in $v$ and $\eta$
of the bound in~\eqref{common:transition-weight} is at most $Ch^{1/3}$.
For $h\le |t|\le h^{2/3}$ we have
$h^{1/3}\le h/|t|$, so the absolute bound suffices. For $|t|\ge h^{2/3}$ we have $a+h^{2/3}\le3|t|$.
In this range the extracted normal phases have size $O((a+h^{2/3})^{3/2})$ and $\zeta_0$ derivatives
$O(\sqrt{a+h^{2/3}})$ on their supports. Their higher $\zeta_0$ derivatives lose at most $h^{-2/3}$
per derivative. On each extracted branch all positive-order angular derivatives are $O_j(x^{3/2})$
and their $\zeta_0$ derivatives are $O_j(\sqrt{x})$. The other branches have no normal phase. With a
smooth cutoff the contribution of $|v|>h^{-1/10}$ is $O(h^\infty)$
by~\eqref{common:transition-weight}. On the remaining support $|\zeta_0|\le h^{2/3-1/10}$, so terms flat in $\zeta_0$ are also $O(h^N)$ for every $N$. If
$\ell\ll |t|$, the spatial phase is $O(\ell+a^2+(a+h^{2/3})^{3/2})$ and one integration in $\tau$
gives $O(h/|t|)$ relative to the absolute bound. Indeed the upper bound on $a$ and the fixed time
$t_*$ are sufficiently small for the spatial part to have absolute value at most $|t|/2$ here.
Frequency derivatives act on the amplitude and on the smooth factor $\chi(h\tau)\tau^2$.

We next suppose that $\ell\gtrsim |t|$. The angular derivatives just estimated are small relative to
$\ell$, after shrinking the chart and taking $h$ small. We write $\Phi$ for the spatial phase. Off
the aligned directions, $|\partial_\eta\Phi|\gtrsim\ell$. One integration by parts in $\eta$ gives
$O((\tau\ell)^{-1})$ after integration in $v$, since the weight in~\eqref{common:transition-weight}
has bounded integral. We then treat the aligned directions, where van der Corput gives
$(\tau\ell)^{-1/2}$. Since $h^{2/3}/(h^{2/3}+r)^{1/4}\lesssim\tau^{-1/2}$, this gives
$C\tau^{-1/2}(h^{2/3}+a)^{-1/4}(\tau\ell)^{-1/2}\lesssim(\tau\ell)^{-1}$ when
$\ell\lesssim\sqrt{a+h^{2/3}}$. When $\ell\gg\sqrt{a+h^{2/3}}$ the $\zeta_0$ derivative of the
boundary phase dominates that of the normal phases. One integration by parts in $v$ gives the
additional factor $(\tau h^{2/3}\ell)^{-1}$. Indeed $|\partial_{\zeta_0}\Phi|\gtrsim\ell$ there, and $h^{2/3}|\partial_{\zeta_0}^2\Phi|\lesssim\ell$ up to a polynomial in $v$. Moreover, $|\partial_\eta\partial_{\zeta_0}\Phi|$ and $h^{2/3}|\partial_\eta\partial_{\zeta_0}^2\Phi|$ are bounded by $C\ell$ up to polynomial factors in $v$, by the angular bounds above. The reciprocal of $\partial_{\zeta_0}\Phi$ and its first $v$ and angular derivatives, including their mixed derivative, are consequently $O(\ell^{-1})$ up to polynomial factors absorbed by~\eqref{common:transition-weight}. We apply the angular estimate at fixed $v$ after this integration by parts. The weight in~\eqref{common:transition-weight} has integral at most $Ch^{1/3}$. Since $\ell\gtrsim h^{1/3}$ and $\tau\sim h^{-1}$, we obtain
\begin{equation*}
 h^{1/3}(\tau\ell)^{-1/2}(\tau h^{2/3}\ell)^{-1}
 \lesssim (\tau\ell)^{-1}\,.
\end{equation*} This proves the required bound on the contribution from
$\zeta_0\ge-2h^{2/3}$, including the turning points at either endpoint.

\subsection{The oscillatory side and the phases at the two endpoints}
\label{common:normal-actions}

On the oscillatory side $\zeta_0<0$, we integrate over
$h^{2/3}\le|\zeta_0|\le\zeta_{\max}$, where $\zeta_{\max}>0$
is the fixed upper bound for $|\zeta_0|$ on the chart.
We regard the spatial phase as a function of $(|\zeta_0|,\eta)$
by substituting $\zeta_0=-|\zeta_0|$. A prime denotes
differentiation in $|\zeta_0|$, with the endpoints and all other
independent parameters fixed.

For real $s$, the connection formula~\cite[\S9.2(v)]{dlmf} reads
$\Ai(s)=e^{i\pi/3}A_+(s)+e^{-i\pi/3}A_-(s)$.
When we substitute this formula in the first bracket
of~\eqref{eq:profile}, the two terms with coefficient $e^{-i\pi/3}$
cancel. Up to the common factor $e^{i\pi/3}$, the remaining terms are
\begin{equation*}
 A_+(\tau^{2/3}\zeta)
 \quad\text{and}\quad
 -\frac{A_+(\tau^{2/3}\zeta_0)}{A_-(\tau^{2/3}\zeta_0)}
  A_-(\tau^{2/3}\zeta).
\end{equation*}
Differentiation in the Airy argument $\tau^{2/3}\zeta$, with the
boundary argument $\tau^{2/3}\zeta_0$ fixed, gives the second
bracket of~\eqref{eq:profile}, with the same two phases.
We first take the same parameters $\xi=(\zeta_0,\eta)$ at $Q$
and $Q_0$. Since the factor at $Q_0$ is conjugated, we subtract
its phase from the phase at $Q$. For $X\in\{Q,Q_0\}$ and
$\sigma,\sigma'\in\{-1,1\}$, we obtain
\begin{equation}\label{common:actions}
\begin{aligned}
 \Phi
 &=\theta(Q,\xi)-\theta(Q_0,\xi)
   +\sigma L(Q,\xi)-\sigma' L(Q_0,\xi),\\
 L(X,\xi)
 &=
 \begin{cases}
  \tfrac23(-\zeta(X,\xi))^{3/2},
     & \text{for the free contribution},\\[2pt]
  \tfrac23\bigl((-\zeta(X,\xi))^{3/2}-|\zeta_0|^{3/2}\bigr),
     & \text{for the Dirichlet contribution}.
 \end{cases}
\end{aligned}
\end{equation}
For the Dirichlet wave, both branches at each endpoint contain
the common phase term $-2|\zeta_0|^{3/2}/3$. At equal parameters
it cancels in the difference between the phases at $Q$ and $Q_0$.
When the parameter at $Q_0$ changes from $\lambda$ to $\lambda'$, we include the exponential of the remaining difference in the amplitude. In the following estimates $X$ denotes the endpoint under consideration and $x$ its distance to the boundary. Thus $(X,x)=(Q,r)$ or $(Q_0,a)$.

We now estimate the amplitude and its first derivative in
$|\zeta_0|$. With respect to $d|\zeta_0|\,d\eta$, the amplitude
has the form $W(|\zeta_0|)c(|\zeta_0|,\eta,\tau)$, where
\begin{equation*}
 W(|\zeta_0|)=\bigl((|\zeta_0|+r)(|\zeta_0|+a)\bigr)^{-1/4},
 \qquad
 \sup|c|+
 \int_{h^{2/3}}^{\zeta_{\max}}\sup_\eta|c'|\,d|\zeta_0|
 \le C\,.
\end{equation*}
The same estimate holds after any fixed number of derivatives
$\partial_\eta$ and $\tau\partial_\tau$ applied to $c$.
The factor $\tau^{1/3}$ cancels the two factors
$\tau^{-1/6}$ from the leading Airy amplitudes. The first
derivative in $|\zeta_0|$ of
$\bigl((|\zeta_0|+x)/(-\zeta(X,\xi))\bigr)^{1/4}$ is bounded by
$C\bigl(1+x/(|\zeta_0|+x)^2\bigr)$. After we take out the
leading power in the oscillatory Airy expansion~\cite[\S9.7]{dlmf}, the derivative
of the remaining symbol is
$O(\tau^{-1}(|\zeta_0|+x)^{-5/2})$. For the boundary quotient
we use the same estimate at $x=0$, after taking out
$e^{-4i\tau|\zeta_0|^{3/2}/3}$. The symbol of $A_-$ after
removal of its phase is elliptic, so its reciprocal satisfies
the same symbol estimates. On compact intervals of negative
Airy arguments, these bounds follow from smoothness and the
nonvanishing Wronskian of $A_-$ and $A_+$. Since $A_+=\overline{A_-}$ on the real axis, a real zero would be common to both solutions.
These derivative bounds are integrable uniformly over $[h^{2/3},\zeta_{\max}]$. The integral of $x/(|\zeta_0|+x)^2$ is at most one, and that of $\tau^{-1}|\zeta_0|^{-5/2}$ is bounded by $C/(h\tau)$. The term containing the Airy derivative
has the additional factor $\sqrt{-\zeta(X,\xi)}$, whose derivative
is $O(|\zeta_0|^{-1/2})$. The cutoff at $|\zeta_0|\sim h^{2/3}$
has uniformly bounded variation.

We now check the change of parameters at $Q_0$. Throughout this calculation we fix $\lambda'-\lambda$. By~\eqref{common:shifts}, $|\xi'-\xi|\lesssim |\lambda'-\lambda|/\tau$. Since $|\lambda'-\lambda|\le\tau^{1/8}$ and $|\zeta_0|\ge h^{2/3}$, we have
\begin{equation*}
 \frac{|\lambda'-\lambda|}{\tau|\zeta_0|}\lesssim\tau^{-5/24}\,.
\end{equation*}
In particular $\zeta'_0<0$ and $|\zeta'_0|\sim|\zeta_0|$. This comparison holds along the whole segment from $\lambda$ to $\lambda'$.

Before conjugation, the spatial phase at $Q_0$ is $\tau$ times $\theta(Q_0,\xi)+\sigma' L(Q_0,\xi)$ for the free wave, and $\tau$ times $\theta(Q_0,\xi)-2|\zeta_0|^{3/2}/3+\sigma' L(Q_0,\xi)$ for the Dirichlet wave. At $\lambda'$ the same formulas use $\tau'$ and $\xi'$. The expressions multiplying $\tau$ have second $\zeta_0$ derivative $O(|\zeta_0|^{-1/2})$ and mixed $(\zeta_0,\eta)$ derivative $O(1)$, by~\eqref{near:eik} and~\eqref{common:actions}. By~\eqref{common:shifts}, $\tau'\partial_{|\zeta_0|}\zeta'_0=-\tau$ and $\partial_{|\zeta_0|}\eta'=0$. Thus the derivative of the difference of the two full phases is, up to sign, $\tau$ times the difference of the $\zeta_0$ derivatives of the same expression at $\xi'$ and $\xi$. The mean value theorem bounds it by
\begin{equation*}
 C\,|\lambda'-\lambda|\,|\zeta_0|^{-1/2}\,.
\end{equation*}
Changing the weight at $Q_0$ multiplies it by $((|\zeta_0|+a)/(|\zeta'_0|+a))^{1/4}$. Its logarithmic derivative is
\begin{equation*}
 \frac{1}{4}\left(\frac1{|\zeta_0|+a}
           -\frac{\tau/\tau'}{|\zeta'_0|+a}\right)
 =O\!\left(\frac{|\lambda'-\lambda|}{\tau(|\zeta_0|+a)^2}\right).
\end{equation*}
The ratio itself is bounded. Both derivative bounds are integrable uniformly in $h$ after integration against $q$ in $\lambda'-\lambda$.

For angular derivatives we use $\partial_\eta^j\zeta(X,\xi)=O_j(x)$ for $j\ge1$. For radial derivatives we write the full phase difference as the integral of its frequency gradient along the segment from $\lambda$ to $\lambda'$, paired with $\lambda'-\lambda$. Each positive number of $\tau\partial_\tau$ derivatives of the normalized parameters along this segment is $O_j(|\lambda'-\lambda|/\tau)$ at fixed $\xi$ and $\lambda'-\lambda$, by~\eqref{common:shifts}. For the Airy action in this gradient, each further $\zeta_0$ derivative of a square root introduces at most a factor $C_j/|\zeta_0|$. Thus additional radial derivatives preserve the preceding integrable bounds up to polynomial factors in $|\lambda'-\lambda|$, since $|\lambda'-\lambda|/(\tau|\zeta_0|)\lesssim1$. Each such polynomial is integrable against $q$ by the decay in $\lambda'-\lambda$ established in Section~\ref{sec:near-boundary}. The same calculation applies to the weight ratio. In particular $|c'|\le C/|\zeta_0|$ on each dyadic interval.

We next compare $|t|$ with $\ell=|y-y_0|$, the separation in boundary coordinates between the points of $\partial\Omega$ closest to $Q$ and $Q_0$, as in Section~\ref{common:tangential}.

Suppose first that $\ell\ll|t|$. The Dirichlet phases for all
choices of signs, and the free phases with equal signs, are
$O(\ell+a^2+a\sqrt{\zeta_{\max}+a})$. Since $a\le2|t|$ and
both $a$ and $\zeta_{\max}$ are small, these phases are small
compared with $|t|$. We therefore integrate by parts once
in $\tau$. For the free phases with opposite signs there is
an additional term $\pm4|\zeta_0|^{3/2}/3$. The same argument
applies where $|\zeta_0|^{3/2}$ is at most a sufficiently small fixed multiple of $|t|$. We separate the two regions by a smooth cutoff in $|\zeta_0|^{3/2}/|t|$. Its derivative in $|\zeta_0|$ is $O(1/|\zeta_0|)$ on the transition, and it is independent of $\tau$. On the complementary support,
\begin{equation*}
 \frac{a}{|\zeta_0|}\le\frac{2|t|}{|\zeta_0|}
 \lesssim \sqrt{|\zeta_0|}\le\sqrt{\zeta_{\max}}\,.
\end{equation*}
With the cutoff fixed, we take $\zeta_{\max}$ sufficiently small. Hence $a\ll|\zeta_0|$ on this support.

The derivative of the sum of the two free Airy actions is comparable to $\sqrt{|\zeta_0|}$, whereas that of $\theta(Q,\xi)-\theta(Q_0,\xi)$ is $O(\ell+a^2)=O(|\zeta_0|^{3/2})$ by Section~\ref{common:tangential}. Hence
$|\Phi'|\gtrsim\sqrt{|\zeta_0|}$. On an interval
$|\zeta_0|\sim2^jh^{2/3}$ we also have
$|\Phi''|\le C(2^jh^{2/3})^{-1/2}$. With a smooth cutoff to
this interval, one integration by parts in $|\zeta_0|$ bounds
its contribution by
\begin{equation*}
 \frac{C(2^jh^{2/3})W(2^jh^{2/3})}
      {\tau(2^jh^{2/3})^{3/2}}
 \lesssim
 \frac{(2^jh^{2/3})W(2^jh^{2/3})}{\tau|t|}\,.
\end{equation*}
Since $W(|\zeta_0|)\le|\zeta_0|^{-1/2}$, the sum of the
numerators on the right is bounded uniformly in $h$.

We now consider $\ell\gtrsim|t|\ge a/2$. When $\tau\ell\lesssim1$,
the integral of the absolute value is bounded and
$\tau|t|\lesssim1$. We may therefore assume $\tau\ell\gg1$.
For $j\ge1$, the angular derivatives of order $j$ of the two
Airy actions are $O_j(a\sqrt{\zeta_{\max}+a})$. Away from
the aligned directions, one integration by parts in $\eta$
therefore gives $C/(\tau\ell)$ after integration against
$W\,d|\zeta_0|$.

Near either aligned direction, we fix $|\zeta_0|$ and determine
the critical angle $\eta_*(|\zeta_0|)$ from the first equation
below. The second gives the value of the phase at this angle.
\begin{equation}\label{common:reduced-phase}
  \partial_\eta\Phi\bigl(|\zeta_0|,\eta_*(|\zeta_0|)\bigr)=0,\quad
  \Phi_{\rm crit}(|\zeta_0|)
  :=\Phi\bigl(|\zeta_0|,\eta_*(|\zeta_0|)\bigr).
\end{equation}
A critical point of the full phase in $(|\zeta_0|,\eta)$
must also satisfy $\Phi_{\rm crit}'(|\zeta_0|)=0$.

We work on angular charts slightly larger than the support of
the amplitude. Near either aligned direction,
$\partial_\eta\Phi/\ell$ and $\partial_\eta((y-y_0)\cdot V/\ell)$ are uniformly close, together with their first derivatives in $\eta$. The normalized derivative has opposite signs at the two ends of the larger angular interval and its angular derivative is bounded away from zero there after restricting the chart. Its unique zero therefore depends smoothly on $|\zeta_0|$ throughout the interval
in the larger chart. If this zero leaves the support of the
amplitude, the leading term vanishes. Stationary phase in $\eta$
gives the factor $(\tau\ell)^{-1/2}$, the phase
$\Phi_{\rm crit}$ of~\eqref{common:reduced-phase}, and an
amplitude $W(|\zeta_0|)c_*(|\zeta_0|,\tau)$. After integration
in $|\zeta_0|$, the remainder is
$O((\tau\ell)^{-3/2}\int W\,d|\zeta_0|)$.

Implicit differentiation of the first equation
in~\eqref{common:reduced-phase} gives
\begin{equation*}
 |\eta_*'(|\zeta_0|)|
 \le C\left(1+\frac1\ell
       \sum_{x=r,a}\frac{x}{\sqrt{|\zeta_0|+x}}\right).
\end{equation*}
The integral of the right-hand side is $O(1+a/\ell)=O(1)$ in the present range.
It also bounds the derivative in $|\zeta_0|$ of
$\partial_\eta^2\Phi/\ell$ at fixed $\eta$, since
\begin{equation*}
 \partial_{|\zeta_0|}\partial_\eta^j(-\zeta(X,\xi))^{3/2}
 =O_j\left(\frac{x}{\sqrt{|\zeta_0|+x}}\right),
 \qquad j\ge1\,.
\end{equation*}
Up to a constant on the chart, $c_*$ is the value of $c\,|\partial_\eta^2\Phi/\ell|^{-1/2}$ at $\eta_*$. The normalized Hessian is bounded away from zero and its angular derivative is bounded. The chain rule, the integral bound for $\eta_*'$ and the derivative bounds for $c$ therefore give
$\sup|c_*|+\operatorname{Var}(c_*)\le C$, where
$\operatorname{Var}$ denotes total variation in $|\zeta_0|$
over $[h^{2/3},\zeta_{\max}]$.

\subsection{Curvature of the reduced phase in the normal parameter}\label{common:normal-curvature}
We continue with $\ell\gtrsim|t|\ge a/2$ and $\tau\ell\gg1$. The angular integration of Section~\ref{common:normal-actions} has given $(\tau\ell)^{-1/2}$. We prove the same bound for the remaining integral in $|\zeta_0|$, uniformly for $0\le r\le a$, including $r=a$. We fix the endpoints and one choice of signs in~\eqref{common:actions} and estimate the first and second derivatives of $\Phi_{\rm crit}$, defined in~\eqref{common:reduced-phase},
with respect to the remaining variable $|\zeta_0|$.
We recall that $m$ is the smooth positive coefficient in $\zeta=\zeta_0-xm$. If the centre of the
boundary glancing chart is $(x,y,\zeta_0,\eta)=(0,y_c,0,\eta_c)$, we set
\[
 m_c=m(0,y_c,0,\eta_c)>0.
\]
We differentiate the original phase at fixed $\eta$ before evaluating at the critical angle.
To compare the normal derivatives at the two endpoints, we first replace $m$ by its value $m_c$ at the centre of the chart. Up to an overall sign, the resulting normal contribution to $\partial_{|\zeta_0|}\Phi$ is the nonnegative function $N$ given by
\begin{equation}\label{common:model}
\begin{array}{ll}
 \sqrt{|\zeta_0|+m_c a}-\sqrt{|\zeta_0|+m_c r}, & \text{equal signs},\\[2pt]
 \sqrt{|\zeta_0|+m_c a}+\sqrt{|\zeta_0|+m_c r}-2\sqrt{|\zeta_0|},
    & \text{opposite signs in the Dirichlet contribution},\\[2pt]
 \sqrt{|\zeta_0|+m_c a}+\sqrt{|\zeta_0|+m_c r}, & \text{opposite signs in the free contribution}.
\end{array}
\end{equation}
Each is monotone. For the first and third, $|N'|$ equals $N$ divided by
$2\sqrt{(|\zeta_0|+m_c r)(|\zeta_0|+m_c a)}$. In the second, each difference of roots
has derivative equal to the negative of that difference divided by twice the product of its
two roots. Hence $|N'|\gtrsim NW^2$ in all three cases, with a fixed sign of $N'$.

We next compare the true phase with these frozen models. We give the error bounds explicitly because
the equal-sign case can have $a-r$ arbitrarily small. Estimating the two endpoint errors
separately would not capture this cancellation. Before evaluation at the angular critical point, we
use the derivative of the difference of the two boundary phases. Its absolute value is
comparable to $\ell$ on the aligned charts by Section~\ref{common:tangential}. All its fixed
derivatives are bounded by $C\ell$. For one of the signs $e\in\{-1,1\}$ we have
\begin{align*}
 |\Phi'-\partial_{|\zeta_0|}[\theta(0,y,\xi)-\theta(0,y_0,\xi)]-eN|
 &\le \delta_0(\ell+N),\\
 |\Phi''-eN'|&\le\delta_0|N'|+C\ell(1+(|\zeta_0|+r)^{-1/2}),\\
 |\partial_\eta\Phi'|&\le C(\ell+N)\,.
\end{align*}
Here $\delta_0>0$ can be taken arbitrarily small by restricting the fixed chart and the upper bound on $a$. To see this, we first keep the boundary point $y$ fixed and vary the height $x$. We write $N_x$ for the derivative in $|\zeta_0|$ of $2(-\zeta(x,y,\xi))^{3/2}/3$. In the next formulas $m$ is evaluated at $(x,y,\xi)$ and primes denote derivatives in $|\zeta_0|$. Since $-\zeta(x,y,\xi)=|\zeta_0|+xm$, we have
\begin{equation*}
 N_x=\sqrt{|\zeta_0|+xm}\,(1+x m'),\qquad
 N_x'=\frac{(1+x m')^2}{2\sqrt{|\zeta_0|+xm}}+x m''\sqrt{|\zeta_0|+xm}\,.
\end{equation*}
For opposite free signs the contributions at the two endpoints add. The ratio of $N_x$ to $\sqrt{|\zeta_0|+m_cx}$ is close to one. The first term of $N'_x$ is likewise close, in relative value, to $1/(2\sqrt{|\zeta_0|+m_c x})$. The second is bounded relative to this quantity by $Cx(|\zeta_0|+x)$. For opposite total-field signs,
$N_x-\sqrt{|\zeta_0|}=(\sqrt{|\zeta_0|+xm}-\sqrt{|\zeta_0|})(1+O(|\zeta_0|+x))$, while
$N_x'-1/(2\sqrt{|\zeta_0|})$ differs from
$-(\sqrt{|\zeta_0|+xm}-\sqrt{|\zeta_0|})/(2\sqrt{|\zeta_0|}\sqrt{|\zeta_0|+xm})$ by
$O(x/\sqrt{|\zeta_0|+xm})$. This error is smaller than the leading term by a factor $O(|\zeta_0|+x)$.
Freezing $m$ in the displayed roots gives a relative error of at most $C\sup|m-m_c|$, by rationalizing
the differences of roots. Angular differentiation of $N_x$ gives a term of size $O(x/\sqrt{|\zeta_0|+x})$, bounded
by a constant times the corresponding unsigned model in these two cases.

For equal signs we first use the same boundary point for the two heights. This order of comparison preserves
the factor $a-r$ even when the two heights are arbitrarily close. The derivatives in height are
\begin{equation*}
 \partial_x N_x =\frac{(m+x m_x)(1+x m')}{2\sqrt{|\zeta_0|+xm}}+O(\sqrt{|\zeta_0|+xm}),\quad
 \partial_x N'_x =-\frac{(m+x m_x)(1+x m')^2}{4(|\zeta_0|+xm)^{3/2}}+O((|\zeta_0|+xm)^{-1/2})\,.
\end{equation*}
Integrating between $r$ and $a$ gives the first difference in~\eqref{common:model} and its derivative to small relative errors. Changing the boundary point
of the term at height $r$ produces errors of size $O(\ell r/\sqrt{|\zeta_0|+r})$ in $N_r$ and $O(\ell
r/(|\zeta_0|+r)^{3/2})$ in $N_r'$. Finally $|\partial_\eta\partial_x N_x|\le C/\sqrt{|\zeta_0|+x}$,
which gives the mixed estimate in the equal-sign case. The smooth part from $\theta$ contributes $O(\ell+a^2)$ to the second and mixed derivatives. Its first derivative differs from that of the boundary phase difference by $O(a^2)$. Here $a\lesssim\ell$, so $a^2\lesssim\rho\ell$. This proves the three bounds, including when $a=r$.

We now pass from the fixed-angle derivatives just estimated to the ordinary derivatives of
$\Phi_{\rm crit}$. Differentiating the first equation in~\eqref{common:reduced-phase} gives
\[
 \eta_*'(|\zeta_0|)
 =-\left.
 \frac{\partial_{|\zeta_0|}\partial_\eta\Phi}{\partial_\eta^2\Phi}
 \right|_{\eta=\eta_*(|\zeta_0|)}.
\]
On the aligned chart $|\partial_\eta^2\Phi|\gtrsim\ell$. The chain rule and the angular critical-point equation therefore give
\begin{equation}\label{common:schur}
  \Phi_{\rm crit}'(|\zeta_0|)
   =\partial_{|\zeta_0|}\Phi\big|_{\eta=\eta_*(|\zeta_0|)},\quad 
  \Phi_{\rm crit}''(|\zeta_0|)
   =\left(\partial_{|\zeta_0|}^2\Phi-
     \frac{(\partial_{|\zeta_0|}\partial_\eta\Phi)^2}
          {\partial_\eta^2\Phi}\right)\bigg|_{\eta=\eta_*(|\zeta_0|)}\,.
\end{equation}

The quotient in~\eqref{common:schur} accounts for the variation of the critical angle with $|\zeta_0|$. We now apply the fixed-angle bounds at $\eta=\eta_*(|\zeta_0|)$.
Where $|\Phi_{\rm crit}'|\le c_1\ell$ for
sufficiently small $c_1$, necessarily $N\sim \ell$. The error $C\ell(1+(|\zeta_0|+r)^{-1/2})$
is $O(\sqrt{|\zeta_0|+a})$ relative to $\ell W^2$, and the quotient in~\eqref{common:schur} is $O(\ell)$. Thus $\Phi_{\rm
crit}''$ has the sign of $eN'$ and $|\Phi_{\rm crit}''|\gtrsim \ell W^2$. The set $|\Phi_{\rm crit}'|\le c_1\ell$ is an interval if it is nonempty. At either boundary value $\pm c_1\ell$ the derivative $\Phi_{\rm crit}'$ can cross that value only in the direction given by the sign of $eN'$. Having left this interval of values it cannot re-enter it. We can
therefore separate the possible stationary point from the region on which the first derivative is
bounded away from zero, with constants uniform in the two heights. Where $|\Phi_{\rm crit}'|\ge
c_1\ell/2$ we have $|\Phi_{\rm crit}'|\gtrsim \ell+N$ and
\begin{equation*}
 \int_{h^{2/3}}^{\zeta_{\max}}\frac{|\Phi_{\rm crit}''(|\zeta_0|)|}{(\ell+N(|\zeta_0|))^2}\,d|\zeta_0|\le C/\ell\,.
\end{equation*}
Indeed $N$ is monotone, so the integral of $|N'|/(\ell+N)^2$ is the absolute change of $1/(\ell+N)$, at most $1/\ell$. The term
$(|\zeta_0|+r)^{-1/2}$ is integrable and the quotient in~\eqref{common:schur} is bounded by $C(\ell+N)^2/\ell$. These
upper bounds hold over the full interval. A smooth partition in $\Phi_{\rm crit}'/\ell$ between
these regions has bounded variation by the sign just proved. If $N\equiv0$, the first comparison with the boundary phase gives $|\Phi_{\rm crit}'|\gtrsim\ell$ on the entire interval, and we use only the following nonstationary estimate.

On the nonstationary part we integrate absolutely up to $|\zeta_0|=(\tau\ell)^{-1}$. Since $W\le
|\zeta_0|^{-1/2}$ the absolute integral is $O((\tau\ell)^{-1/2})$. Above that point $W\le\sqrt{\tau\ell}$ and it
is decreasing. One integration by parts gives the same bound by the preceding integral estimate and
the bounded variation of $c_*$. On the stationary interval we denote by $s_*$ the value of
$|\zeta_0|$ at the zero of $\Phi_{\rm crit}'$, or its value at the endpoint where $|\Phi_{\rm
crit}'|$ is smallest. On the intersection of this interval with $[s_*/2,2s_*]$, the weight is comparable to $W(s_*)$, the amplitude has variation $O(W(s_*))$ and $|\Phi_{\rm crit}''|\gtrsim\ell W(s_*)^2$. The second-derivative estimate of van der Corput gives $CW(s_*)(\tau\ell W(s_*)^2)^{-1/2}=C(\tau\ell)^{-1/2}$. For
$|\zeta_0|>2s_*$ or $|\zeta_0|<s_*/2$ we integrate the lower bound for $|\Phi_{\rm crit}''|$ over
$[|\zeta_0|/2,|\zeta_0|]$ or $[|\zeta_0|,2|\zeta_0|]$, respectively. For $|\zeta_0|$ in the stationary interval these intervals stay between $|\zeta_0|$ and $s_*$, where $\Phi_{\rm crit}''$ has constant sign. Starting at $s_*$ and moving to $|\zeta_0|$, the magnitude of $\Phi_{\rm crit}'$ increases, whether or not its value at $s_*$ is zero. Integration therefore gives $|\Phi_{\rm crit}'(|\zeta_0|)|\gtrsim \ell |\zeta_0|
W(|\zeta_0|)^2$. On each dyadic interval $|\zeta_0|\sim 2^jh^{2/3}$, intersected with the part of the stationary interval under consideration, the absolute estimate and the
first-derivative estimate for monotone $\Phi_{\rm crit}'$ now give
\begin{equation*}
 C\min\!\left((2^jh^{2/3})W(2^jh^{2/3}),\frac{1}{\tau\ell\,(2^jh^{2/3})W(2^jh^{2/3})}\right)\,.
\end{equation*}
On doubling $|\zeta_0|$, the quantity $|\zeta_0|W(|\zeta_0|)$ increases by a factor between $\sqrt2$ and $2$. Its logarithmic derivative with respect to $\log|\zeta_0|$ is
\begin{equation*}
 1-\frac{|\zeta_0|}{4(|\zeta_0|+r)}
  -\frac{|\zeta_0|}{4(|\zeta_0|+a)}\in[1/2,1]\,.
\end{equation*} We sum separately below and above the value $(\tau\ell)^{-1/2}$. The resulting geometric
sums are bounded by $C(\tau\ell)^{-1/2}$. We combine this gain with the factor from angular stationary phase.
This proves the bound $C/(\tau\ell)$ on $\zeta_0\le-h^{2/3}$ in the case $\ell\gtrsim|t|$ under consideration.

\subsection{Transverse reflections}\label{common:transverse}
We now treat charts on which every boundary interaction is transverse. Ordinary reflected
geometric optics applies uniformly there. For a Cartesian Fourier variable $\xi\ne0$, its length is $\tau=|\xi|$ and its direction is $\omega(\xi,0)=\xi/|\xi|$. The incident phase at unit frequency is $X\cdot\omega(\xi,0)$. The reflected
phase has the same boundary value and the opposite normal derivative. The two normal roots of the
eikonal equation are uniformly separated, so these phases and their order-zero transport symbols
have bounded derivatives on a fixed neighbourhood. The total field in the shadow away from
tangency is rapidly decreasing.

The ray from $Z$ is straight up to its first contact with the obstacle. We can therefore start with the incident plane waves $e^{i(X-Z)\cdot\xi}$ and construct the reflected phase from their boundary values. Writing $\phi$ for the incident or reflected phase at $X$ for a fixed incident direction, the full spatial phase is $\tau(\phi(X,\omega(\xi,0))-Z\cdot\omega(\xi,0))$. Integrating the two factors against the compact intermediate cutoff gives an order-zero coefficient rapidly decreasing in the difference of the Fourier variables, by integration by parts in $Z$, as in~\cite[pp.~146-148]{ss}. We put equal frequencies and directions in the two phases and absorb the change of phase at $Q_0$ in the amplitude by the integral formula for a homogeneous phase. The resulting amplitudes are bounded symbols with the same bounds after fixed angular and radial derivatives.

At $x=0$ the two phases agree with $y\cdot\omega(\xi,0)$ and their normal derivatives are $\pm\nu_y\cdot\omega(\xi,0)$. Taylor's formula in $x$ thus gives
$(y\pm x\nu_y)\cdot\omega(\xi,0)+O_{C^j(\mathbb S^2)}(x^2)$, where here $y$ is the nearest boundary point in
$\mathbb R^3$ and $\nu_y$ is the exterior unit normal pointing into $\Omega$. The paired phase, including that of the free contribution, is therefore
\[
 \big((y\pm r\nu_y)-(y_0\pm a\nu_{y_0})\big)\cdot\omega(\xi,0) + O_{C^j}(a^2),
\]
with independent choices of signs at $Q$ and $Q_0$. This includes the two mixed products as well as the two products with the same branch at both endpoints. If the norm of the displayed vector is
small compared with $|t|$, the spatial phase has absolute value at most $|t|/2$ because
$a\le2|t|$ and $a$ is small. One integration by parts in $\tau$ suffices. Otherwise
this norm is bounded below by a positive multiple of $|t|$. Dividing the spatial phase
by the norm of the vector, the error is bounded in $C^j$ by $Ca^2/|t|\le Ca$.
Two-dimensional stationary phase near the poles of the resulting linear phase and
integration by parts elsewhere give $C/(\tau|t|)$ when $\tau|t|\gtrsim 1$. For bounded
$\tau|t|$ the absolute bound suffices.
Finally, for each term bounded by $C/(\tau|t|)$ at fixed $\tau$, the radial integral satisfies
\begin{equation*}
 \int_0^\infty |\chi(h\tau)|\tau^2\frac{C}{\tau|t|}\,d\tau
 \le \frac{Ch^{-2}}{|t|}\,.
\end{equation*}
In the regions where we used integration by parts in $\tau$, the full phase is $\tau(\Phi-t)$ with $|\Phi-t|\ge |t|/2$. On $\operatorname{supp}\chi(h\tau)$ we have $\tau\sim h^{-1}$, so $|\partial_\tau(\tau^2\chi(h\tau))|\le C\tau$. When the derivative falls on the remaining amplitude, the bounds for $\tau\partial_\tau$ give the same integrable majorant in the angular and normal variables, multiplied by $C/\tau$. The integral of the differentiated radial amplitude is therefore at most $Ch^{-2}$. Thus these regions also contribute at most $Ch^{-2}/|t|$. The remainder in~\eqref{common:product} is absorbed on~\eqref{common:time-reduction}. This completes the proof of Lemma~\ref{lem:common}.

\end{proof}

\medskip
\begin{flushleft}
\small
CNRS \& Sorbonne Universit\'e, Laboratoire Jacques-Louis LIONS,
UMR 7598, 4 Place Jussieu, 75252 Paris.
\texttt{danela-oana.ivanovici@cnrs.fr}
\end{flushleft}
\end{document}